\documentclass[12pt]{amsart}
\usepackage{amssymb,latexsym,comment,url,amsfonts,adjustbox} 
\usepackage[all]{xy}
\usepackage{xcolor}
\newfont{\wncyr}{wncyr10 at 12pt}
\newfont{\wncyrten}{wncyr10 at 10pt}

\newcommand{\Br}{\operatorname{Br}}
\newcommand{\C}{{\mathbb C}}
\providecommand{\Char}{\mathop{\rm char}\nolimits}%
\newcommand{\Diag}{\operatorname{Diag}}

\newcommand{\EE}{{\mathcal E}}
\newcommand{\End}{\operatorname{End}}
\newcommand{\eps}{{\varepsilon}}
\newcommand{\F}{{\mathbb F}}
\newcommand{\Gal}{\operatorname{Gal}}
\newcommand{\GG}{{\mathcal G}}
\newcommand{\GL}{\operatorname{GL}}
\newcommand{\Gr}{\operatorname{Gr}}
\newcommand{\Gm}{{\mathbb G}_m}
\newcommand{\Hom}{\operatorname{Hom}}
\newcommand{\isom}{\,\cong\,}
\newcommand{\Jac}{\operatorname{Jac}}
\newcommand{\Kbar}{\overline{K}}
\newcommand{\Ker}{\operatorname{Ker}}
\newcommand{\la}{\lambda}
\newcommand{\LL}{{\mathcal{L}}}
\newcommand{\Mat}{\operatorname{Mat}}
\newcommand{\ndv}{\!\nmid\!}
\newcommand{\OO}{{\mathcal{O}}}
\newcommand{\Ob}{\operatorname{Ob}}
\newcommand{\pr}{\operatorname{pr}}
\newcommand{\Pic}{\operatorname{Pic}}
\newcommand{\PP}{{\mathbb P}}
\newcommand{\PGL}{\operatorname{PGL}}
\newcommand{\Q}{{\mathbb Q}}

\newcommand{\rank}{\operatorname{rank}}
\newcommand{\ra}{{\longrightarrow}}
\newcommand{\Sha}{\mbox{\wncyr Sh}}
\newcommand{\SL}{\operatorname{SL}}
\newcommand{\Stab}{\operatorname{Stab}}
\newcommand{\Z}{{\mathbb Z}}

\newtheorem{proposition}{Proposition}[section]
\newtheorem{theorem}[proposition]{Theorem}
\newtheorem{lemma}[proposition]{Lemma}
\newtheorem{corollary}[proposition]{Corollary}

\theoremstyle{definition}

\newtheorem{Definition}[proposition]{Definition}
\newtheorem{remark}[proposition]{Remark}
\newtheorem{example}[proposition]{Example}

\newenvironment{ProofOf}[1]{\par\noindent{\em Proof of #1.}}%
                       {\hspace*{\fill}\nobreak$\Box$\par\medskip}

\numberwithin{equation}{section}
\numberwithin{table}{section}

\begin{document}
\date{17th December 2026}
\title[Visible $3$-torsion in the Tate-Shafarevich group]%
{Visible $3$-torsion in the Tate-Shafarevich group \\ of a genus 2 Jacobian}

\author{Tom~Fisher}
\address{University of Cambridge,
          DPMMS, Centre for Mathematical Sciences,
          Wilberforce Road, Cambridge CB3 0WB, UK}
\email{T.A.Fisher@dpmms.cam.ac.uk}

\author{Lazar Radi\v{c}evi\'{c}}
\address{Mathematical Institute of the Serbian Academy of Sciences and Arts National Institute of the Republic of Serbia, Kneza Mihaila 36, Belgrade 11001}
\email{lazaradicevic@gmail.com}


\renewcommand{\baselinestretch}{1.1}
\renewcommand{\arraystretch}{1.3}
\renewcommand{\theenumi}{\roman{enumi}}

\begin{abstract}  
  We give a practical method, based on Mazur's notion of visibility,
  and the invariant theory of trivectors, to compute non-trivial
  $3$-torsion elements in the Tate-Shafarevich group of a genus $2$
  Jacobian. We represent these elements as explicit torsors embedded
  in $\PP^8$ that are counterexamples to the Hasse principle.
  
  Along the way, we set up the theory of trivectors using elementary
  projective geometry, avoiding some of the more technical machinery
  used in earlier papers.  We give algorithms for computing the
  invariants, covariants and contravariants of a trivector, for
  putting trivectors into suitable normal forms, and for computing the
  group law on the corresponding abelian surfaces. We also prove a
  theorem about the minimisation of trivectors.
\end{abstract}
   
\maketitle
\tableofcontents

\section{Introduction}

Let $A$ be an abelian variety defined over a number field $K$.  For
each integer $n \geqslant 2$, the $n$-Selmer group $S^{(n)}(A/K)$ is
finite and effectively computable. It sits in a short exact sequence
\[ 0 \ra A(K)/nA(K) \ra S^{(n)}(A/K) \ra \Sha(A/K)[n] \ra 0. \] It
therefore gives information about both the Mordell-Weil group $A(K)$
and the Tate-Shafarevich group $\Sha(A/K)$.  Elements of
$\Sha(A/K)[n]$ correspond to torsors (also called principal
homogeneous spaces) under $A$ that are everywhere locally soluble.
They can therefore be made explicit by writing down equations for
these torsors. However, to the best of our knowledge, this has only
previously been done (for $A$ absolutely simple, and with a
general\footnote{Otherwise the examples of Flynn and
  Shnidman~\cite{FlynnShnidman} should be added to this list.}  Galois
action on $A[n]$) by taking $\dim A = 1$ or $n=2$.  For the case
$\dim A = 2$ and $n=2$, see for example \cite{GordonGrant,FLTtwo,FisherYan}.
We give the first examples with $\dim A = 2$ and $n = 3$. That is, we compute
explicit non-trivial $3$-torsion elements in the Tate-Shafarevich group of
a genus $2$ Jacobian.

The corresponding problem in genus $1$ is to compute a smooth plane
cubic that is a counterexample to the Hasse principle. Such an
example, due to Selmer \cite{Selmer1951}, is the curve
\[ C = \{ 3 x^3 + 4 y^3 + 5 z^3 = 0 \} \subset \PP^2. \]
This represents a non-trivial 3-torsion element in the
Tate-Shafarevich group of the elliptic curve $E/\Q : y^2=x^3-24300$,
with LMFDB label {\tt 24300.z1}.

Every $3$-torsion element in the Tate-Shafarevich group of a genus~$2$
Jacobian may be represented by a surface in $\PP^8$ arising as the
singular locus of a cubic form in $9$ variables. The cubic form is
called a {\em Coble cubic}. Such an example, computed using our
methods, is the cubic form
\begin{align*}
F \, = & \,\, v_1^2 v_9 - v_1 v_2 v_5 - v_1 v_2 v_6 - v_1 v_3 v_7 - v_1 v_3 v_8
  - v_1 v_4 v_7 + v_1 v_5 v_6 -  v_1 v_7 v_9 \\ & - v_1 v_9^2 - v_2^2 v_8
  - v_2 v_3 v_4 + v_2 v_3 v_9 - v_2 v_4 v_9 + v_2 v_5 v_7 + v_2 v_5 v_9
  - v_2 v_6 v_8 \\ & - v_3^2 v_5 - v_3 v_4 v_5 - v_3 v_4 v_6 + v_3 v_5 v_6
  + v_3 v_7^2 + 2 v_3 v_7 v_8 + v_3 v_7 v_9 + v_3 v_8 v_9 \\ & - v_4^2 v_6
  + v_4 v_5 v_6 - v_4 v_6 v_9 + v_4 v_7 v_8  + v_4 v_8^2 + v_5^2 v_7
  + v_5^2 v_8 - v_5 v_7 v_8 - v_5 v_8^2 \\ & + v_5 v_9^2 - v_6^2 v_7
  - v_6 v_7 v_8 + v_6 v_9^2 - v_8^2 v_9.
\end{align*}
The singular locus of $\{F = 0\} \subset \PP^8$ represents a
non-trivial 3-torsion element in the Tate-Shafarevich group of the
Jacobian $J = \Jac C$ of the genus $2$ curve
\[ C/\Q: y^2 + (x^2 + x + 1) y = x^5 + 12 x^4 - 4 x^3 + 3 x^2 - x, \]
with LMFDB label {\tt 276124.a.276124.1}.

The direct approach to computing such examples would be to carry out a
$3$-descent to compute the $3$-Selmer group $S^{(3)}(J/\Q)$.  However
this is impractical, since it would involve computing the class group
and units of a number field of degree $80$.  Instead we use Mazur's
notion of visibility.  For this we find a second genus $2$ curve
$C'/\Q$, such that the Jacobians $J = \Jac C$ and $J' = \Jac C'$ are
$3$-congruent, i.e., the $3$-torsion subgroups $J[3]$ and $J'[3]$ are
isomorphic as Galois modules. We then use elements of the Mordell-Weil
group $J'(\Q)$ to ``explain'' elements of the Tate-Shafarevich group
$\Sha(J/\Q)$.

Our work relies on studying the action of the general linear group
$\GL(V)$ on the third exterior power $\wedge^3 V$ of a $9$-dimensional
vector space $V$. Elements of $\wedge^3 V$ are called {\em
  trivectors}.  The invariant theory of trivectors, at least over
$\C$, goes back to work of Èlašvili and Vinberg \cite{EV}.  The
connection between trivectors and $3$-coverings of genus~$2$ Jacobians
is also not new. See the papers of Rains and Sam \cite{RS}, Gruson and
Sam \cite{GS}, and Gruson, Sam and Weyman \cite{GSW}.  These ideas
also play a central role in the work of Romano and Thorne \cite{RT} on
the average sizes of $3$-Selmer groups of genus $2$ Jacobians.

The genus $2$ curves corresponding to a trivector come with a marked
rational Weierstrass point. Such a curve has a model of the form
$y^2 = f(x)$ where $\deg f = 5$ (with suitable modifications over
fields of characteristic $2$), and the marked Weierstrass point is the
point at infinity. We call these {\em odd genus $2$ curves}.  In this
paper, both $C$ and $C'$ will be odd genus $2$ curves.  However in
future work we plan to give examples where $C'$ has no rational
Weierstrass point. This will enable us to compute trivectors
representing all elements of $\Sha(\Jac C/\Q)[3]$ for all genus $2$
curves $C/\Q$ in the current range of the LMFDB \cite{LMFDB}.

Let $V$ have basis $v_1, \ldots, v_9$ and write $[ijk]$ as a shorthand
for $v_i \wedge v_j \wedge v_k$.  In the example above, the Coble
cubic $F$ is that arising (in the sense explained in
Section~\ref{sec:statements}) from the trivector
\begin{align*}
  \psi'_4 \,= \,\, &[129] + [136] - [145] + [237] + [238] + [247] - [289] - [358] \\ & + [457]  + [459] + [468] - [568] - [579] + [679] + [689] - [789],
\end{align*}
appearing in Example~\ref{ex:vis:cov}. One advantage of working with
trivectors is immediately clear from this example: it gives a
reasonably compact way of writing down our examples.  Moreover, a
randomly chosen trivector defines a smooth surface, which is
geometrically an abelian surface, whereas a randomly chosen cubic form
is smooth, and so certainly does not have singular locus an abelian
surface.

The Jacobian of a smooth plane cubic $C \subset \PP^2$ is an elliptic
curve. We may compute this elliptic curve either by choosing a point
$P \in C$, and then transforming the pair $(C,P)$ into Weierstrass
form, or by computing the invariants of the ternary cubic and then
using these (following Weil \cite[page 537]{Weil}, see also
\cite{AKM3P}) to write down a Weierstrass equation. The latter method
still works even when $C$ has no rational points. We give the
analogues of both methods for computing the odd genus~$2$ curve
associated to a trivector. We also give an algorithm (analogous to the
chord-and-tangent process on a smooth plane cubic) for computing the
group law on an abelian surface defined by a trivector.

In developing these algorithms we discovered we could set up the
theory of trivectors using elementary projective geometry, avoiding
some of the more technical machinery used in the earlier papers cited
above. In particular we do not use Lie theory/Vinberg theory (as in
\cite{EV,RT}), or the theory of free resolutions of degeneracy locii
(as in~\cite{GSW}).  One consequence is that we seldom need to put any
restrictions on the characteristic of our base field, and when we do
so, it is only to exclude characteristics $2$, $3$ and $5$.  Vinberg
theory still plays an important role in our work, but this is only in
telling us which representation to study!

We also note that our methods can be adapted to describe compactified
Jacobians (as defined in \cite{AK}) of curves defined by singular
Weierstrass equations. This case appears to be difficult to study
using the free resolution method of \cite{GSW}. We omit the details
for reason of space, our primary motivation being to construct
elements of the Tate-Shafarevich group.
    
We say that trivectors defined over a field $K$ are $K$-equivalent if
they are in the same orbit for the natural action of
$K^\times \times \GL_9(K)$, where the first factor acts by scalar
multiplication.  Given a trivector defined over $\Q$, it is natural
that we should look for a $\Q$-equivalent trivector with integer
coefficients that are (close to) as small as possible. This may be
achieved by a combination of two processes, called (following
\cite{CFS}) minimisation and reduction. In minimisation one attempts
to remove prime factors from a suitably defined discriminant, whilst
maintaining that the coefficients are integers. In reduction one uses
lattice-based methods to make a final unimodular change of
coordinates.

We prove a minimisation theorem showing that, given a trivector with
rational coefficients, defining a smooth and everywhere locally
soluble surface, we can find a $\Q$-equivalent trivector with integer
coefficients, and the same invariants (up to powers of~$3$) as a
minimal Weierstrass equation for the associated odd genus~$2$
curve. The caveat about powers of $3$ is one we expect to remove in
future work.  We do not in this paper give any algorithms for
minimisation and reduction. However, we have implemented some ad hoc
methods, and these were sufficient for processing the examples in
Section~\ref{sec:vis}, and many similar examples. Improving these
methods will be the subject of future work.

Our use of invariant theory to compute visible elements of the
Tate-Shafarevich group parallels that for $3$ and $5$-coverings of
elliptic curves, as described by the first author~\cite{g1hess}.  As a
by-product of the constructions in that paper, we recovered the
formulae of Rubin and Silverberg \cite{RubinSilverberg} for the
families of elliptic curves that are $n$-congruent to a given one, for
$n=2,3,4,5$. The same thing happens in this paper, in that we recover
the formulae of Calegari, Chidabaram and Roberts \cite{CCR} for the
families of odd genus $2$ Jacobians that are $3$-congruent to a given
one.  In fact the formulae in \cite{CCR} are enormous -- they take
more than 140MB to store on a computer.  One advantage of our method
is that we can compute individual examples without first having to
compute the general formulae.

We end this introduction by recalling Mazur's original definition of
visibility \cite{CremonaMazur}, \cite{MazurCubics}, and relating it to
the definition we actually use in Section~\ref{sec:vis}.  Consider a
short exact sequence of abelian varieties
\[ 0 \ra J \stackrel{\iota}{\ra} A \stackrel{\psi}{\ra} J' \ra 0 \]
defined over a number field $K$. If $P \in J'(K)$ then restricting the
group law on $A$ gives the fibre $\psi^{-1}(P)$ the structure of
torsor under $J$. It therefore represents an element of the
Weil-Ch\^atelet group $H^1(K,J)$. In fact this element is $\delta(P)$
where $\delta$ is the connecting map in the long exact sequence
\begin{equation}
\label{define-delta}
  \ldots \ra J'(K) \stackrel{\delta}{\ra} H^1(K,J)
  \stackrel{\iota_*}{\ra} H^1(K,A) \ra \ldots 
\end{equation}  
Following Mazur, we define $\xi \in H^1(K,J)$ to be {\em visible} in
$A$ if $\xi = \delta(P)$ for some $P \in J'(K)$, equivalently
$\iota_*(\xi) = 0$.

Now let $J$ and $J'$ be a pair of $n$-congruent abelian varieties,
necessarily of the same dimension $g$.  Let
$\Delta \subset J \times J'$ be the graph of the $n$-congruence
$J[n] \isom J'[n]$.  Then $A = (J \times J')/\Delta$ is an abelian
variety of dimension $2g$. There is a commutative diagram whose rows
are exact sequences of Galois modules:
\[ \xymatrix{ 0 \ar[r] & \Delta \ar[r] \ar[d] & J' \ar[d] \ar[r]^{\times n}
    & J' \ar[r] \ar@{=}[d] & 0 \\ 0 \ar[r] & J \ar[r] & A \ar[r] & J'
    \ar[r] & 0 \rlap{.} } \]
Taking Galois cohomology gives a commutative diagram whose rows are
exact sequences of abelian groups:
\begin{equation}
  \label{redefine-delta}
  \begin{aligned}
    \xymatrix{ J'(K) \ar[d] \ar[r]^{\times n}
      & J'(K) \ar[r] \ar@{=}[d] & H^1(K,\Delta) \ar[d] \\
      A(K) \ar[r] & J'(K) \ar[r]^-\delta & H^1(K,J) \rlap{.} }
  \end{aligned}
\end{equation}
A point $P \in J'(K)$ is said to {\em explain} the class $\delta(P)$
in $H^1(K,J)$, and elements of $H^1(K,J)$ arising in this way are said
to be {\em visible}.  The commutativity of the right hand square
in~\eqref{redefine-delta} gives an alternative description of
$\delta$, which does not involve the abelian variety of $A$. This is
the definition of visibility we actually use in Section~\ref{sec:vis}.

The paper is divided into three parts. We refer the reader to the
introductions of each part for further information about the layout of
the paper. The paper is accompanied by some computer code
\cite{electronic} written in Magma \cite{Magma}. This gives further
details of some of the formulae, algorithms, proofs and examples.

\medskip

{\bf Acknowledgements.} We thank Netan Dogra, Victor Flynn, Jef Laga
and Steven Sam for helpful conversations. The second author was
supported by the Mathematical Institute of Serbian Academy of Sciences
and by the UKRI grant MR/T041609/2 during his stay at King’s College
London.  This paper reports on a project which we began (and already
made substantial progress on) in 2024.  In keeping with this, we have
made no use of AI.

\part{The Geometry of Trivectors}
\label{part1}

In this part we explain the link between trivectors, $3$-coverings of
genus~$2$ Jacobians, and their Coble cubics. Although these
connections have been made in earlier papers (especially \cite{RS})
our aim is to give a self-contained account, based on elementary
constructions in projective geometry, and working directly over fields
of arbitrary characteristic. In particular, we define three normal
forms for trivectors, and give an explicit algorithm showing that any
trivector (defining a smooth surface, and with a marked rational
point) is equivalent to a trivector in one of these normal forms.

\section{Statement of results}
\label{sec:statements}

In this section we summarise the main results to be proved in
Part~\ref{part1}.  We work over a field $K$ of arbitrary
characteristic, with algebraic closure $\Kbar$. An odd genus~$2$ curve
is a pair $(C,\infty)$ where $C$ is a smooth projective curve of genus
$2$ and $\infty \in C$ is a Weierstrass point.  Its theta divisor
$\Theta$ is the image of the map $C \to \Jac C$ given by
$P \mapsto [P - \infty]$.  For $P \in J = \Jac C$ we let
$\Theta_P = \{ Q + P : Q \in \Theta \}$. There is an isomorphism of
abelian surfaces
\begin{equation}
\label{pp}
\iota : J \to J^\vee = \Pic^0 J ; \,\, P \mapsto [\Theta_P -
  \Theta]. 
\end{equation} 
Since $\Theta_P = \tau_{-P}^*\Theta$, this is in fact the negative of
the usual principal polarisation. The reason for the minus sign is
that we want $\Theta_P$ to pass through $P$.

\begin{Definition}
\label{two-defs}
    Let $(C, \infty)$ be an odd genus $2$ curve with Jacobian 
    $J = \Jac C$. 
    \begin{enumerate}
    \item A {\em level $n$ torsor divisor class pair for $J$} is a
      pair $(X,[D])$, where $X$ is a torsor under $J$ and $[D]$ is a
      divisor class on $X$, such that $D$ is linearly equivalent to
      $\alpha^*(n \Theta)$ for some isomorphism of torsors
      $\alpha : X \to J$ defined over $\Kbar$.
    \item An {\em $n$-covering of $J$} is a pair $(X,\pi)$, where $X$
      is a surface and $\pi: X \to J$ is a morphism, such that the
      following diagram commutes for some isomorphism of surfaces
      $\alpha : X \to J$ defined over $\Kbar$.
      \begin{equation}
        \label{diag:ncov}
        \begin{aligned}
        \xymatrix{ X \ar[d]_\alpha \ar[dr]^\pi \\ J \ar[r]_{\times n} & J. } 
        \end{aligned}
      \end{equation}
    \end{enumerate}
\end{Definition}

The two notions in Definition~\ref{two-defs} are equivalent.  Indeed
we will see in Section~\ref{sec:cohom} that each gives an
interpretation of the Galois cohomology group $H^1(K,J[n])$.  We
explain this equivalence directly in the following remark.  For the
purposes of this remark we assume that $K$ is perfect.  This allows us
to check that various objects are defined over $K$ by checking they
are fixed by the action of Galois.

\begin{remark}
\label{tdcp=n-covering}
Given a torsor divisor class pair $(X,[D])$, we write
$+ : J \times X \to X$ for the action of $J$ on $X$. We define
$\pi : X \to \Pic^0 X$ via $P \mapsto [n \Theta_P - D]$ where
$\Theta_P = \{Q + P : Q \in \Theta\}$. We then identify
$\Pic^0 X \isom \Pic^0 J$ and $\Pic^0 J \isom J$, the latter
via~\eqref{pp}.  It may be checked that the diagram~\eqref{diag:ncov}
commutes.  Conversely, given an $n$-covering $(X, \pi)$ we first note
that any two choices for $\alpha$ that make the
diagram~\eqref{diag:ncov} commute, differ by translation by an
$n$-torsion point of $J$.  The map $J \times X \to X$ sending
$(P,Q) \mapsto \alpha^{-1} (P + \alpha(Q))$ is therefore independent
of $\alpha$, and makes $X$ a torsor under $J$.  By construction
$\alpha$ is an isomorphism of torsors. The linear equivalence class of
the divisor $D = \alpha^*(n \Theta)$ is also independent of $\alpha$.
\end{remark}

Taking $n=3$ we show that certain of the objects in
Definition~\ref{two-defs} (in fact those with {\em trivial
  obstruction}) may be described by trivectors.

Let $V$ be a $9$-dimensional vector space over $K$. We pick a basis
$v_1, \ldots, v_9$ for $V$, and view $(v_1: \ldots : v_9)$ as our
co-ordinates on $\PP^8$.  The $k$th alternating power $\wedge^k V$ is
by definition a quotient of the tensor power $\otimes^k V$. It has
basis the $v_{i_1} \wedge \ldots \wedge v_{i_k}$ for
$1 \leqslant i_1 < \ldots < i_k \leqslant 9$. An element
$\phi \in \wedge^3 V$ is called a {\em trivector}. A trivector may be
viewed as an alternating trilinear map
$V^* \times V^* \times V^* \to K$. Accordingly, for $P,Q \in \PP^8$ we
write $\phi(P,-,-) \in \wedge^2 V$ and $\phi(P,Q,-) \in V$ for the
forms obtained by specialising $\phi$ at these points.  These forms
are only defined up to a non-zero scalar multiple.

\begin{theorem}
\label{thm:get_trivec}
Let $(C,\infty)$ be an odd genus $2$ curve, and let $(X,[D])$ be a
level $3$ torsor divisor class pair for $\Jac C$.  If the divisor $D$
is $K$-rational and we embed $X \subset \PP^8$ by $|D|$ then there is
a trivector $\phi \in \wedge^3 V$, unique up to a scalar multiple,
such that
\begin{enumerate}
\item $X = \{ P \in \PP^8 | \rank \phi(P,-,-) \leqslant 4 \}$.
\item For $P,Q \in X$ we have $\phi(P,Q,-)=0 \iff P - Q \in \Theta.$
\end{enumerate}
\end{theorem}
Condition (ii) means that the trivector depends in an essential way on
the choice of marked Weierstrass point on $C$.  As we show in
Example~\ref{ex:same_surface} below, the uniqueness statement is false
without this condition.

Theorem~\ref{thm:get_trivec} tells us how a torsor under a genus $2$
Jacobian determines a trivector. Our interest now is in going the
other way. That is, we start with a trivector and want to know what it
defines.

\begin{Definition}
\label{def:Xphi}
Let $\phi \in \wedge^3 V$ be a trivector, and let $A$ be the
$9 \times 9$ alternating matrix of linear forms representing
$P \mapsto \phi(P,-,-)$. The subscheme $X \subset \PP^8$ defined by
$\phi$ is the subscheme defined by the $6 \times 6$ Pfaffians of $A.$
\end{Definition}
    
As a set we have
$X = \{ P \in \PP^8 | \rank \phi(P,-,-) \leqslant 4 \}$, but the
scheme structure is important for defining tangent spaces, and hence
for defining smoothness. The situation is analogous to that for plane
cubics, where the plane cubic $\{ x^3 = 0 \}$ is set-theoretically a
line, but is not smooth. We will see in Lemma~\ref{set=sch} below that
the trivector $\phi$ in Theorem~\ref{thm:get_trivec} does define $X$
as a scheme.

We write $K[\wedge^3 V]$ for the polynomial ring in $84$ variables,
whose indeterminates correspond to the coefficients of a trivector.
We use a lower case $\delta$ for the polynomial in the next theorem,
reserving upper case $\Delta$ for a particular scaling of this
polynomial we define in Theorem~\ref{thm1}.
\begin{theorem}
\label{thm:discr}
There is an irreducible polynomial $\delta \in K[\wedge^3 V]$ such
that $\phi \in \wedge^3 V$ defines a smooth surface if and only if
$\delta(\phi) \not= 0$.  In this case we say that $\phi$ is
non-singular.
\end{theorem} 

The matrix $A$ in Definition~\ref{def:Xphi} describes the image of
$\phi$ under the $\GL(V)$-equivariant embedding
\begin{equation}
\label{iota-new}
\begin{aligned} 
  \wedge^3 V &\to \wedge^2 V \otimes V \\
  v_i \wedge v_j \wedge v_k & \mapsto (v_i \wedge v_j) \otimes v_k
  + (v_j \wedge v_k) \otimes v_i + (v_k \wedge v_i) \otimes v_j
\end{aligned}
\end{equation}
Since $(v_1, \ldots, v_9)$ is in the kernel of $A$, the signed vector
of $8 \times 8$ Pfaffians of $A$ takes the form
$(v_1 F, v_2 F, \ldots, v_9 F)$ for some cubic form $F$. This cubic
form is called the {\em Coble cubic}.

\begin{theorem} 
\label{equal_schemes}
Let $\phi \in \wedge^3 V$ be a non-singular trivector, defining
$X \subset \PP^8$, and with Coble cubic $F$. Then $X$ is defined, as a
subscheme of $\PP^8$, by the vanishing of $F$ and its first partial
derivatives.
\end{theorem}

This theorem shows that if $\phi$ is non-singular then $X$ is the
singular locus of $\{ F = 0 \} \subset \PP^8$.  This is not true
without the assumption that $\phi$ is non-singular. For example
$\phi = [123] + [456] + [789]$ (where $[ijk]$ is shorthand for
$v_i \wedge v_j \wedge v_k$) defines the union of three linear
subspaces of codimension~$3$, but its Coble cubic is identically zero.

It follows by Theorems~\ref{thm:get_trivec} and~\ref{equal_schemes}
that any genus $2$ Jacobian embedded in $\PP^8$ via $|3\Theta|$ is the
singular locus of a cubic form. Over a field of characteristic $0$,
this fact (and the name Coble cubic for the cubic form) are well
established in the algebraic geometry literature.  See for example
\cite{Be}.  See also Remark~\ref{rem:barth} for an explanation of how
our results extend a theorem of Barth \cite{Ba}.

Our next theorem shows that if $\phi \in \wedge^3 V$ is non-singular,
then the surface it defines is geometrically an abelian surface. Our
convention is that, unless stated otherwise, a point on a scheme means
a $\Kbar$-point.
\begin{theorem}
\label{thm:trivec_to_jac}
Let $\phi \in \wedge^3 V$ define $X \subset \PP^8$ and let $P \in X$
with $\dim T_P X = 2$.  Let $C_P$ be the subscheme of $X$ obtained by
intersecting with the linear subspace
$\Pi_P = \{ Q \in \PP^8 | \phi(P,Q,-) = 0 \}$.  Then
\[ \text{ $C_P$ is a smooth curve } \iff \text{ $X$ is a smooth
    surface.} \] In this case $(C_P,P)$ is an odd genus $2$ curve, and
there is an isomorphism of surfaces $X \isom \Jac C_P$ given by
\[ Q \mapsto \left\{
    \begin{array}{cl} \text{$[Q - P]$}  & \text{ if } Q \in C_P, \\
      \text{$[C_P \cdot C_Q - 2P]$} & \text{ if } Q \not\in C_P,
    \end{array} \right. \]
where $C_P \cdot C_Q$ is viewed as a divisor on $C_P$.  Moreover if
$P,Q \in X$ and $\tau : X \to X$ is the translation map with
$\tau(P) = Q$ then $\tau(C_P) = C_Q$.
\end{theorem}

Let $\phi \in \wedge^3 V$ be a non-singular trivector defining
$X \subset \PP^8$.  Theorem~\ref{thm:trivec_to_jac} shows that if
$X(K) \not= \emptyset$ then $\phi$ uniquely determines a genus $2$
curve defined over $K$. Indeed, the curves $C_P$ for $P \in X(K)$ are
isomorphic over $K$ by the last part of the theorem.  Our next theorem
shows how to construct this associated genus $2$ curve even when
$X(K) = \emptyset$. See before and after \cite[Lemma 3.5]{RS} for a
different, although equivalent, construction.

Let $X$ be a surface that is geometrically an abelian surface.  Let
$J$ be the identity component of the automorphism group scheme of $X$.
Elements of $J$ are translation maps on $X$. Given $P,Q \in X$ we
write $P - Q \in J$ for the translation map taking $Q$ to $P$. By
construction, $J$ is an abelian surface and $X$ is a torsor under $J$.

Theorem~\ref{thm:trivec_to_jac} almost immediately implies the
following variant.

\begin{theorem}
\label{thm:get-C}
Let $\phi \in \wedge^3 V$ be a non-singular trivector defining
$X \subset \PP^8$.  We view $X$ as a torsor under $J$ as described
above. Let
  \begin{equation}
  \label{def:C}
  C = \{ P-Q \in J | P,Q \in X \text{ with } \phi(P,Q,-) = 0 \}.
  \end{equation}
  Then $(C,0_J)$ is an odd genus $2$ curve, called the {\em associated
    odd genus $2$ curve}, and there is an isomorphism of abelian varieties
  $J \isom \Jac C$ given by
  \begin{equation}
  \label{j=jac}
  P \mapsto \left\{
\begin{array}{cl} \text{$[P - 0_J]$}  & \text{ if } P \in C, \\
\text{$[C \cdot \tau_P(C) - 2.0_J]$} & \text{ if } P \not\in C,
        \end{array} \right. 
 \end{equation}
 where $\tau_P : J \to J$ is translation by $P$.  
\end{theorem}
\begin{proof}
  The variety $C$ defined in~\eqref{def:C} is defined over $K$.  It is
  the intersection of the curves $C_P - P = \{ Q - P : Q \in C_P \}$
  as $P$ ranges over all points on $X$. By
  Theorem~\ref{thm:trivec_to_jac} these curves are all the same, and
  hence their intersection is equal to any one of them.  We pick any
  $P \in X$ (not necessarily defined over $K$) and consider the
  composition
  \[ J \isom X \isom \Jac C_P \isom \Jac C \] where the first
  isomorphism is $Q \mapsto Q + P$, the second isomorphism is that
  given in Theorem~\ref{thm:trivec_to_jac}, and the third isomorphism
  is induced by the isomorphism of curves
  $C_P \isom C; \, Q \mapsto Q - P$.  The composition is given
  by~\eqref{j=jac}. It is independent of the choice of $P$, and is
  defined over $K$.
\end{proof}

We use the following theorem to show that $(X,[H])$ is a level $3$
torsor divisor class pair, where $H$ is the hyperplane section.  It is
based on and extends work of Benedetti, Manivel and Tanturri
\cite[Proposition~6.1]{BMT}, who proved the same result for generic
choices of $P$ and $Q$.

\begin{theorem}
\label{thm:3rd_point}
Let $\phi \in \wedge^3 V$ be a non-singular trivector defining
$X \subset \PP^8$.  Let $P,Q \in X$. Then there exists a unique
$R \in X$ such that $C_P + C_Q + C_R$ is a hyperplane section for $X$.
Moreover $X$ span $\PP^8$, i.e. it is contained in no hyperplane.
\end{theorem}

Let $(C,\infty)$ be an odd genus $2$ curve, and let
$\Theta \subset \Jac C$ be the theta divisor.  For $P \in \Jac C$, we
write $\tau_P : \Jac C \to \Jac C$ for translation by $P$, and, as at
the start of this section, define $\Theta_P = \tau_{-P}^* \Theta$.

The significance of Theorem~\ref{thm:3rd_point} is that it describes
the group law on $X$. To explain this, we first fix a base point
$P_0 \in X$, so that $X$ is an abelian variety. We set
$(C,\infty) = (C_{P_0},P_0)$ and use Theorem~\ref{thm:trivec_to_jac}
to identify $X$ with $J = \Jac C$ and hence $C_P$ with $\Theta_P$ for
any $P \in X$.  Since the (negative of the) principal polarisation
$\iota: J \to J^\vee$ in~\eqref{pp} is injective, the uniqueness part
of Theorem~\ref{thm:3rd_point} is clear. Since $\iota$ is a group
homomorphism, it follows that if $P,Q,R$ and $P',Q',R'$ are triples of
points as in Theorem~\ref{thm:3rd_point}, then
$P + Q + R = P' + Q' + R'$.

Our proof of Theorem~\ref{thm:3rd_point} gives an algorithm (see
Theorem \ref{thm:explicit_group_law}) to compute $R$ from~$P$
and~$Q$. To compute $P+Q$ we apply this algorithm twice, the first
time with input $P$ and $Q$ and output $R$, and the second time with
input $P_0$ and $R$ and output $P+Q$. This is analogous to how one
computes the group law on an elliptic curve written as a smooth plane
cubic. In that case the analogue of Theorem~\ref{thm:3rd_point} is to
draw the chord through $P$ and $Q$ (or tangent line if $P = Q$) and
take $R$ to be the third point of intersection with the curve.

Theorems~\ref{thm:get-C} and~\ref{thm:3rd_point} have the following
corollary, showing that every non-singular trivector arises as
described in Theorem~\ref{thm:get_trivec}. Since the two notions in
Definition~\ref{two-defs} are equivalent, this also means that a
non-singular trivector defines a $3$-covering of the Jacobian of the
associated odd genus $2$ curve.

\begin{corollary}
\label{cor:get-tdcp}
Let $\phi \in \wedge^3 V$ be a non-singular trivector defining
$X \subset \PP^8$. Let $(C,\infty)$ be the associated odd genus $2$
curve, as defined in Theorem~\ref{thm:get-C}. Then
\begin{enumerate}
\item $X \subset \PP^8$ is embedded by a complete linear system $|D|$.
\item The pair $(X,[D])$ is a level $3$ torsor divisor class pair for $\Jac C$.
\item For $P,Q \in X$ we have $\phi(P,Q,-)=0 \iff P - Q \in \Theta.$
\end{enumerate}
\end{corollary}

\begin{proof}
  We know by Theorem~\ref{thm:get-C} that $X$ is a torsor under
  $J = \Jac C$.  Let $\alpha: X \to J$ be an isomorphism of torsors
  defined over $\Kbar$.  By Theorem~\ref{thm:3rd_point}, and the
  Riemann-Roch theorem, we know that $X$ is embedded by $|D|$ where
  $D = \alpha^*(\Theta_P + \Theta_Q + \Theta_R)$ for some
  $P,Q,R \in J$.  Since the multiplication-by-$3$ map $J \to J$ is
  surjective (on $\Kbar$-points) we have $P + Q + R = 3S$ for some
  $S \in J$. Therefore
  $\Theta_P + \Theta_Q + \Theta_R \sim 3 \Theta_S$.  Changing $\alpha$
  by a translation map, it follows that $D \sim \alpha^*(3
  \Theta)$. This proves (i) and (ii).  Since the
  isomorphism~\eqref{j=jac} identifies $C$ with $\Theta$, condition
  (iii) is immediate from~\eqref{def:C}.
\end{proof}

Next we introduce some normal forms, first for ternary cubics
(considered as a simpler case to help motivate our results), and then
for trivectors.

\begin{lemma}
  \label{lem:ellnormalforms}
  Let $E : y^2 + a_1 xy + a_3 y = x^3 + a_2 x^2 + a_4 x + a_6$ be
  an elliptic curve. Suppose that either
  \begin{align*}
&\text{Case $d = 0$}: & & \text{$P = 0_E$ is the point at infinity,} \\
&\text{Case $d = 1$}: & & \text{$a_6 = 0$ and $P = (0,0)$.}
\end{align*}
Then there is an embedding $E \subset \PP^2$, via the complete linear
system $|2.0_E + P|$, such that the image is defined by the ternary
cubic
\begin{align*}
&\text{Case $d = 0$}: & &
y^2z + a_1 xyz + a_3 yz^2 - x^3 - a_2 x^2z - a_4 xz^2 - a_6 z^3, \\
&\text{Case $d = 1$}: & &
y^2 z - x^2 y + a_1 xyz + a_2 y z^2 + a_3 x z^2 + a_4 z^3.
\end{align*}
\end{lemma}
\begin{proof} This is the case $n = 3$ of \cite[Lemmas 3.11 and 3.12]{CFS}.
\end{proof}

The standard algorithm for putting a smooth plane cubic in Weierstrass
form, and a natural variant of it, give the following result.
\begin{lemma}
  \label{lem:ellwalg}
  Let $C = \{F = 0\} \subset \PP^2$ be a smooth plane cubic.  Let
  $P \in C$ be a $K$-rational point. Then there is an algorithm that
  finds a change of coordinates defined over $K$ taking $P$ to
  $(0:1:0)$, and $F$ (up to a scalar multiple) to one of the two
  normal forms in Lemma~\ref{lem:ellnormalforms}.
\end{lemma}  
\begin{proof} We first change coordinates so that $P = (0:1:0)$ and
  $T_P C$ is the line $z = 0$. Since $P \in C$ is a smooth point the
  coefficient of $y^2 z$ is non-zero. Since $C$ is smooth (and hence
  irreducible) the binary form $F(x,y,0)$ is non-zero.  We may assume
  that $F(x,y,0) = x^3$ or $x^2 y$, according as whether $P$ is a
  point of inflection, or not.  In the second case, a substitution of
  the form $y \leftarrow y + \lambda z$ removes the $x^2 z$ term.
  Rescaling $x,y,z$ and $F$ now puts the curve in one of the two
  normal forms.
\end{proof}  

We prove analogous results for trivectors. In this case there are
three normal forms, indexed by $d=0,1,2$.  The first of these (which
we call Weierstrass form) is essentially that given by Rains and Sam
\cite[Proposition 2.1]{RS}.  It represents the trivial $3$-covering of
$J = \Jac C$.  In Theorem~\ref{thm:connecting-map} below, we interpret
the three normal forms as describing the connecting map of Galois
cohomology:
\[ \delta_J : J(K)/3J(K) \to H^1(K,J[3]). \]

\begin{theorem}
\label{thm:listnormalforms}
Let $C: y^2 + h(x)y = f(x)$ be a smooth curve of genus $2$ where 
\begin{align*} h(x) & = a_1 x^2 + a_3 x + a_5, \\ 
f(x) &= x^5 + a_2 x^4 + a_4 x^3 + a_6 x^2 + a_8 x + a_{10}.
\end{align*}
This is an odd genus $2$ curve, with a marked Weierstrass point at
infinity, which we denote $\infty$.  Suppose that
$f(x) = f_1(x) f_2(x)$ where either
\begin{align*}
&\text{Case $d = 0$}: & &f_1(x) = 1 \text{ and } f_2(x) = f(x), \\
&\text{Case $d = 1$}: & &f_1(x) = x + \beta_2 \text{ and }
f_2(x) = x^4 + \gamma_2 x^3 + \gamma_4 x^2 + \gamma_6 x + \gamma_8, \\
&\text{Case $d = 2$}: & &f_1(x) = x^2 + \beta_2 x + \beta_4 \text{ and }
f_2(x) = x^3 + \gamma_2 x^2 + \gamma_4 x + \gamma_6.
\end{align*}
Let $P_1, \ldots, P_d \in C$ be the points with $f_1 = y = 0$, and let
$P = 0$, $[P_1 - \infty]$ or $[P_1 + P_2 - 2\infty] \in \Jac C$
according as $d=0$, $1$ or $2$. Then the torsor divisor class
pair\footnote{The trivectors representing
  $(J,[2 \Theta + \Theta_{P}])$ and $(J,[2 \Theta + \Theta_{-P}])$ are
  the same. We choose the latter for compatibility with
  Lemma~\ref{lem:connecting}.}  $(J,[2 \Theta + \Theta_{-P}])$ is
represented, in the sense of Theorem~\ref{thm:get_trivec}, by the
non-singular trivector
\begin{align*}
  &\text{Case $d = 0$}: &  - [&167] + [189] + [234] - [257] - [268] - a_4[279] + a_2[289] - [358] - [369] \\ & & & +  a_8[378] - a_6[379] - [459] + a_{10}[478]
- a_5[578] + a_3[579] - a_1[589],  \\ \\
&\text{Case $d = 1$}: & - [&167] + [189] + [234] - [257] + a_3[278] - a_5[279] + \beta_2[289] - [358] \\ & & & +
\gamma_8[379] - [459] - [468] - \gamma_4[478] + \gamma_6[479] - [569] - \gamma_2[578] + a_1[589], \\ \\ 
  &\text{Case $d = 2$}: & - [&167] + [189] + [234] - [257] - [268] - \gamma_4[279] + \gamma_2[289] - [358]  - a_5[378] \\ & & & - \gamma_6[379] - [459] - \beta_4[478] - [569] - \beta_2[578] + a_3[579] - a_1[589],  
\end{align*}
where $[ijk]$ is a shorthand for $v_i \wedge v_j \wedge v_k$.
\end{theorem}

The following is our generalisation of Lemma~\ref{lem:ellwalg}. It
gives an algorithm (see \cite{electronic} for a Magma implementation)
for putting trivectors in normal form.
\begin{theorem}
  \label{thm:trivec_alg}
  Let $\phi \in \wedge^3 V$ define a smooth surface $X \subset \PP^8$.
  Let $P \in X$ be a $K$-rational point. Then there is an algorithm
  that finds a change of coordinates defined over $K$ taking $P$ to
  $(1:0: \ldots: 0)$, and $\phi$ (up to a scalar multiple) to one of
  the three normal forms in Theorem~\ref{thm:listnormalforms}.
\end{theorem}

Examining the proof of Lemma~\ref{lem:ellwalg} shows that we did not
need to assume that $C$ is smooth. It would suffice that
$\dim T_P C = 1$, and that $C$ contains no lines through~$P$.
Theorem~\ref{thm:normalforms-new} below similarly refines
Theorem~\ref{thm:trivec_alg}.

\medskip

This completes our list of theorems to be proved in Part~\ref{part1}.
We organise the proofs as follows.  In Section~\ref{sec:geom} we make
some first observations about the subscheme of $\PP^8$ defined by a
trivector, and use these to prove Theorem~\ref{thm:discr}. Our
algorithm for putting a trivector in normal form is given in
Section~\ref{sec:normalforms}. This proves
Theorem~\ref{thm:trivec_alg}, and reduces the proof of the implication
``$\Leftarrow$'' in Theorem~\ref{thm:trivec_to_jac} to a calculation,
which we then carry out.  In Section~\ref{sec:int} we complete the
proof of Theorem~\ref{thm:trivec_to_jac}.  The proof works by studying
a certain involution on the Hilbert scheme of pairs of points on the
abelian surface $X$. In Section~\ref{sec:group_law} we give our
algorithm for computing the group law, and hence prove
Theorem~\ref{thm:3rd_point}.  The remaining theorems are proved in
Section~\ref{sec:completion}.

\section{First steps}
\label{sec:geom}

In this section, we prove Theorem~\ref{thm:discr}. We also explain how
to compute the tangent space at a point on the scheme $X$ defined by a
trivector, and we show that if $X$ is a smooth surface then it
contains no lines.  The latter is a first step towards proving that
$X$ is (geometrically) an abelian surface.

We work over an algebraically closed field $K$ of arbitrary
characteristic.  Our first two lemmas are exercises in computing the
dimensions of fibres of morphisms.  See for example Theorems 7 and 8
in \cite[Chapter I, Section 6.3]{ShI}.  We leave it to the reader to
replace ${\mathbb A}^{N}$ by $\PP^{N-1}$ as appropriate when applying
the latter.

\begin{lemma}
\label{lem:cod6}
Let $A$ be the generic $n \times n$ alternating matrix, whose entries
above the diagonal are the coordinate functions on ${\mathbb A}^{N}$
where $N = \binom{n}{2}$. If $k \leqslant n$ is even then the locus
$\{ \rank A \leqslant k \} \subset {\mathbb A}^{N}$ is irreducible and
has codimension $\binom{n-k}{2}$.
\end{lemma}
\begin{proof}
  Let $W$ be an $n$-dimensional vector space, and $\Gr(k,W)$ its
  Grassmannian of $k$-dimensional subspaces. Let
  \[ \mathcal E = \{ (\alpha,U) \in \wedge^2 W \times \Gr(k,W) |
    \alpha \in \wedge^2 U \}. \] The fibres of the second projection
  $\pr_2 : \mathcal E \to \Gr(k,W)$ are affine spaces of dimension
  $\binom{k}{2}$. Therefore $\mathcal E$ is irreducible of dimension
  \[ \textstyle\binom{k}{2} +\dim {\rm Gr}(k,W) = \dim \wedge^2 W -
    \textstyle\binom{n-k}{2}. \] It follows that the image of the
  first projection $\pr_1 : \mathcal E \to \wedge^2 W$ is
  irreducible. This image has the claimed codimension, since for 
  $k \leqslant n$ even we can pick $\alpha \in \wedge^2 W$ with 
  rank $k$ and hence $\# \pr_1^{-1}(\alpha) = 1$.
\end{proof}

According to Definition~\ref{def:Xphi}, the subscheme
$X = X_\phi \subset \PP^8$ defined by a trivector
$\phi \in \wedge^3 V$ is that defined by the $6 \times 6$ Pfaffians of
the corresponding $9 \times 9$ alternating matrix of linear forms.

\begin{lemma} 
\label{lem:dim2}
Let $\phi \in \wedge^3 V$ define $X \subset \PP^8$.  Then $X$ is
non-empty, and its irreducible components have dimension at least $2$.
\end{lemma}
\begin{proof}
  Let
  \[\mathcal X = \{ (P,\phi) \in \PP^8 \times \wedge^3 V | P \in
    X_\phi \}.\] If $\phi = v_1 \wedge q + r$ with
  $q \in \wedge^2 \langle v_2 ,\ldots, v_9 \rangle$ and
  $r \in \wedge^3 \langle v_2 ,\ldots, v_9 \rangle$ then the condition
  that $(1:0: \ldots :0) \in X_\phi$ is a condition on $q$ only.
  Lemma~\ref{lem:cod6} with $(k,n) = (4,8)$ shows that the fibres of
  the first projection $\pr_1 : \mathcal X \to \PP^8$ are irreducible
  and have codimension $6$. Therefore $\mathcal X$ is irreducible and
  $\dim \mathcal X = \dim \wedge^3 V + 2$.  Since the $X_\phi$ are the
  fibres of the second projection $\pr_2 : \mathcal X \to \wedge^3 V$
  they have all irreducible components of dimension at least~2.
  
  It remains to show that $\pr_2$ is surjective.  Since $\PP^8$ is
  projective we know that $\pr_2(\mathcal X) \subset \wedge^3 V$ is
  Zariski closed. If this inclusion is not an equality then
  $\pr_2(\mathcal X)$ has smaller dimension.  But this would imply
  that $\dim X_\phi > 2$ for all $\phi$ with $X_\phi$ non-empty.
  Exhibiting a single $\phi$ (for example the one in the proof below of
  Theorem~\ref{thm:discr}) with $X_\phi$ a surface, gives the required
  contradiction.
\end{proof}

For $P \in X$ we write $T_P X$ for the tangent space to $X$ at $P$.
We also define
\begin{equation}
\label{def:Pi_P}
 \Pi_P = \{ Q \in \PP^8 | \phi(P,Q,-) =  0\}. 
\end{equation}
\begin{lemma}
\label{lem:tgtspace}
Let $\phi \in \wedge^3 V$ define $X \subset \PP^8$ and let $P \in X$.
  \begin{enumerate}
\item If $\rank \phi(P,-,-) < 4$ then $T_P X = \PP^8$. 
\item If $\rank \phi(P,-,-) = 4$ then $\Pi_P \isom \PP^4$ and 
 \begin{equation}
\label{eqn:tgt}
T_P X = \{ \phi(Q,R,-)=0 \text{ for all }  Q,R \in \Pi_P \}.
\end{equation}
\end{enumerate}
\end{lemma}
\begin{proof}
  We change coordinates so that $P = (1:0: \ldots: 0)$.  The
  $6 \times 6$ Pfaffians defining $X$ are cubic forms in
  $v_1, \ldots, v_9$.  In case (i) they have degree at most $1$ in
  $v_1$. It follows that their partial derivatives vanish at $P$, and
  hence $T_P X = \PP^8$.

  In case (ii) we make a further change of coordinates so that
  \begin{equation}
    \label{std0}
    \phi = v_1 \wedge (v_6 \wedge v_7 + v_8 \wedge v_9)
    + (\text{terms not involving } v_1).
  \end{equation}
  Then $\Pi_P = \{ v_6 = v_7 = v_8 = v_9 = 0 \} \subset \PP^8$.  Let
  $A$ be the alternating matrix of linear forms corresponding to
  $\phi$.  To find a $6 \times 6$ leading submatrix of $A = (A_{ij})$
  whose Pfaffian has degree $2$ in $v_1$, we must keep the rows and
  columns indexed by $r,s,6,7,8,9$ for some
  $2 \leqslant r < s \leqslant 5$. Such a Pfaffian then takes the form
  $A_{rs} v_1^2 + (\text{terms of lower degree in $v_1$)}$. It follows
  that $T_P X$ is defined by the vanishing of the $A_{rs}$ for
  $2 \leqslant r < s \leqslant 5$. Since the linear forms
  $A_{12}, \ldots, A_{15}$ are identically zero, the tangent space is
  also as described in~\eqref{eqn:tgt}.
\end{proof}

The next lemma, and the proof of Theorem~\ref{thm:discr} which follows
it, are based on arguments in \cite{RS}, specifically the proofs of
Proposition 2.12, Lemma 3.1 and Lemma 3.2.  Recall that in the
introduction we said that trivectors are equivalent if they are in the
same orbit for the natural action of $K^\times \times \GL_9(K)$.

\begin{lemma}
\label{lem:B}
Let $B \subset \wedge^3 V$ be the subspace of trivectors whose
corresponding alternating matrix has top left $3 \times 3$ submatrix
identically zero.  Let $\phi \in \wedge^3 V$ define $X \subset
\PP^8$. Then
\[ \text{$\phi$ is equivalent to an element of $B$} \iff \text{$X$ is
    not a smooth surface.} \] Moreover, if $\phi \in B$ and
$\Lambda = \{ (*:*:*:0:0:0:0:0:0) \} \subset \PP^8$ then
$\Lambda \cap X \subset \Lambda$ has codimension at most $1$, and
every $P \in \Lambda \cap X$ has $\dim T_P X > 2$.
\end{lemma}
\begin{proof}
  ``$\Rightarrow$'' We prove the ``moreover'' statement.  First
  $\Lambda \cap X \subset \Lambda$ is defined by the vanishing of a
  single cubic form (the bottom right $6 \times 6$ Pfaffian) and so
  has codimension at most $1$.  It therefore suffices to show that if
  $P \in X$ and $Q,R \in \PP^8$ with $P,Q,R$ not collinear and
  \[ \phi(P,Q,-) = \phi(P,R,-) = \phi(Q,R,-) = 0\] then
  $\dim T_P X > 2$. By Lemma~\ref{lem:tgtspace}(i) we may assume that
  $\rank \phi(P,-,-) = 4$. We change coordinates so that
  $P = (1:0: \ldots:0)$ and $\phi$ is given by~\eqref{std0}.  Since
  $Q,R \in \Pi_P$, and $P,Q,R$ are not collinear, we may further
  suppose that $Q = (0:1:0: \ldots:0)$ and
  $R = (0:0:1:0: \ldots : 0)$. We saw in the proof of
  Lemma~\ref{lem:tgtspace} that the tangent space $T_P X$ is defined
  by the vanishing of the linear forms $A_{rs}$ for
  $2 \leqslant r < s \leqslant 5$.  However one of these forms is
  $A_{23}$, which is identically zero by our assumption
  $\phi(Q,R,-) = 0$. Therefore $\dim T_P X > 2$.
  In particular $X$ is not a smooth surface. \\
  ``$\Leftarrow$'' By Lemma~\ref{lem:dim2} there exists $P \in X$ with
  $\dim T_P X > 2$. We make a change of coordinates so that
  $P = (1:0: \ldots :0)$.

  First we suppose that $\rank \phi(P,-,-) < 4$. We may assume that
  \[ \phi = \varepsilon (v_1 \wedge v_8 \wedge v_9) + (\text{terms not
      involving } v_1), \] where $\varepsilon = 0$ or $1$. Let $W$ be
  the vector space of $6 \times 6$ alternating matrices
  $(\lambda_{rs})$ satisfying
  $\sum_{2 \leqslant r < s \leqslant 7} \lambda_{rs} A_{rs} = 0$.
  Since the $A_{rs}$ are linear forms in $v_2, \ldots, v_9$ we have
  $\dim W \geqslant 7$. By Lemma~\ref{lem:cod6} with $(k,n) = (2,6)$
  the locus of points where a generic $6 \times 6$ alternating matrix
  has rank at most $2$ has codimension $6$.  Therefore $W$ contains a
  matrix of rank $2$. Then, by a change of coordinates, we may suppose
  that $A_{23} = 0$ and so $\phi \in B$.

  If $\rank \phi(P,-,-) = 4$ then we follow a similar argument.  We
  may assume that $\phi$ takes the form~\eqref{std0}.  Let $W$ be the
  vector space of $4 \times 4$ alternating matrices $(\lambda_{rs})$
  satisfying
  $\sum_{2 \leqslant r < s \leqslant 5} \lambda_{rs} A_{rs} = 0$.
  Since $T_P X$ is defined by the vanishing of these $A_{rs}$, our
  assumption $\dim T_P X > 2$ gives $\dim W \geqslant 1$.  If $W$
  contains a matrix of rank $2$ then we are done as before.  Otherwise
  (by the special case $(k,n) = (2,4)$ of Lemma~\ref{lem:cod6}) we
  have $\dim W = 1$ and $W$ is spanned by a matrix of rank~$4$.  By a
  change of coordinates we may suppose that $A_{23} = A_{45}$.
  However, since $A$ comes from a trivector, $A_{23}$ does not involve
  $v_2$ or $v_3$, and $A_{45}$ does not involve $v_4$ or $v_5$. The
  equality $A_{23} = A_{45}$ therefore forces that $\phi$ has no terms
  $v_i \wedge v_j \wedge v_k$ for $i,j,k \in \{2,3,4,5\}$. The
  $A_{rs}$ for $2 \leqslant r < s \leqslant 5$ are now linear forms in
  $v_6, v_7, v_8, v_9$ only, contradicting that $\dim W = 1$.
\end{proof}

\begin{ProofOf}{Theorem~\ref{thm:discr}}
  We showed in Lemma~\ref{lem:B} that the trivectors which do {\em
    not} define a smooth surface are those equivalent to an element
  of the subspace $B \subset \wedge^3 V$.  Let $Z$ be the image of the
  morphism
  \[ \GL(V) \times B \to \wedge^3 V; \quad (g,\phi) \mapsto
    g(\phi). \] Since $\GL(V)$ and $B$ are irreducible varieties, so
  too is $Z$. It remains to show that $Z$ is a hypersurface.

  We may also describe $Z$ as the image under the first projection of
  \[ \EE = \{ \, (\phi,U) \in \wedge^3 V \times \Gr(6,V) \, | \, \phi
    \in \wedge^3 U + \wedge^2 U \otimes (V/U) \, \}. \] Since
  $\Gr(6,V)$ is projective, we know that $Z \subset \wedge^3 V$ is
  Zariski closed.  We compute its dimension.  The fibres of the second
  projection $\pr_2 : \EE \to \Gr(6,V)$ are translates of $B$ under
  the action of $\GL(V)$.  We claim that the first projection
  $\pr_1 : \EE \to Z$ generically has zero-dimensional fibres. Then
  $\dim Z = \dim \EE = \dim B + \dim \Gr(6,V) = 65 + 18 = 83 = \dim
  \wedge^3 V - 1$ as required.

  The claim about $\pr_1$ is established in the proof of
  \cite[Proposition 2.12]{RS}.  However it is sufficient (and perhaps
  simpler) to exhibit a single $\phi \in Z$ with $\pr_1^{-1} (\phi)$
  finite.  We take $\phi$ to be the first entry in~\cite[Table 6]{EV},
  i.e.
  \[ \phi = [149]+[168]+[239]+[258]+[267]+[348]+[357]+[456].\] We
  checked by computer algebra that $X = X_\phi$ is the image of the
  morphism $\alpha : \PP(1,1,2) \to \PP^8$ given by
  \begin{align*}
    (x:y:z) \mapsto ( x^6 : x^5 y : x^4 y^2 : x^4 z &: x^2 y^4 + x^3 y z :
    x^2 y^2 z : \\ & y^6 + 3 x y^3 z + x^2 z^2 : y^4 z + 2 x y z^2 : -z^3 ).
  \end{align*}
  Then $X \setminus \{v_1 = 0\} \isom \mathbb{A}^2$ and
  $X \cap \{v_1 = 0\}$ is the cuspidal plane cubic
  \[\{ \alpha(0:*:*) \} = \{ v_1 = \ldots = v_6 = v_7^2 v_9 + v_8^3 =
    0 \}. \] The latter is the singular locus of $X$.  The only
  $2$-plane that meets this singular locus in a curve, is the
  $2$-plane spanned by the singular locus. It follows by the final
  part of Lemma~\ref{lem:B} that $\#\pr_1^{-1} (\phi)=1$.
\end{ProofOf}

The following lemma is a first step towards our normal forms
algorithm.
\begin{lemma}
\label{lem:firstmoves}
Let $\phi \in \wedge^3 V$ define $X \subset \PP^8$. Let $P \in X$ with
$\dim T_P X = 2$. Then we may change coordinates so that
$P=(1:0: \ldots :0)$ and
\begin{equation}
  \label{eqn:firstmoves} \phi = v_2 \wedge v_3 \wedge v_4
  + v_5 \wedge (v_2 \wedge \ell_2
  + v_3 \wedge \ell_3 + v_4 \wedge \ell_4) + \sum_{i=1}^5 v_i \wedge q_i,
\end{equation}
for some $\ell_2,\ell_3,\ell_4 \in \langle v_6, \ldots, v_9 \rangle$
and $q_1, \ldots, q_5\in \wedge^2 \langle v_6, \ldots, v_9 \rangle$.
Moreover, $T_P X \not\subset \Pi_P$, where $\Pi_P$ is the linear
subspace defined in~\eqref{def:Pi_P}.
\end{lemma}

\begin{proof}
  We first change coordinates so that $P = (1:0: \ldots: 0)$ and
  \begin{equation}
  \label{std2}
    \phi = v_1 \wedge q_1 + (\text{terms not involving } v_1).
  \end{equation}
  for some $q_1 \in \wedge^2 \langle v_6,v_7,v_8,v_9 \rangle$.  As
  seen in the proof of Lemma~\ref{lem:tgtspace}, the tangent space
  $T_P X$ is defined by the vanishing of the linear forms $A_{ij}$ for
  $2 \leqslant i < j \leqslant 5$. Since $\dim T_P X = 2$, these $6$
  linear forms are linearly independent, and so cannot all belong to
  $\langle v_1,v_6,v_7,v_8,v_9 \rangle$.  Therefore, at least one of
  the monomials $[234]$, $[235]$, $[245]$, $[345]$ appears in $\phi$
  with non-zero coefficient.  We change basis for
  $U = \langle v_2, v_3, v_4, v_5 \rangle$ so that, of these
  monomials, only $[234]$ appears.  In working out the required
  transformation it is helpful to identify $\wedge^3 U \cong U^*$.
  
  Since the monomial $[234]$ appears, we can make substitutions for
  $v_2,v_3,v_4$ to eliminate all terms of degree $2$ in $v_2,v_3,v_4$.
  Since $\rank q_1 = 4$, we can also make a substitution for $v_1$ to
  eliminate all terms of degree $3$ in $v_6,v_7,v_8,v_9$. The
  trivector is then in the required form.

  The final part follows since
  \begin{equation}
      \label{eqn:mytgt}
    T_P X = \{ v_2 = v_3 = v_4 = \ell_2 = \ell_3 = \ell_4 = 0 \} \end{equation}
  and \[ \Pi_P = \{ v_6 = v_7 = v_8 = v_9 = 0 \}. \qedhere \]
\end{proof}

Since no abelian surface contains a rational curve, the next lemma
follows from Theorem~\ref{thm:trivec_to_jac}.  To avoid a circular
argument, we give a direct proof.

\begin{lemma}
\label{lem:noline}
If $\phi \in \wedge^3 V$ defines a smooth surface $X \subset \PP^8$
then $X$ does not contain a line.
\end{lemma}
\begin{proof}
  Suppose that $X$ contains the line $PQ$.  We first suppose that
  $\phi(P,Q,-) = 0$. We change coordinates as in
  Lemma~\ref{lem:firstmoves}. Then
  \[ PQ \subset T_P X \cap \Pi_P = \{ (*:0:0:0:*:0:0:0:0) \}. \] Since
  $Q \in X$ it follows by~\eqref{eqn:firstmoves} that
  $\rank(v_2 \wedge \ell_2 + v_3 \wedge \ell_3 + v_4 \wedge \ell_4 +
  q) \leqslant 4$ for some
  $q \in \wedge^2 \langle v_6, \ldots, v_9 \rangle$, and hence that
  $\ell_2,\ell_3,\ell_4$ are linearly dependent.  In view
  of~\eqref{eqn:mytgt} this contradicts that $\dim T_P X = 2.$

  We may now suppose that $\phi(P,Q,-) \not= 0$.  We change
  coordinates so that $P=(1:0: \ldots :0)$, $Q =(0:1:0: \ldots : 0)$
  and
  \[ \phi = v_1 \wedge v_2 \wedge v_3 + v_1 \wedge q_1 + v_2 \wedge
    q_2 + r, \] for some
  $q_1,q_2 \in \wedge^2 \langle v_3, \ldots, v_9 \rangle$ and
  $r \in \wedge^3 \langle v_3, \ldots, v_9 \rangle$.  Making
  substitutions for $v_1$ and $v_2$ we may suppose that
  $q_1,q_2 \in \wedge^2 \langle v_4, \ldots, v_9 \rangle$.  By
  Lemma~\ref{lem:tgtspace}(i) we have $\rank \phi(R,-,-) = 4$ for all
  $R \in PQ$. We may therefore suppose that $q_1 = v_4 \wedge v_5$ and
  $q_2 = v_4 \wedge v_6$. Thus $\phi$ takes the form
  \begin{equation*}
    \phi = [123] + [145] + [246] + (\text{terms not involving $v_1$ or $v_2$}).
  \end{equation*}

  To complete the proof we show that some point on the line $PQ$ is
  singular as a point on $X$.  Let $R \in PQ$, say
  $R = (\la:\mu:0: \ldots : 0)$. Then
  \[ \Pi_R = \{ \la v_2 - \mu v_1 = v_3 = v_4 = \la v_5 + \mu v_6 = 0
    \}, \] and $T_R X$ is defined by the vanishing of the linear forms
  \[ \la A_{67} - \mu A_{57}, \,\, \la A_{68} - \mu A_{58}, \,\,
    \la A_{69} - \mu A_{59}, \,\, A_{78}, \,\, A_{79}, \,\, A_{89}.
  \]
  These are $6$ linear forms in $v_3, \ldots, v_9$. We arrange the
  coefficients in a $6 \times 7$ matrix. The kernel of this matrix
  contains the vector
  \[ (v_3, \ldots, v_9) = ( 0, 0, \mu a_{789}, -\la a_{789},
    \la a_{689} - \mu a_{589}, -\la a_{679} + \mu a_{579},
    \la a_{678} - \mu a_{578}), \]
  where $\phi = \sum_{i<j<k} a_{ijk} [ijk]$.
  The vector of $6 \times 6$ minors of the matrix
  (with the usual alternating pattern of signs)
  must be a scalar multiple of this vector. The scalar is a binary
  quadratic form in $\la$ and $\mu$. Selecting $(\la:\mu) \in \PP^1$ a
  root of this binary quadratic form gives a point $R \in X$ with
  $\dim T_R X > 2$.  This contradicts that $X$ is a smooth surface.
\end{proof}

The following is a useful consequence of Lemma~\ref{lem:B}.
\begin{lemma}
\label{set=sch}
Let $\phi \in \wedge^3 V$ define $X \subset \PP^8$. If $X$ contains no
rational curves then it is a smooth surface. In particular, if a
trivector defines an abelian surface set-theoretically, then it also
defines it scheme-theoretically.
\end{lemma}
\begin{proof}
  We show that if $X$ is not a smooth surface then it contains a
  rational curve. By Lemma~\ref{lem:B} we may write
  $\phi = \sum_{i=1}^3 v_i \wedge q_i + r$ where
  $q_i \in \wedge^2 \langle v_4, \ldots, v_9 \rangle$ and
  $r \in \wedge^3 \langle v_4, \ldots, v_9 \rangle$.  Then
  $\Gamma = X \cap \{ v_4 = \ldots = v_9 = 0 \}$ is defined by the
  vanishing of a cubic form $p(v_1,v_2,v_3)$ arising as the bottom
  right $6 \times 6$ Pfaffian. If $\Gamma$ does not contain a rational
  curve, then it must be a non-singular plane cubic. Since we are
  working over an algebraically closed field, we may change
  coordinates, first so that $(v_1: v_2: v_3) = (1:0:0)$ is a point on
  $\Gamma$ with tangent line $\{ v_2 = 0\}$, and then so that
  $q_1 = q_1'$, $q_2 = v_4 \wedge v_5 + q_2'$ and
  $q_3 = v_4 \wedge v_6 + v_5 \wedge v_7 + q_3'$ where
  $q_1',q_2',q_3' \in \wedge^2 \langle v_6, v_7,v_8,v_9 \rangle$.  The
  second change of coordinates relies on the fact that
  $p(v_1,v_2,v_3)$ has a non-zero coefficient of $v_1^2 v_2$, but has
  no terms $v_1^3$ or $v_1^2 v_3$, and has no linear factor.  Let $A$
  be the $9 \times 9$ alternating matrix of linear forms associated to
  $\phi$. A calculation shows that $X$ contains $\Gamma'$ defined by
  $v_6=v_7=v_8=v_9 = A_{89}=0$ and
  \[ \rank \begin{pmatrix} A_{63} & A_{68} & A_{69} \\
      A_{73} & A_{78} & A_{79} \end{pmatrix} \leqslant 1. \] Since
  $\Gamma'$ is a (possibly degenerate) twisted cubic, it follows that
  $X$ contains a rational curve.
  
  The final part of the lemma follows since an abelian variety
  contains no rational curves.
\end{proof}

\section{The normal forms algorithm}
\label{sec:normalforms}

In this section we give our algorithm for putting a trivector into one
of the three normal forms listed in Theorem~\ref{thm:listnormalforms}.
We continue to work over an algebraically closed field $K$, although
it should be noted that the algorithm itself (as opposed to the proof
that it is correct) works over any field $K$.

\begin{lemma}
\label{lem:start_of_alg}
Let $\phi \in \wedge^3 V$ define $X \subset \PP^8$. Let $P \in X$ with
$\dim T_P X=2$.  Then we may change coordinates so that
$P = (1:0: \ldots : 0)$ and
 \begin{equation}
  \label{semi-normal-form}
    \begin{aligned} \phi = v_2 \wedge v_3 \wedge v_4
  & + v_5 \wedge (m_{11} \wedge v_7 + m_{12} \wedge v_8 + m_{13} \wedge v_9) \\
  & + v_6 \wedge (m_{21} \wedge v_7 + m_{22} \wedge v_8 + m_{23} \wedge v_9) \\  
  & + \ell_7 \wedge v_8 \wedge v_9 + v_7 \wedge \ell_8 \wedge v_9
    + v_7 \wedge v_8 \wedge \ell_9,
  \end{aligned}
  \end{equation}
  for some $m_{11}, m_{12}, m_{13} \in \langle v_2, v_3, v_4 \rangle$
  and
  $m_{21}, m_{22}, m_{23}, \ell_7,\ell_8,\ell_9 \in \langle v_1,
  \ldots, v_5 \rangle$.
\end{lemma}
\begin{proof}
  We change coordinates as in Lemma~\ref{lem:firstmoves}.  Since
  $\dim T_P X = 2$ we know that
  $\ell_2,\ell_3,\ell_4 \in \langle v_6, \ldots, v_9 \rangle$ are
  linearly independent.  We change coordinates so that they span
  $\langle v_7, v_8, v_9 \rangle$.  The trivector is then in the
  required form.
\end{proof}

Theorem~\ref{thm:trivec_alg} is a special case of the following
theorem, since the normal forms listed are the same as those in
Theorem~\ref{thm:listnormalforms}. Let $\Pi_P$ be as defined
in~\eqref{def:Pi_P}.

\begin{theorem}
\label{thm:normalforms-new}
Let $\phi \in \wedge^3 V$ define $X \subset \PP^8$. Let $P \in X$ with
$\dim T_P X = 2$. Then the following are equivalent:
\begin{enumerate}
\item $C_P = \Pi_P \cap X$ is an irreducible curve that spans $\Pi_P$.
\item $T_P X \cap X = \{ P \}$.
\item $X$ contains no lines through $P$. 
\item We may change coordinates so that $P=(1:0: \ldots :0)$ and
  $\phi$ takes the form~\eqref{semi-normal-form}, with $M=(m_{ij})$
  and $\ell_7,\ell_8,\ell_9$ as specified in one of the three cases
  $d=0,1,2$ listed below.
  \end{enumerate}
  \[ \begin{array}{r@{\qquad}c@{\qquad}l} \text{Case $d = 0$}: & M
      = \begin{pmatrix} v_2 & v_3 & v_4 \\ v_1 & v_2 &
        v_3 \end{pmatrix}, & \begin{aligned}
        \ell_7 &= v_1 + a_2 v_2 - a_1 v_5, \\
        \ell_8 &= a_4 v_2 + a_6 v_3 - a_3 v_5, \\
        \ell_9 &= a_8 v_3 + a_{10} v_4 - a_5 v_5.
      \end{aligned} \vspace{3ex} \\
       \text{Case $d = 1$}: &
  M = \begin{pmatrix} v_2 & v_3 & v_4 \\ v_1 & v_4 & v_5 \end{pmatrix},
& \begin{aligned}
  \ell_7 &= v_1 + \beta_2 v_2 + a_1 v_5, \\ 
  \ell_8 &= a_5 v_2 - \gamma_8 v_3 - \gamma_6 v_4, \\
  \ell_9 &= a_3 v_2  -\gamma_4 v_4 - \gamma_2 v_5.
\end{aligned} \vspace{3ex} \\
  \text{Case $d = 2$}: & M = \begin{pmatrix}
  v_2 & v_3 & v_4 \\ v_1 & v_2 & v_5 \end{pmatrix},
& \begin{aligned}
  \ell_7 &= v_1 + \gamma_2 v_2 - a_1 v_5, \\ 
  \ell_8 &= \gamma_4 v_2 + \gamma_6 v_3 - a_3 v_5, \\
  \ell_9 &= -a_5 v_3 - \beta_4 v_4 - \beta_2 v_5. 
\end{aligned}
     \end{array} \]
   Moreover, if $X$ is a smooth surface or $C_P$ is a smooth curve then
   the conditions (i), (ii), (iii), (iv) are satisfied.
\end{theorem}

\begin{proof}
  We change coordinates as in Lemma~\ref{lem:start_of_alg}. We claim
  that each of the geometric conditions (i), (ii) and (iii) imply
  \begin{quote}
    (v) the linear forms in the second row of $M$ are linearly
    independent, and the same is true when we add any multiple of the
    first row to the second row.
  \end{quote}
  We are free to perform column operations on $M$, since this
  corresponds to changing basis for $\langle v_7,v_8,v_9 \rangle$. We
  may also add any multiple of the first row to the second row, since
  this corresponds to a substitution of the form
  $v_5 \leftarrow v_5 + c v_6$. This could introduce terms of degree
  $3$ in $v_6,\ldots,v_9$ but, as in the proof of
  Lemma~\ref{lem:firstmoves}, we eliminate these by making a
  substitution for $v_1$.  Since $\dim T_P X = 2$ we know that the
  entries of the first row of $M$ are linearly independent, and that
  some entry in the second row has a non-zero coefficient of $v_1$.
  By column operations we may suppose that $m_{21}$ involves $v_1$,
  but $m_{22}$ and $m_{23}$ do not.
  
  If condition (v) is not satisfied then we may reduce to the case
  where $m_{23} = 0$, but $m_{21}, m_{13} \not= 0$.
  Lemma~\ref{lem:eqns_for_C} below shows that
  $C_P \subset \{m_{21} m_{13} = 0\}$. This contradicts (i).  Moreover
  $X$ contains the line $\{ (*:0:0:0:0:*:0:0:0) \}$, which contradicts
  (ii) and (iii).  Therefore each of (i), (ii) and (iii) imply (v).
    
  Next we show that (v) implies (iv).  We start by making
  substitutions for $v_2, v_3, v_4$ so that the first row of $M$ is
  $(v_2,v_3,v_4)$.  This may introduce a coefficient in front of the
  term $[234]$.  We will deal with this later.

  We now split into cases. First we suppose that $m_{22}$ and $m_{23}$
  do not involve $v_5$.  By column operations (and then making
  substitutions for $v_3,v_4$ to preserve that the first row is
  $(v_2,v_3,v_4)$) we may suppose that $m_{23}$ does not involve
  $v_2$. The second row of $M$ is now
  $(a v_1 + \ldots, b v_2 + \ldots, c v_3 + \ldots)$ for some
  constants $a,b,c$.  We have already remarked that since
  $\dim T_P X = 2$ we have $a \not= 0$.  We claim that $b \not= 0$ and
  $c \not= 0$. Indeed, if $b=0$ then then last two columns of $M$
  would only involve $v_3$ and $v_4$, whereas if $c = 0$ then the last
  column of $M$ would only involve $v_4$.  Both of these possibilities
  contradict (v). We now make substitutions for $v_3, v_2, v_1$ (in
  that order) so that $M$ has second row $(v_1,v_2,v_3)$, at each
  stage making column operations to preserve that the first row is
  $(v_2,v_3,v_4)$. The matrix $M$ is now as specified in the case
  $d=0$.

  We return to the case where at least one of $m_{22}$ and $m_{23}$
  does involve $v_5$.  By column operations (and then making
  substitutions for $v_3,v_4$ to preserve that the first row is
  $(v_2,v_3,v_4)$) we may suppose that $m_{22}$ does not involve
  $v_5$. Adding a multiple of the first row to the second row we may
  suppose that $m_{22}$ does not involve $v_3$. We make a substitution
  for $v_5$ so that $m_{23} = v_5$. We then revisit the penultimate
  paragraph of the proof of Lemma~\ref{lem:firstmoves} to eliminate
  any terms of degree $2$ in $v_2,v_3,v_4$ or of degree $3$ in
  $v_7,v_8,v_9$.

  Again we split into cases.  If $m_{22}$ does not involve $v_2$ then
  the second row of $M$ is $(a v_1 + \ldots, b v_4, v_5)$ for some
  constants $a,b$, which must be non-zero for the same reasons as
  before.  Otherwise the second row of $M$ is
  $(a v_1 + \ldots, b v_2 + \ldots, v_5)$ for some non-zero constants
  $a,b$. In the first case we replace $v_3$ by $b v_3$, and divide the
  second column by $b$.  In the second case we make a substitution for
  $v_2$ so that $m_{22} = v_2$, and then perform column operations to
  preserve that $m_{11} = v_2$. In both cases we then make a
  substitution for $v_1$ so that $m_{21} = v_1$. The matrix $M$ is now
  as specified in the case $d=1$ or $d=2$.

  For the next steps we treat all three cases $d=0,1,2$ together.

  Since $q_1$ in~\eqref{std2} has rank $4$ we know that
  $\ell_7 = c x_1 + \ldots$ with $c \not= 0$.  We divide each of
  $v_7, v_8, v_9$ by $c$, and then multiplying $\phi$ through by
  $c$. This preserves $M$, but reduces us to the case $c=1$.  We then
  make a substitution of the form $v_6 \leftarrow v_6 + a v_8 + b v_9$
  so that $\ell_8$ and $\ell_9$ do not involve $v_1$.

  Some of the earlier steps may have introduced a coefficient
  ($\lambda$ say) in front of the monomial $[234]$. We reduce to the
  case $\lambda = 1$ as follows.  In the case $d=0$ we rescale
  $v_1, \ldots, v_9$ by
  \[ \lambda^2, \lambda, 1, \lambda^{-1}, \lambda^2, \lambda, 
  \lambda^{-2}, \lambda^{-1}, 1, \] and then divide $\phi$ through by
  $\lambda$. In cases $d=1$ and $d=2$ we rescale $v_1, \ldots, v_9$ by
  \[ \lambda, 1, \lambda^{-1}, 1, \lambda, 1, \lambda^{-1}, 1,
    \lambda^{-1}. \] These transformations preserve $M$, and preserve
  that $c=1$, but reduce us to the case $\lambda = 1$.

  Finally we make substitutions
  $v_5 \leftarrow v_5 + a v_7 + b v_8 + c v_9$ and
  $v_6 \leftarrow v_6 + e v_7$ so that $\ell_7, \ell_8, \ell_9$ have
  take the form specified.  For example, when $d=0$, this means that
  we arrange that $\ell_7$ has no terms $v_3,v_4$, that $\ell_8$ has
  no term $v_4$, and that $\ell_9$ has no term $v_2$.  If terms of
  degree $3$ in $v_6,\ldots,v_9$ are introduced then, as in the proof
  of Lemma~\ref{lem:firstmoves}, we eliminate these terms by making a
  substitution for $v_1$.

  Our trivector is now in one of the three normal forms specified in
  the statement of the theorem. This completes the proof that (v)
  implies (iv). It remains to show that (iv) implies each of the
  geometric conditions (i), (ii) and (iii).
  
  Condition (i) is established in
  Lemma~\ref{lem:embC} below. 
  
  To prove condition (ii) we suppose that $Q \in T_P X \cap X$. Since
  $Q \in T_P X$ we can write $Q = (\alpha:0:0:0:\beta:\gamma:0:0:0)$.
  Since $Q \in X$ it follows by~\eqref{semi-normal-form} that
  \[ (\beta m_{11} + \gamma m_{21}) \wedge v_7 + (\beta m_{12} +
    \gamma m_{22}) \wedge v_8 + (\beta m_{13} + \gamma m_{23}) \wedge
    v_9 + q \] has rank at most $4$ for some
  $q \in \wedge^2 \langle v_6,v_7,v_8,v_9 \rangle$. Therefore the
  $\beta m_{1j} + \gamma m_{2j}$ for $j=1,2,3$ are linearly
  dependent. Inspection of the three possibilities for $M$ shows that
  $\beta = \gamma = 0$.  Therefore $Q = P$ as required.

  Condition (iii) follows immediately from condition (ii), since any
  line though $P$ contained in $X$ must also be contained in $T_P X$.

  For the final part of the theorem we note that if $X$ is a smooth
  surface then condition (iii) is satisfied by Lemma~\ref{lem:noline}.
  If instead $C_P$ is a smooth curve, then we claim that condition (v)
  holds.  We suppose for a contradiction that (v) does not hold.  As
  before, we may suppose that $m_{23} = 0$.  Then
  $L = \{ m_{13} = m_{21} = m_{22} = 0 \} \subset \PP^4$ is a line
  contained in $S = \{ \rank M \leqslant 1 \} \subset \PP^4$.
  Considering the $2 \times 2$ minors of $M$ shows that for each point
  of $Q \in L$ we have $\dim T_QS \geqslant 3$.  By
  Lemma~\ref{lem:eqns_for_C} the curve $C_P$ is the intersection of
  $S$ and a hypersurface $\{q=0\}$, and so is singular at all points
  in $L \cap \{q=0\}$. This is the required contradiction.
\end{proof}

For a trivector in normal form, the curve $C_P$ may be described as
follows.
\begin{lemma}
\label{lem:eqns_for_C}
Let $\phi \in \wedge^3 V$ be a trivector of the
form~\eqref{semi-normal-form} defining $X \subset \PP^8$. Suppose that
$(m_{11},m_{12},m_{13}) = (v_2,v_3,v_4)$. Then
$C_P = X \cap \{v_6=v_7=v_8=v_9 = 0\}$ has equations
 \[ \rank M \leqslant 1 \,\, \text{ and } \,\, v_5^2 = v_2 \ell_7
  + v_3 \ell_8 + v_4 \ell_9. \]
\end{lemma}
\begin{proof}
  This is proved by writing down the alternating matrix of linear
  forms, setting $v_6 = v_7 = v_8 = v_9 = 0$, and then computing the
  $6 \times 6$ Pfaffians.
\end{proof}

\begin{lemma}
\label{lem:embC}
Let $C$ be a (not necessarily smooth) hyperelliptic curve with affine
equation $y^2 + h(x)y = f(x)$ where $\deg h \leqslant 2$ and
$\deg f = 5$. Suppose that $f(x) = f_1(x)f_2(x)$ where $f_1,f_2$ are
monic, $d = \deg f_1 = 0, 1$ or $2$, and the coefficients are labelled
as in Theorem~\ref{thm:listnormalforms}.  Let $\phi \in \wedge^3 V$ be
the corresponding trivector in normal form, say defining
$X \subset \PP^8$. Let $P = (1:0: \ldots : 0) \in X$. Then $C_P$ is
the image of~$C$ embedded in~$\PP^4$ via
\[ (v_1: \ldots: v_5) = \left\{ \begin{array}{ll}
  (x^3: x^2:  x: 1: y)        & \text { if } d = 0, \\
  (xy/f_1: y/f_1: 1: x: x^2)  & \text { if } d = 1, \\
  (x^2:  x: 1: y/f_1: xy/f_1) & \text { if } d = 2.
\end{array} \right. \]
In particular $C_P$ is an irreducible curve that spans $\Pi_P$.
\end{lemma}
\begin{proof}
  The equations for $C_P$ are as given in Lemma~\ref{lem:eqns_for_C},
  with $M$ and $\ell_7,\ell_8,\ell_9$ as specified in
  Theorem~\ref{thm:normalforms-new}.  The lemma is proved by direct
  calculation.
\end{proof}

\begin{remark}
\label{rem:Cinfo}
Suppose that the curve $C$ in Lemma~\ref{lem:embC} is smooth.  Let
$P_1, \ldots, P_d \in C$ be the points with $f_1 = y = 0$, and write
$\overline{P}_1, \ldots, \overline{P}_d$ for their images under the
hyperelliptic involution. Then the functions used to embed
$C \subset \PP^4$ in Lemma~\ref{lem:embC} are bases for the
Riemann-Roch space $\LL(D)$, where
\[ D = 6.\infty, \quad 5.\infty + \overline{P}_1, \quad 4.\infty +
  \overline{P}_1 + \overline{P}_2, \] according as $d=0,1,2$. The
embedding is therefore by a complete linear system of degree $6$.
Moreover this embedding maps $\infty$ to $P$, so $P$ is a Weierstrass
point.
\end{remark}

We prove the implication ``$\Leftarrow$'' in
Theorem~\ref{thm:trivec_to_jac}.

\begin{lemma}
\label{lem:showCsmooth}
Let $\phi \in \wedge^3 V$ define a smooth surface $X \subset \PP^8$.
Let $P \in X$ and $\Pi_P = \{ Q \in \PP^8 | \phi(P,Q,-) = 0 \}$.  Then
$C_P = \Pi_P \cap X$ is a smooth curve of genus~$2$ embedded in
$\Pi_P \isom \PP^4$ by a complete linear system of degree $6$, and
$P \in C_P$ is a Weierstrass point.
\end{lemma}
\begin{proof}
  By Theorem~\ref{thm:trivec_alg} we may suppose that $\phi$ is in
  normal form and $P = (1:0: \ldots: 0)$.  Lemma~\ref{lem:embC} shows
  that $C_P$ is an irreducible curve.  If it is not smooth then there
  exists $Q \in C_P$ with $T_Q X \subset \Pi_P$.  By the last part of
  Lemma~\ref{lem:firstmoves} we have $P \not= Q$.  Then $\Pi_P$
  contains the lines $PQ$ and $T_Q C_Q$.  If these are distinct then
  $\phi(R,S,-)=0$ for all $R,S$ in the $2$-plane they span,
  contradicting Lemma~\ref{lem:B}. If they are equal then
  $P \in X \cap T_Q X$, contradicting
  Theorem~\ref{thm:normalforms-new}(ii).

  We have now shown that $C_P$ is smooth. It follows that the
  birational morphism $C \to C_P$ in Lemma~\ref{lem:embC} is an
  isomorphism, since the inverse is a rational map from a smooth curve
  to a projective variety. Therefore $C$ is a smooth curve of genus
  $2$. The proof is completed by Remark~\ref{rem:Cinfo}.
\end{proof}

\section{Intersecting theta divisors}
\label{sec:int}

In this section we prove Theorem~\ref{thm:trivec_to_jac}.  Let
$\phi \in \wedge^3 V$ define a smooth surface $X \subset \PP^8$.  If
$P \in X$ is fixed, then mapping $Q \mapsto C_P \cdot C_Q$ gives a
family of degree $2$ divisors on $C_P$ parametrised by $X$. We use
this to identify $X$ with the Jacobian of $C_P$. First we must show
that if $P,Q \in X$ are distinct points, then the curves $C_P$ and
$C_Q$ (which turn out to be theta divisors) meet in a pair of
points. In other words, the linear subspace $\Pi_P \cap \Pi_Q$ (which
turns out to be a line) meets $X$ in a pair of points.

\begin{Definition}
\label{def:phi-orthog}
Let $L \subset \PP^8$ be a linear subspace.  The $\phi$-orthogonal
subspace is
$M = \{ Q \in \PP^8 | \phi(P,Q,-)=0 \text{ for all } P \in L \}$.
\end{Definition}    

We note some special cases of this definition. If $P \in X$ is a point
then $\{P\}$ has $\phi$-orthogonal subspace $\Pi_P$, whereas if
$P,Q \in X$ are distinct points then the line $PQ$ has
$\phi$-orthogonal subspace $\Pi_P \cap \Pi_Q$.

We use the next two lemmas to define an involution on the Hilbert
scheme of pairs of points on $X$. These results are simpler to state
if we assume that $X$ is a smooth surface. We delay making this
assumption, since the more general results are needed for the proof of
the implication ``$\Rightarrow$'' in Theorem~\ref{thm:trivec_to_jac}.

\begin{lemma} \label{lem:linesgeneral} Let $\phi \in \wedge^3 V$
  define $X \subset \PP^8$.  Let $L$ be a line in $\PP^8$ that is not
  contained in $X$, but meets $X$ in at least two points (counted with
  multiplicity).
  
  Let $M$ be the $\phi$-orthogonal subspace of $L$.  Then
  $\dim M \geqslant 1$, and if $\dim M >1$, then $L \subset M$ and
  $\dim T_P X > 2$ for all $P \in X \cap M$.
\end{lemma}
\begin{proof}
  We write $L = P_1 P_2$ where $P_1 \in X$ and either $P_2 \in X$ or
  $P_2 \in T_{P_1}X$.
  
  If $\phi(P_1,P_2,-) = 0$ then we have $L \subset M$. If
  $\dim M > 1$, then for all $P_3 \in M \setminus L$ we have
  $\phi(Q,R,-) = 0$ for all $Q,R$ in the $2$-plane spanned by
  $P_1,P_2,P_3$. It follows by Lemma~\ref{lem:B} that $\dim T_P X > 2$
  for all $P \in X \cap M$.
  
  If $\phi(P_1,P_2,-) \not= 0$ then we change coordinates as in the
  proof of Lemma~\ref{lem:noline}. Then $P_1 = (1:0: \ldots:0)$,
  $P_2 =(0:1:0:\ldots:0)$ and
  \[ \phi = v_1 \wedge v_2 \wedge v_3 + v_1 \wedge q_1 + v_2 \wedge
    q_2 + r \] where
  $q_1,q_2 \in \wedge^2 \langle v_3, \ldots, v_9 \rangle$ and
  $r \in \wedge^3 \langle v_3, \ldots, v_9 \rangle$.  Making
  substitutions for $v_1$ and $v_2$ we may suppose that
  $q_1,q_2 \in \wedge^2 \langle v_4, \ldots, v_9 \rangle$.

  If $P_2 \in X$ then $q_1$ and $q_2$ each have rank at most~$2$. Since
  $L \not\subset X$ we have $q_1 \wedge q_2 \not= 0$ and so may take
  $q_1 = v_4 \wedge v_5$ and $q_2 = v_6 \wedge v_7$. The
  $\phi$-orthogonal subspace is then $M = \{ (0:\ldots :0:*:*) \}$.

  If $P_2 \in T_{P_1} X$ then we may still take $q_1 = v_4 \wedge v_5$. We
  write
  \[ q_2 = c (v_4 \wedge v_5) + v_4 \wedge \ell_1 + v_5 \wedge \ell_2
    + s,\] where $c$ is a constant,
  $\ell_1, \ell_2 \in \langle v_6, \ldots, v_9 \rangle$ and
  $s \in \wedge^2 \langle v_6 \ldots, v_9 \rangle$.  By a substitution
  $v_1 \leftarrow v_1 - c v_2$ we may suppose that $c = 0$. The
  condition $P_2 \in T_{P_1} X$ now exactly tells us that $s=0$.  Since
  $L \not\subset X$ we have $\ell_1 \wedge \ell_2 \not= 0$ and so may
  take $\ell_1 = v_6$ and $\ell_2 = v_7$.  The $\phi$-orthogonal
  subspace is then $M = \{ (0:\ldots :0:*:*) \}$.
\end{proof}

\begin{lemma}
  \label{lem:linesgeneral2}
  Let $\phi \in \wedge^3 V$ define $X \subset \PP^8$.  Let $L$ and $M$
  be lines in $\PP^8$ that are not contained in $X$, and suppose that
  $\phi(P,Q,-)=0$ for all $P \in L$ and $Q \in M$.
    \begin{enumerate}
    \item If $L$ and $M$ are disjoint, then they each meet $X$ in
      exactly two points (counted with multiplicity).
    \item If $L$ and $M$ intersect but are not equal, then they span a
      $2$-plane $\Lambda$ with $\dim T_P X > 2$ for all
      $P \in X \cap \Lambda$.
    \item If $L=M$, then either $L$ meets $X$ in at most two points
      (counted with multiplicity), or $\dim T_P X > 2$ for all
      $P \in X \cap L$.
    \end{enumerate}
\end{lemma}
\begin{proof}
  If $L$ and $M$ intersect but are not equal, then $\phi(P,Q,-)=0$ for
  all $P$ and $Q$ in the $2$-plane $\Lambda$ spanned by $L$ and $M$.
  By Lemma~\ref{lem:B} we have $\dim T_P X > 2$ for all
  $P \in X \cap \Lambda$.
  
  We now assume that $L$ and $M$ are either equal or disjoint.  We
  change coordinates so that $M = \{ (0:\ldots :0:*:*) \}$.  Let
  $L = P_1P_2$ and write $P_i=[w_i]$ for some vector $w_i$. Then
  $L = \{ [\lambda w_1 + \mu w_2] : (\lambda:\mu) \in \PP^1 \}$.  For
  $i = 1,2$, let $A_i$ be the $9 \times 9$ alternating matrix
  representing $\phi(w_i,-,-)$. Then
  \[L \cap X = \{ [ \lambda w_1 + \mu w_2 ] : \rank(\lambda A_1 + \mu
    A_2) \leqslant 4 \}.\] Since $L$ and $M$ are $\phi$-orthogonal the
  last two rows and columns of $A_1$ and $A_2$ are zero.  Since
  $L \not\subset X$ we have $\rank(\lambda A_1 + \mu A_2) = 6$ for
  generic choices of $(\lambda:\mu)$. The kernel ${\mathfrak K}$ of
  the upper left $7 \times 7$ submatrix of $\lambda A_1 + \mu A_2$ is
  therefore $1$-dimensional.  It is spanned by the vector of (signed)
  $6 \times 6$ Pfaffians, say
  $(q_1(\lambda,\mu), \ldots, q_7(\lambda,\mu))$.  Then
  $q_1, \ldots, q_7$ are binary cubics vanishing at all $(\la:\mu)$
  corresponding to points of $L \cap X$.  So if $L$ meets $X$ in more
  than two points (counted with multiplicity) then $q_1, \ldots, q_7$
  must be proportional. In this case the $1$-dimensional kernel
  ${\mathfrak K}$ is spanned by a vector with no dependence on
  $\lambda$ and $\mu$. We may therefore pick
  $R \in \Pi_{P_1} \cap \Pi_{P_2}$ with $R \notin M$.
  
  If $L = M$ it follows that $\phi(S,T,-)=0$ for all $S,T$ in the
  $2$-plane $\Lambda$ spanned by $L$ and $R$.  By Lemma~\ref{lem:B} we
  have $\dim T_P X > 2$ for all $P \in X \cap \Lambda$, and so also
  for all $P \in X \cap L$.

  We now suppose that $L$ and $M$ are disjoint. In this case the
  $1$-dimensional kernel ${\mathfrak K}$ is spanned by
  $\lambda w'_1 + \mu w'_2$, where $w'_i$ denotes $w_i$ with the last
  two coordinates deleted. Therefore
  \[ (q_1(\lambda,\mu), \ldots, q_7(\lambda,\mu)) = f(\lambda,\mu)
    (\lambda w'_1 + \mu w'_2), \] for some binary quadratic form $f$.
  Since $L$ and $M$ are disjoint, the vectors $w'_1$ and $w'_2$ are
  linearly independent. The line $L$ therefore meets $X$ in two points
  (counted with multiplicity) corresponding to the roots of $f$. 
\end{proof}

The following lemma records how Lemmas~\ref{lem:linesgeneral}
and~\ref{lem:linesgeneral2} are used in the proof of
Theorem~\ref{thm:show-smooth}.

\begin{lemma}
\label{lem:lines_summary}
Let $\phi \in \wedge^3 V$ define $X \subset \PP^8$. Let $L$ be a line
in $\PP^8$ that is not contained in $X$. Suppose that $L$ meets $X$ in
at least two points (counted with multiplicity).  Let $M$ be the
$\phi$-orthogonal subspace of $L$. Suppose that at least one of $L$
and $M$ meets $X$ in a point $P$ with $\dim T_P X = 2$.  Then $M$ is a
line, and if $M$ is not contained in $X$, then $L$ and $M$ each meet
$X$ in exactly two points (counted with multiplicity).
\end{lemma}
\begin{proof}
  Lemma~\ref{lem:linesgeneral} shows that $M$ is a line. We split into
  the cases in Lemma~\ref{lem:linesgeneral2}. In case (i) we have the
  desired conclusion. Case (ii) cannot happen by our assumption on
  $P$. In case (iii) we have $L = M$. This line meets $X$ in at least
  two points by assumption, and at most two points by
  Lemma~\ref{lem:linesgeneral2}.
\end{proof}

We write ${\rm Sym}^2 C_P$ for the symmetric square of the curve $C_P$
and ${\rm Bl}_P X$ for the blow up of the surface $X$ at $P$.  The
Grassmannian $\Gr(2,9)$ parametrises all lines in $\PP^8$.
\begin{theorem}
\label{thm:show-smooth}
Let $\phi \in \wedge^3 V$ define $X \subset \PP^8$. Let $P \in X$ be a
point with $\dim T_P X = 2$, and suppose that $C_P$ is a smooth curve.
Then
\begin{enumerate}
\item The morphism
  $\alpha : {\rm Sym}^2 C_P \to \Gr(2,9); \{Q,R\} \mapsto QR$ is an
  isomorphism onto its image.
\item The morphism $\beta : {\rm Bl}_P X \to \Gr(2,9); Q \mapsto PQ$
  is an isomorphism onto its image.
\item The images of $\alpha$ and $\beta$ are isomorphic, via maps that
  are given in both directions by taking the $\phi$-orthogonal
  subspace.
\item The subscheme $X \subset \PP^8$ is a smooth surface.
\end{enumerate}
\end{theorem}
\begin{proof}
  In this proof (up until the final sentence) we regard $X$ as a
  variety, that is, we take it to be the reduced subscheme of the rank
  4 locus of $\phi$. We also note that, although our definitions of
  $\alpha$ and $\beta$ only make sense on certain Zariski open subsets
  of ${\rm Sym}^2 C_P$ and ${\rm Bl}_P X$, each naturally extends to a
  morphism, and these extensions are unique.  We are given that $C_P$
  is a smooth curve. It follows by Theorem~\ref{thm:normalforms-new}
  and Lemma~\ref{lem:embC} that $C_P$ is a smooth curve of genus
  $2$. Theorem~\ref{thm:normalforms-new} also shows that $X$ contains
  no lines through $P$.

  Let $L$ be a line in ${\rm Im}(\alpha)$, and let $M$ be its
  $\phi$-orthogonal subspace. Since $L \subset \Pi_P$ and
  $X \cap \Pi_P = C_P$ is a smooth curve of genus $2$, we know that
  $L \not\subset X$. Since $L \subset \Pi_P$ we have $P \in M$.  It
  follows by Lemma~\ref{lem:lines_summary} that $M$ is a line.  Then
  $M \not\subset X$, since $X$ contains no lines through $P$.
  Lemma~\ref{lem:lines_summary} shows that both $L$ and $M$ meet $X$
  in exactly two points (counted with multiplicity\footnote{Since we
    regard $X$ as a variety, the multiplicities could in principle
    decrease.  However, this is not the case, since $L$ is in
    ${\rm Im}(\alpha)$, and $M$ passes through $P$ with
    $\dim T_P X = 2$.}). Mapping $L$ to its points of intersection
  with $X$ gives the required inverse to $\alpha$. This proves that
  $\alpha$ is a bijection onto its image, and shows that sending a
  line $L$ to its $\phi$-orthogonal subspace $M$ defines a morphism
  ${\rm Im}(\alpha) \to {\rm Im}(\beta)$.

  Let $M$ be a line in ${\rm Im}(\beta)$, and let $L$ be its
  $\phi$-orthogonal subspace. Since $P \in M$ and $X$ contains no
  lines through $P$, we know that $M \not\subset X$. It follows by
  Lemma~\ref{lem:lines_summary} that $L$ is a line. Since $P \in M$ we
  have $L \subset \Pi_P$.  Then $L \not\subset X$ since
  $X \cap \Pi_P = C_P$ is a smooth curve of genus~$2$.
  Lemma~\ref{lem:lines_summary} shows that both $L$ and $M$ meet $X$
  in exactly two points (counted with multiplicity\footnote{Again the
    multiplicities do not decrease, since for $Q \in C_P$ we have
    $\Pi_P \cap T_Q X = T_Q C_P$ regardless of whether we view $X$ as
    a variety or scheme.}). Mapping $M$ to its other point of
  intersection with $X$ (besides $P$) gives the required inverse to
  $\beta$.  This proves that $\beta$ is a bijection onto its image,
  and shows that sending a line $M$ to its $\phi$-orthogonal subspace
  $L$ defines a morphism ${\rm Im}(\beta) \to {\rm Im}(\alpha)$.

  The conclusions of the last two paragraphs together prove (iii).  We
  have also shown that the morphisms $\alpha$ and $\beta$ are
  bijections onto their images. By taking the inverse image of a
  generic point, it follows that each is birational. For the proof of
  (i) and (ii) it remains to show that $\alpha^{-1}$ and $\beta^{-1}$
  are morphisms, equivalently that $\alpha$ and $\beta$ are injective
  on all tangent spaces.

  By Theorem~\ref{thm:normalforms-new}, Lemma~\ref{lem:embC} and
  Remark~\ref{rem:Cinfo} we know that $C_P$ is a smooth curve of genus
  2 embedded by a complete linear system, $|H|$ say, of degree 6. By
  the Riemann-Roch theorem we have
  $\dim \LL(H-Q_1-Q_2-Q_3) = \dim \LL(H) - 3$ for all
  $Q_1,Q_2,Q_3 \in C_P$. Then the main result of \cite{CG} proves
  (i). It follows that
  ${\rm Sym}^2 C_P \isom {\rm Im} (\alpha) \isom {\rm Im} (\beta)$ is
  a smooth surface. Then \cite[Lemma II.9]{Beauville}, and the fact we
  already know that $\beta$ is set-theoretically a bijection, proves
  (ii).

  Combining parts (i), (ii), (iii) gives an isomorphism
  ${\rm Bl}_P X \isom {\rm Sym}^2 C_P$.  It is well known (see
  e.g. \cite[p. 109]{grant}) that $\Jac C_P$ is obtained from
  ${\rm Sym}^2 C_P$ by blowing down a rational curve. This rational
  curve is unique, since an abelian variety contains no rational
  curves.  Therefore $X \isom \Jac C_P$.  It follows by
  Lemma~\ref{set=sch} that $X$, with its usual structure as a scheme
  (as specified in Definition~\ref{def:Xphi}), is also smooth.
\end{proof}

We have now proved the first part of Theorem~\ref{thm:trivec_to_jac}.
The implications ``$\Leftarrow$'' and ``$\Rightarrow$'' were proved in
Lemma~\ref{lem:showCsmooth} and Theorem~\ref{thm:show-smooth}
respectively.  From now on we may assume that $X$ is a smooth surface.
The construction in Theorem~\ref{thm:show-smooth} simplifies as
follows.
\begin{lemma}
\label{lem:invol}
Let $\phi \in \wedge^3 V$ define a smooth surface $X \subset
\PP^8$. Let $Y \subset \Gr(2,9)$ be the set of all lines in $\PP^8$
meeting $X$ in two points (counted with multiplicity).
\begin{enumerate}
\item Taking the $\phi$-orthogonal subspace defines an involution
  $\iota : Y \to Y$.
\item For any $P \in X$ there is an isomorphism $X \isom \Jac C_P$.
  given by
  \[ Q \mapsto \left\{
      \begin{array}{cl} \text{$[Q - P]$}  & \text{ if } Q \in C_P, \\
        \text{$[C_P \cdot C_Q - 2P]$} & \text{ if } Q \not\in C_P,
      \end{array} \right. \]
\end{enumerate}
Moreover, no line meets $X$ in more than two points (counted with
multiplicity).
\end{lemma}

\begin{proof}
  (i) We are now assuming that $X$ is a smooth surface.
  Lemma~\ref{lem:noline} tells us that $X$ contains no lines.  It
  follows by Lemma~\ref{lem:lines_summary} that if $L$ is a line
  meeting $X$ in two points (counted with multiplicity), then its
  $\phi$-orthogonal subspace $M$ is also a line meeting $X$ in two
  points (counted with multiplicity). \\
  (ii) The involution $\iota : Y \to Y$ restricts, as described in
  Theorem~\ref{thm:show-smooth}, to an isomorphism
  ${\rm Bl}_P X \isom {\rm Sym}^2 C_P$. This isomorphism sends
  $Q \in X \setminus \{P\}$ to the pair of points where $C_P$ and
  $C_Q$ meet. (If $Q \in C_P$ then this pair of points is $P$ and
  $Q$.) Blowing down the unique rational curve, as in the proof of
  Theorem~\ref{thm:show-smooth}, gives the required isomorphism
  $X \isom \Jac C_P$.

  The final statement follows from Lemma~\ref{lem:lines_summary}
  exactly as in (i).
\end{proof}

\begin{remark}
  We may identify $Y$ with the Hilbert scheme of pairs of points on
  $X$.  The involution $\iota:Y \to Y$ has also appeared in
  \cite[Theorem 3.6]{CD}, without the connection to trivectors, as an
  example of an automorphism of a Hilbert scheme that is not induced
  by an automorphism of the underlying space.
\end{remark}

The proof of Theorem~\ref{thm:trivec_to_jac} is completed by the
following lemma.
\begin{lemma}
\label{lem:indep}
Let $\phi \in \wedge^3 V$ define a smooth surface $X \subset \PP^8$.
Fix a base point $P_0 \in X$ so that $X$ is an abelian surface.  Let
$\iota : Y \to Y$ be the involution defined in Lemma~\ref{lem:invol}.
\begin{enumerate}
\item If $\iota$ swaps over lines $L$ and $M$ where
  $L \cap X = \{ P, Q \}$ and $M \cap X = \{R,S\}$ then
  $P + Q = R + S$.
\item Let $P,Q \in X$. If $\tau : X \to X$ is the translation map such
  that $\tau(P) = Q$ then $\tau(C_P) = C_Q$. In particular
  $C_P \isom C_Q$.
\end{enumerate}
\end{lemma}

\begin{proof}
  (i) We regard $P$ as fixed, and $Q$ as a function of the points
  $R,S \in C_P$. We consider the morphism
  \begin{align*}
    \mu : C_P \times C_P &\to X \\ (R,S) & \mapsto P + Q - R - S.
  \end{align*}
  Since $\mu(\{P\} \times C_P) = \mu(C_P \times \{P\}) = 0$ it follows
  by the rigidity lemma (see e.g. \cite[Theorem 2.1]{Milne})
  that $\mu$ is identically zero. \\
  (ii) If $\phi(P,Q,-)=0$ then the involution $\iota : Y \to Y$
  restricts to an isomorphism
  \[ C_P \cong \{ L \in Y | Q \in L \subset \Pi_P \}
    \stackrel{\iota}{\ra} \{ M \in Y | P \in M \subset \Pi_Q \} \isom
    C_Q. \] By (i) this isomorphism is translation by $Q - P \in X$.
  In general, Lemma~\ref{lem:invol}(i) shows that there exists
  $R \in X$ with $\phi(P,R,-) = \phi(Q,R,-)=0$.  Applying the previous
  construction twice gives isomorphisms $C_P \isom C_R$ and
  $C_R \isom C_Q$ which we compose to give an isomorphism
  $C_P \isom C_Q$. Each of these isomorphisms is the restriction of 
  a translation map on $X$.
\end{proof}

\section{The group law} 
\label{sec:group_law}

In this section we prove Theorem~\ref{thm:3rd_point}. Our proof gives
an algorithm for computing the group law on an abelian surface defined
by a trivector.

Let $\phi \in \wedge^3 V$ define a smooth surface $X \subset
\PP^8$. Let $P \in X$. By Lemma~\ref{lem:showCsmooth} we know that
$C_P = X \cap \Pi_P$ is a smooth curve spanning $\Pi_P \isom \PP^4$.
Thus $\langle C_P \rangle = \Pi_P$.  We rewrite~\eqref{eqn:tgt} as
\begin{equation}
\label{eqn:tgt-rpt}
 T_P X = \{ \phi(Q,R,-)=0 \text{ for all }  Q,R \in \langle C_P \rangle \}. 
\end{equation}
Our first lemma explains how to compute an equation for the hyperplane
containing $C_P$ and $C_Q$ (with appropriate multiplicity if $P = Q$).

\begin{lemma}
\label{lem:hyp}
Let $\phi \in \wedge^3 V$ define a smooth surface $X \subset
\PP^8$. Let $P,Q \in X$. We write $T_P C_P = PP'$, $T_Q C_Q = QQ'$ and
$T_P X = P P' P''$.
\begin{enumerate}
\item If $\phi(P,Q,-) \not= 0$ then $\phi(P,Q,-)$ defines the
  hyperplane $\langle C_P,C_Q \rangle$.
\item If $P \not= Q$ and $\phi(P,Q,-)=0$ then $\phi(P',Q,-)$ and
  $\phi(P,Q',-)$ are non-zero and proportional, and each defines the
  hyperplane $\langle C_P,C_Q \rangle$.
\item If $P = Q$ then $\phi(P,P'',-)$ defines a hyperplane meeting $X$
  along the curve $C_P$ with multiplicity at least $2$.
\end{enumerate}
\end{lemma}
\begin{proof}
  If $P \not= Q$ then Lemma~\ref{lem:linesgeneral} shows that
  $\langle C_P\rangle \cap \langle C_Q \rangle$ is a line.  Since
  $\langle C_P\rangle$ and $\langle C_Q \rangle$ are copies of $\PP^4$
  in $\PP^8$, it follows that $\langle C_P,C_Q \rangle$ is a hyperplane. \\
  (i) The linear form $\phi(P,Q,-)$ vanishes on both $C_P$ and $C_Q$
  (by definition of these curves),
  and is non-zero by assumption. It therefore defines the hyperplane. \\
  (ii) The linear form $\phi(P',Q,-)$ vanishes on $C_P$
  by~\eqref{eqn:tgt-rpt} and on $C_Q$ by definition.  If it is
  identically zero then $T_P C_P$ is contained in (and hence equal to)
  $\langle C_P \rangle \cap \langle C_Q \rangle = PQ$.  But then
  $Q \in X \cap T_P X$, contradicting
  Theorem~\ref{thm:normalforms-new}(ii).  Alternatively, this
  contradicts the last part of Lemma~\ref{lem:invol}.  Repeating the
  same argument with the roles of $P$ and $Q$ switched
  gives the result. \\
  (iii) Since $P' \in \langle C_P \rangle$ and $P'' \in T_P X$, it
  follows by~\eqref{eqn:tgt-rpt} that $\phi(P',P'',-)$ vanishes along
  $C_P$.  Taking $R = P''$ in Lemma~\ref{lem:mult2} below shows that
  $\phi(P,P'',-)$ vanishes along $C_P$ with multiplicity at least $2$.
  If it is identically zero then $T_P X \subset \langle C_P \rangle$,
  contradicting the last part of Lemma~\ref{lem:firstmoves}.
\end{proof}

\begin{lemma}
\label{lem:mult2}
Let $\phi \in \wedge^3 V$ define a smooth surface $X \subset \PP^8$.
Let $P \in X$ and write $T_P C_P = P P'$. Let $R \in \PP^8$. If the
hyperplane $\{ \phi(P',R,-) = 0\}$ contains $C_P$ then the hyperplane
$\{\phi(P,R,-) = 0\}$ meets $X$ along $C_P$ with multiplicity at least
$2$.
\end{lemma}
\begin{proof}
  Let $Q \in C_P \setminus \{ P \}$ and write $T_Q C_Q = Q Q'$.  By
  Lemma~\ref{lem:hyp}(ii) and our assumption on $\phi(P',R,-)$ we have
  $\phi(P,Q',R) = \phi(P',Q,R) = 0$.  Therefore
  \[T_Q X = \langle T_Q C_P, T_Q C_Q \rangle \subset \{ \phi(P,R,-) =
    0 \}.\] (The first equality holds as otherwise we would have
  $T_Q C_P = T_Q C_Q$ and hence $\phi(P,Q',-) = 0$, contradicting
  Lemma~\ref{lem:hyp}(ii).)  Since $Q \in C_P \setminus \{P\}$ was
  arbitrary, this proves the lemma.
\end{proof}

\begin{corollary}
\label{cor:spans}
If $\phi \in \wedge^3 V$ defines a smooth surface $X \subset \PP^8$
then $X$ spans $\PP^8$.
\end{corollary}
\begin{proof}
  We pick $P \in X$ and $Q \in X \setminus C_P$. Then
  $\phi(P,Q,-) \not= 0$.  It follows by Lemma~\ref{lem:hyp}(i) that
  $X$ spans at least a hyperplane.  If $X$ spans exactly a hyperplane
  $H \subset \PP^8$ then it follows, again by Lemma~\ref{lem:hyp}(i),
  that $\phi(P,Q,-)$ vanishes on $H$ for all $P,Q \in X$, and hence
  for all $P,Q \in H$. But then $\rank \phi(P,-,-) \leqslant 2$ for
  all $P \in H$, contradicting Lemma~\ref{lem:tgtspace}(i).
\end{proof}

We already noted in Section~\ref{sec:statements} that uniqueness in
Theorem~\ref{thm:3rd_point} follows from injectivity of the principal
polarisation $J \to J^\vee$. Existence is proved by the following more
refined version (based on and extending \cite[Proposition~6.1]{BMT}),
which also tells us how to compute $R$. The final part of
Theorem~\ref{thm:3rd_point} was proved in Corollary~\ref{cor:spans}.
  
\begin{theorem}
\label{thm:explicit_group_law}
Let $\phi \in \wedge^3 V$ define a smooth surface $X \subset
\PP^8$. Let $\iota$ be the involution in Lemma~\ref{lem:invol}. Let
$P,Q \in X$. We define a linear subspace $\Sigma \subset \PP^8$ as
follows.
\begin{enumerate}
\item If $\phi(P,Q,-) \not= 0$ then let $L = PQ$.  Let $\Sigma$ be the
  linear span of the lines $L$ and $\iota(L)$.
\item If $P \not= Q$ and $\phi(P,Q,-)=0$ then let $\Sigma$ be the
  linear span of the lines $T_PC_P$ and $T_Q C_Q$.
\item If $P = Q$ then let $L$ be any line with $P \in L \subset T_P X$
  and $L \not= T_P C_P$. Let $\Sigma$ be the linear span of the lines
  $L$ and $\iota(L)$.
\end{enumerate}
We define linear subspaces
\begin{align*}
  \Sigma' &= \{ \phi(S,T,-) = 0 \text{ for all } S,T \in \Sigma \}, \\
  \Sigma'' &= \{ \phi(S,T,-) = 0 \text{ for all } S,T \in \Sigma' \}.
\end{align*}
Then
\begin{enumerate}
\renewcommand{\theenumi}{\alph{enumi}}
\item We have $\Sigma \subset \Sigma'$ with $\Sigma \isom \PP^3$ and
  $\Sigma' \isom \PP^6$.
\item We have $\Sigma'' = \{ R \}$ for some $R \in X \cap \Sigma$ with
  $C_R \subset \Sigma'$.
\item The divisor $C_P + C_Q + C_R$ is a hyperplane section for $X$.
\end{enumerate}
\end{theorem}

\begin{proof}
  (a) We defined $\Sigma$ as the linear span of two lines, so to show
  $\Sigma \isom \PP^3$ we must show that these lines are disjoint.  In
  cases (i) and (iii) the lines are not equal, and so are disjoint by
  Lemma~\ref{lem:linesgeneral2}.  In case (ii) we suppose for a
  contradiction that $T_P C_P = P P'$ with $P' \in T_Q C_Q$.
  (If $P \in T_Q C_Q$ then this contradicts
  Theorem~\ref{thm:normalforms-new}(ii).)
  Then $\phi(P',Q,-) = 0$, contradicting Lemma~\ref{lem:hyp}(ii).
  Therefore $T_P C_P$ and $T_Q C_Q$ are disjoint as required.
  
  For $L = P_1P_2$ a line, we write $\phi(L,-)$ for $\phi(P_1,P_2,-)$
  where, as ever, these linear forms are only defined up to a scalar
  multiple.  In cases (i) and (iii) the subspace $\Sigma$ is spanned
  by the disjoint lines $L$ and $M = \iota(L)$. The definitions of
  $\iota$ and $\Sigma'$ give that
  \begin{equation}
  \label{eqn:sigmaprime}
  \Sigma' = \{ \phi(L,-) = \phi(M,-) = 0 \}.
  \end{equation}
  
  In case (ii) we have $P,Q \in X$ distinct with $\phi(P,Q,-) = 0$.
  We write $T_P C_P = PP'$ and $T_Q C_Q = QQ'$.  Since
  $P' \in \langle C_P \rangle$ we have $\phi(P,P',-)=0$, and likewise
  $\phi(Q,Q',-) = 0$. It follows by Lemma~\ref{lem:hyp}(ii) and the
  definition of $\Sigma'$ that
  \begin{equation}
  \label{eqn:sigmaprime2}
  \Sigma' = \{ \phi(P,Q',-) = \phi(P',Q',-) = 0 \}.
  \end{equation}

  In cases (i),(ii),(iii) we have $\phi(P_1,P_2,P_3) = 0$ for all
  $P_1,P_2,P_3 \in \Sigma$ and hence $\Sigma \subset \Sigma'$.  It is
  also clear by~\eqref{eqn:sigmaprime} and \eqref{eqn:sigmaprime2}
  that $\Sigma' \subset \PP^8$ has codimension at most~$2$.  We claim
  that the codimension is exactly~$2$. If not, we may change
  coordinates so that
  \begin{align*}
      \Sigma &= \{ (*:*:*:*:0:0:0:0:0) \}, \\
      \Sigma' &\supset \{ (*:*:*:*:*:*:*:*:0) \}.
  \end{align*}
  We rescale the coordinates by $t^j$ for $j=-2,-2,-2,-2,1,1,1,1,4$.
  The definition of $\Sigma'$ ensures that no monomial appearing in
  $\phi$ is scaled by a negative power of $t$.  Since $\SL(V)$ is the
  commutator subgroup of $\GL(V)$, the polynomial
  $\delta \in K[\wedge^3 V]$ in Theorem~\ref{thm:discr} is
  $\SL(V)$-invariant. So after rescaling by powers of $t$ and then
  setting $t=0$ our new trivector still defines a smooth surface. This
  surface has a singular point at $(0:0: \ldots: 0:1)$. This is a
  contradiction. Therefore $\Sigma' \isom \PP^6$.
  
  (b) Since $\Sigma \subset \Sigma'$ has codimension $3$, the subspace
  $\Sigma \cap \Sigma'' \subset \Sigma$ is cut out by just
  $\binom{3}{2} = 3$ linear conditions. Since $\Sigma \isom \PP^3$ it
  follows that $\Sigma \cap \Sigma''$ is nonempty. On the other hand,
  since $\Sigma' \subset \PP^8$ has codimension $2$, it follows that
  for any $R \in \Sigma''$ we have $\rank \phi(R,-,-) \leqslant 4$,
  and hence $\Sigma'' \subset X$.  However $X$ is geometrically an
  abelian surface, and so cannot contain a line. The nonempty linear
  subspace $\Sigma'' \subset \PP^8$ is therefore a single point, say
  $\Sigma''= \{R\}$ with $R \in X \cap \Sigma$.  We suppose for a
  contradiction that $S \in C_R \setminus \Sigma'$.  Since
  $\langle \Sigma', S \rangle \subset \PP^8$ has codimension $1$, it
  follows that $\rank \phi(R,-,-) \leqslant 2$. Since we assumed that
  $X$ is smooth, this contradicts Lemma~\ref{lem:tgtspace}(i).
  Therefore $C_R \subset \Sigma'$.

  (c) In cases (i) and (iii) the line $L$ meets $X$ at two points $P$
  and $Q$, and the line $M = \iota(L)$ meets $X$ at two points $S$ and
  $T$. We allow for the possibilities that $P = Q$ or $S = T$.  By
  Lemma~\ref{lem:hyp} and Corollary~\ref{cor:spans} we have
  \begin{align*} X \cap \{ \phi(L,-) = 0 \} &= C_P + C_Q + E_1, \\
    X \cap \{ \phi(M,-) = 0 \} &= C_S + C_T + E_2,
  \end{align*}
  where $E_1$ and $E_2$ are effective divisors.  
  By~\eqref{eqn:sigmaprime} and the last part of (b), the linear
  form $\phi(L,-)$ also vanishes on $C_R$. If $R \notin L$ it follows
  that
  \[ X \cap \{ \phi(L,-) = 0 \} = C_P + C_Q + C_R + E, \] where $E$ is
  an effective divisor.  Taking the intersection product with $C_U$
  for general $U \in X$ gives $\deg C_U = 2 + 2 + 2 + C_U \cdot E$.
  By Lemma~\ref{lem:showCsmooth} we know that $C_U$ is a curve of
  degree 6.  Since $C_U$ is ample this forces $E=0$.

  Since $L$ and $M$ are disjoint, the above argument shows that either
  \[ C_P + C_Q + C_R \sim H \quad \text{ or } \quad C_R + C_S + C_T
    \sim H. \] However by Lemma~\ref{lem:indep}(i) we have
  $P + Q = S + T$, and so (by identifying $C_P = \Theta_P$ as in
  Section~\ref{sec:statements}) these statements are equivalent.

  It remains to consider case (ii). In this case $P,Q \in X$ are
  distinct points with $\phi(P,Q,-)=0$, and $\Sigma$ is the linear
  span of $T_P C_P = PP'$ and $T_Q C_Q = QQ'$.
  Lemma~\ref{lem:hyp}(ii) shows that $\phi(P,Q',-)$ vanishes on $C_P$
  and $C_Q$.  By~\eqref{eqn:sigmaprime2} and the last part of (b), it
  also vanishes on $C_R$. If $R \not= P,Q$ it follows that
  \begin{equation}
  \label{eqn:hyp-ii}
  X \cap \{ \phi(P,Q',-) = 0 \} = C_P + C_Q + C_R + E,
  \end{equation}
  where $E$ is an effective divisor. We argue as before that $E=0$.

  Swapping $P$ and $Q$ if necessary, it remains to treat the case
  $R = P$. By the last part of (b) we have $C_P \subset \Sigma'$.
  Since $P',Q' \in \Sigma$ it follows by definition of $\Sigma'$ that
  $\phi(P',Q',-)$ vanishes along $C_P$. Taking $R = Q'$ in
  Lemma~\ref{lem:mult2} shows that $\phi(P,Q',-)$ vanishes along $C_P$
  with multiplicity at least $2$. This proves~\eqref{eqn:hyp-ii}. The
  proof is completed as before.
\end{proof}

\begin{remark}
  In Theorem~\ref{thm:explicit_group_law}(iii) there is a choice of
  line $L$. It may be shown (for example by considering the normal
  forms) that intersecting the linear subspaces $\Sigma$ for two
  different choices of $L$ gives either the line $PR$ if $P \not= R$,
  or $T_P X$ if $P = R$.  This gives an alternative way to compute
  $R$.
\end{remark}

\section{Completion of proofs}
\label{sec:completion}

In this section we complete the proofs of the theorems stated in
Section~\ref{sec:statements}. We have already proved
Theorems~\ref{thm:discr}, \ref{thm:trivec_to_jac}, \ref{thm:3rd_point}
and \ref{thm:trivec_alg}. It remains to prove
Theorems~\ref{thm:get_trivec}, \ref{equal_schemes}
and~\ref{thm:listnormalforms}.

Let $(C,\infty)$ be an odd genus $2$ curve, with Jacobian $J = \Jac C$
and theta divisor~$\Theta$.

\begin{theorem}
\label{thm:embeddings}
Let $\phi \in \wedge^3 V$ define $X \subset \PP^8$.  Let $P \in X$
with $\dim T_P X = 2$ and let $C_P = \{ Q \in X | \phi(P,Q,-)=0 \}$.
If $(C_P,P)$ is the image of $(C,\infty)$ embedded via $|D|$ where $D$
is a divisor of degree $6$, then $X$ is the image of $J$ embedded via
$|2 \Theta + \Theta_Q|$ where $Q = [D - 6\infty] \in \Jac C$.
\end{theorem}  

\begin{proof} 
  By assumption $C_P$ is a smooth curve. It follows by
  Theorem~\ref{thm:trivec_to_jac} that $X$ is a smooth surface. We may
  also identify $P \in C_P \subset X$ with $0 \in \Theta \subset J$,
  and hence $C_R$ with $\Theta_R = \tau_{-R}^*(\Theta)$ for any
  $R \in X$.  Any $R \in X$ with $R \not=P$ is identified with
  $[\Theta \cdot \Theta_R - 2 \infty] \in J$.

  Theorem~\ref{thm:3rd_point} shows that for any $R,S \in J$ there
  exists $T \in J$ such that $H = \Theta_R + \Theta_S + \Theta_T$ is a
  hyperplane section.  It also shows that $X$ is contained in no
  hyperplane.  It follows, by the Riemann-Roch theorem, that $X$ is
  the image of $J$ embedded by the complete linear system $|H|$.
  Since the principal polarisation
  $J \to J^\vee; \, R \mapsto [\Theta - \Theta_R]$ is a group
  homomorphism, the linear equivalence class of
  $\Theta_R + \Theta_S + \Theta_T$ depends only on $R + S + T$ ($=Q$
  say).
  
  We make two different choices of $R,S,T \in J$ adding up to
  $Q$. First we make any choice with $R,S,T \not = 0$.  Since
  $R = [\Theta \cdot \Theta_R - 2 \infty]$, and likewise for $S$ and
  $T$, we have
  \[Q = R + S + T = [\Theta \cdot H - 6 \infty] = [D - 6 \infty] .\]
  The proof is completed by choosing $(R,S,T) = (0,0,Q)$.
\end{proof}

The first three parts of the following corollary prove
Theorem~\ref{thm:listnormalforms}.

\begin{corollary}
\label{cor:trivecs}
Let $(C,\infty)$ be an odd genus $2$ curve and let $Q \in J = \Jac C$.
Let $\phi \in \wedge^3 V$ be the corresponding trivector in normal
form (see Theorem~\ref{thm:listnormalforms}). Then
\begin{enumerate}
\item $\phi$ is non-singular, i.e., it defines a smooth surface 
$X \subset \PP^8$.
\item $X$ is the image of $J \to \PP^8$ embedded via
  $|2\Theta + \Theta_{-Q}|$.
\item If $R,S \in J$ then $\phi(R,S,-)=0$ if and only if
  $R - S \in \Theta$.
\item Let $P=(1:0: \ldots: 0)$, and let $X$ have hyperplane section
  $H$.  Then $H \sim 3.C_P$ if and only if $Q = 0$.
\end{enumerate}
\end{corollary}

\begin{proof}
  (i) and (ii). We may check using Lemma~\ref{lem:tgtspace} that
  $P=(1:0: \ldots:0) \in X$ is a point with $\dim T_P X = 2$. We write
  $Q = [Q_1 + Q_2 - 2 \infty]$ where $Q_1, Q_2 \in C$. Then
  $-Q = [\overline{Q}_1 + \overline{Q}_2 - 2 \infty]$ where
  $\overline{Q}_1, \overline{Q}_2$ are the images of $Q_1,Q_2$ under
  the hyperelliptic involution.  We saw in Lemma~\ref{lem:embC} and
  Remark~\ref{rem:Cinfo} that $(C_P,P)$ is the image of $(C,\infty)$
  embedded by $|4\infty + \overline{Q}_1 + \overline{Q}_2|$.  It
  follows by Theorem~\ref{thm:embeddings} that $X$ is a smooth surface
  and it is the image of $J$ embedded by $|2\Theta + \Theta_{-Q}|$.
  
  As in the proof of Theorem~\ref{thm:embeddings} we identify
  $P \in C_P \subset X$ with $0 \in \Theta \subset J$, and
  hence $C_R$ with $\Theta_R$ for any $R \in X$. \\
  (iii) Let $R,S \in J$. Then $\phi(R,S,-) = 0$ if and only if
  $R \in C_S = \Theta_S$ if
  and only if $R - S \in \Theta$. \\
  (iv) This follows from (ii) since
  $3 \Theta \sim 2 \Theta + \Theta_{-Q}$ if and only if $Q = 0$.
\end{proof}

For the proof of Theorem~\ref{thm:get_trivec} we need two lemmas.  The
Coble cubic $F$ associated to a trivector $\phi$ was defined in
Section~\ref{sec:statements}.

\begin{lemma} 
\label{lem:coble}
Let $\phi \in \wedge^3 V$ be a non-singular trivector. Then the
associated Coble cubic $F$ is not identically zero.
\end{lemma}
\begin{proof} 
  By Theorem~\ref{thm:trivec_alg} we may assume that $\phi$ is in
  normal form.  Computing the Coble cubic we find that
  \begin{equation}
    \label{coble:normalform}
    F = v_1 (v_2 v_7 + v_3 v_8 + v_4 v_9) + (\text{terms not involving $v_1$}).
  \end{equation}
  In particular $F$ is not identically zero.
\end{proof}

\begin{lemma}
\label{lem:count-bilinear-forms}  
Let $J = \Jac C \subset \PP^8$ be embedded by $|3\Theta|$.  Let
\[ W = \{ (P,Q) \in J \times J | P - Q \in \Theta\} \subset \PP^8
  \times \PP^8.\] Then the space of bilinear forms vanishing on $W$
has dimension $9$.
\end{lemma}
\begin{proof} 
  This is \cite[Lemma 4.1]{RS}.  We expand on the proof given there.
  For $D$ a divisor on $J \times J$ we define
\begin{align*}
  \iota_D : J \times J &\to (J \times J)^\vee \\
  (a,b) &\mapsto [ \tau_{(a,b)}^* D - D ].
\end{align*}
Let $\pr_1, \pr_2 : J \times J \to J$ be the first and second
projections, and let $\partial = \pr_1 - \pr_2$.  The dual maps
$\pr_1^*, \pr_2^*, \partial^* : J^\vee \to (J \times J)^\vee$ are
given by pullback of divisors, and are related by
$\partial^* = \pr_1^* - \pr_2^*$.  There is a principal polarisation
on $J \times J$ given by $\iota_Z$ where
$Z = \pr_1^*\Theta + \pr_2^*\Theta$. For $(a,b) \in J \times J$ we
compute
\begin{align*}
  \iota_W(a,b) & = \partial^*[\tau_{a-b}^* \Theta - \Theta]
 && \text{ since } W = \partial^* \Theta \\
 & = \pr_1^*[\tau_{a-b}^* \Theta - \Theta]
   - \pr_2^*[\tau_{a-b}^* \Theta - \Theta]
 && \text{ since } \partial^* = \pr_1^* - \pr_2^* \\
 & = \pr_1^*[\tau_{a-b}^* \Theta - \Theta]
 + \pr_2^*[\tau_{b-a}^* \Theta - \Theta]
 && \text{ by the theorem of the square} \\
 & = \iota_Z(a-b,b-a) && \text{ since } Z = \pr_1^*\Theta + \pr_2^*\Theta
\end{align*}

It follows that if $Y = 3Z - W$ then there is a commutative diagram
\[ \xymatrix{ J \times J \ar[rrr]^{(a,b) \mapsto (2a + b,a + 2b)}
    \ar[drrr]_{\iota_Y} &&& J \times J \ar[d]^{\iota_Z} \\ &&& (J
    \times J)^\vee} \]
By the Riemann-Roch theorem \cite[Chapter 3, \S 16]{Mu}, we have
$\chi(Y)^2 = \deg \iota_Y = 81 \deg \iota_Z = 81$.  Therefore
$\chi(Y) = \pm 9$ and $Y$ is non-degenerate.  As a consequence of the
theorem of the cube we have
\[ 2 \pr_1^* \Theta + 2 \pr_2^* \Theta \sim (\pr_1 + \pr_2)^* \Theta +
  (\pr_1 - \pr_2)^* \Theta. \]
Therefore $h^0(Y) \not= 0$. It follows by Mumford vanishing
\cite[Chapter 3, \S 16]{Mu} that $h^0(Y) = 9$.
\end{proof}

\begin{ProofOf}{Theorem~\ref{thm:get_trivec}}
  We are free to extend our field, and hence to assume that $X$ is the
  image of $J = \Jac C$ embedded by $|3 \Theta|$.
  Theorem~\ref{thm:listnormalforms} proves the existence of a
  non-singular trivector with the stated properties.  So it only
  remains to prove uniqueness.

  We must show that if $\phi, \phi' \in \wedge^3 V$ are trivectors
  satisfying the conditions~(i) and~(ii) in the statement of the
  theorem, then $\phi'$ is a scalar multiple of $\phi$. By the
  existence proof, we may assume that $\phi$ is non-singular. Each of
  $\phi$ and $\phi'$ determines $9$ bilinear forms vanishing on $W$ as
  defined in Lemma~\ref{lem:count-bilinear-forms}. These bilinear
  forms are linearly independent, as otherwise there exists
  $P \in \PP^8$ with $\phi(P,-,-)=0$, which would imply that the rank
  $4$ locus is a cone with vertex $P$ and so contains rational curves.
  It follows by Lemma~\ref{lem:count-bilinear-forms} that there exists
  $g \in \GL(V)$ such that
  \[ \phi'(P,Q,R) = \phi(gP,Q,R) \] for all $P,Q,R \in V^*$.

  The alternating matrices of linear forms have signed vectors of
  $8 \times 8$ Pfaffians $(v_1 F, \ldots, v_9 F)$ and
  $(v_1 F', \ldots, v_9 F')$ where $F$ and $F'$ are the Coble
  cubics. Lemma~\ref{lem:coble} tells us that $F$ is not identically
  zero.  The linear substitution given by $g$, acting on each entry,
  turns one vector of Pfaffians into the other.  So, after cancelling
  the gcd, it takes $(v_1, \ldots, v_9)$ to a scalar multiple of
  itself. This means that $g$ is a scalar matrix, and so $\phi'$ is a
  scalar multiple of $\phi$.
\end{ProofOf}

It remains to prove Theorem~\ref{equal_schemes}. This stated that if
$\phi \in \wedge^3 V$ is a non-singular trivector with Coble cubic
$F$, then the scheme $X \subset \PP^8$ defined by $\phi$, and the
scheme $X' \subset \PP^8$ defined by the vanishing of $F$ and its
first partial derivatives, are equal as subschemes of $\PP^8$.

\medskip   

\begin{ProofOf}{Theorem~\ref{equal_schemes}}
  Let $A$ be the $9 \times 9$ alternating matrix of linear forms
  determined by $\phi$. By Definition~\ref{def:Xphi}, the homogeneous
  ideal $I(X)$ of $X$ contains the $6 \times 6$ Pfaffians of $A$.  It
  is also saturated relative to the irrelevant ideal, meaning that if
  $f \in K[v_1, \ldots,v_9]$ and $v_1f, \ldots, v_9 f \in I(X)$ then
  $f \in I(X)$.  Since $v_1 F, \ldots, v_9 F$ are the $8 \times 8$
  Pfaffians of $A$, and so belong to the ideal generated by the
  $6 \times 6$ Pfaffians, it follows that $F \in I(X)$.  Since the
  partial derivatives of the $8 \times 8$ Pfaffians are linear
  combinations of the $6 \times 6$ Pfaffians, we also have that
  \[ \frac{\partial}{\partial v_j}(v_i F) = \delta_{ij} F + v_i
    \frac{\partial F}{\partial v_j} \in I(X) \] for all
  $1 \leqslant i,j \leqslant 9$.  It follows, again by the saturation
  property, that all the first partial derivatives of $F$ belong to
  $I(X)$.

  We have now shown that $X \subset X'$. Next we show that $X$ and
  $X'$ are equal as sets. So suppose for a contradiction that
  $P \in X'$ with $\rank \phi(P,-,-) > 4$. Since $F(P) = 0$, all the
  $8 \times 8$ Pfaffians of the matrix representing $\phi(P,-,-)$
  vanish.  Therefore $\rank \phi(P,-,-) = 6$.  We change coordinates
  so that $P = (1:0: \ldots : 0)$ and
  \[ \phi = v_1 \wedge (v_4 \wedge v_5 + v_6 \wedge v_7 + v_8 \wedge
    v_9) + (\text{terms not involving $v_1$}). \] If the top left
  $3 \times 3$ submatrix of $A$ is identically zero, then $\phi$ is
  singular by Lemma~\ref{lem:B}. Otherwise some $8 \times 8$ Pfaffian
  of $A$ has degree $3$ in $v_1$.  Since the $8 \times 8$ Pfaffians of
  $A$ are $v_1 F, \ldots, v_9 F$, it follows that $F$ has degree at
  least $2$ in $v_1$. This contradicts that $P$ is a singular point on
  $\{ F = 0 \} \subset \PP^8$.

  We have now shown that $X$ and $X'$ are equal as sets. However $X$
  is smooth by our assumption that $\phi$ is non-singular.  So to show
  that $X$ and $X'$ are equal as schemes, it remains to show that
  every $P \in X$ is smooth as a point on $X'$. By
  Theorem~\ref{thm:trivec_alg} we may reduce to the case where
  $P = (1:0: \ldots : 0)$ and $\phi$ is in normal form. It then
  follows by~\eqref{coble:normalform} that $\dim T_P X' = 2$ as
  required.
\end{ProofOf}

\begin{remark}
\label{rem:barth}
If ${\rm char} \, K \not=3$ then Euler's identity shows that $X'$ is
defined by quadrics. It follows by Theorems~\ref{thm:get_trivec}
and~\ref{equal_schemes} that any genus $2$ Jacobian embedded in
$\PP^8$ via $|3 \Theta|$ is defined scheme-theoretically by quadrics.
In the case $K = \C$, this is a theorem of Barth \cite{Ba}, who gave
an ad hoc proof, not making any use of trivectors.  The result might
be found surprising, since the quadrics do not suffice to generate the
homogeneous ideal.
\end{remark}

As promised in Section~\ref{sec:statements}, we give an example to
show that condition (ii) in Theorem~\ref{thm:get_trivec} is needed for
the uniqueness statement.

\begin{example}
\label{ex:same_surface}
The trivectors 
\begin{align*}
\phi = & \,[167] + [189] + [234] - [257] + [268]
+ a_2[289] + a_3[349] - [358] + [369] \\ & - a_6[379]
+ a_4[389] - [459] - [479] - a_1[589],  
\end{align*}
and
\begin{align*} 
\psi = & -[478] + [469] - [123] - [357] - [368]
+ a_6[369] - a_1[129] - [256] + [289] \\ & - a_2[279]
+ a_4[269] - [159] - [179] - a_3[569],  
\end{align*}
define the same abelian surface $X_\phi = X_\psi$. Indeed, they have
the same Coble cubic (up to sign).  However, their associated odd
genus 2 curves (as computed using our normal forms algorithm) are
\[ y^2 + (a_1 x^2 + a_3 x) y = x^5 + a_2 x^4 + a_4 x^3 + a_6 x^2 + x, \]
and
\[ y^2 + (a_3 x^2 + a_1 x) y = x^5 + a_6 x^4 + a_4 x^3 + a_2 x^2 +
  x. \] These are clearly isomorphic as curves, but via an isomorphism
that does not preserve the marked Weierstrass point at infinity.  We
have arranged that $\phi$ and $\psi$ are related (term by term in the
above expressions) via $a_1 \leftrightarrow a_3$,
$a_2 \leftrightarrow a_6$, $v_1 \leftrightarrow v_4$,
$v_2 \leftrightarrow v_3$ and $v_6 \leftrightarrow v_8$.  We explain
how we computed $\psi$ from $\phi$ in
Example~\ref{ex:same_surface_revisited} below.
\end{example}


\part{Invariants and Minimisation}
\label{part2}

In this part we set up the invariant theory of trivectors. We give
algorithms for computing the invariants, covariants and
contravariants, and we show that the invariants give a formula for the
associated odd genus $2$ curve. One particularly important invariant
is the discriminant $\Delta$. We fix the scaling of $\Delta$ so that
it detects non-singularity of trivectors in all characteristics, and
explain how this is useful for testing local solubility. The
arithmetic applications of the covariants and contravariants are left
to Part~\ref{part3}.

This part culminates in our results on the minimisation of
trivectors. These show, for example, that if $(C,\infty)$ is an odd
genus $2$ curve defined over $\Q$, and $\phi$ is a trivector with
coefficients in~$\Q$ representing an element of the $3$-Selmer group
$S^{(3)}(\Jac C/\Q)$, then $\phi$ is equivalent to a trivector with
coefficients in~$\Z$ and the same discriminant (possibly up to a power
of $3$) as a minimal Weierstrass equation for $(C,\infty)$.  In fact,
our main theorem on minimisation is a local result, that we prove for
all primes $p \not= 3$.  The same theorem\footnote{They phrase the
  minimisation problem as one of finding integral representatives for
  orbits.}  was already proved by Romano and Thorne \cite{RT} for $p$
sufficiently large, as a key ingredient in their work on the average
sizes of $3$-Selmer groups of Jacobians of odd genus $2$ curves.
However in their version, proved using Lie theory, there is a long
(and as written not terribly explicit) list of restrictions on the
prime $p$. In contrast, our only restriction is to primes
$p \not = 3$.  By adapting ideas from \cite{CFS}, we expect to be able
to remove this restriction in future work.

Let $(C,\infty)$ be an odd genus $2$ curve with Weierstrass equation
\begin{equation*}
 y^2 + (a_1 x^2 + a_3 x + a_5) y
 = x^5 + a_2 x^4 + a_4 x^3 + a_6 x^2 + a_8 x + a_{10}.
\end{equation*}
The associated trivector in {\em Weierstrass form} is
\begin{equation*}
\begin{aligned}
  \pi(a_1, \ldots, a_{10}) = - & [167] + [189] + [234] - [257]
  - [268] - a_4[279] \\ & + a_2[289] - [358] - [369] +  a_8[378]
  - a_6[379] \\ & - [459] + a_{10}[478] - a_5[578] + a_3[579] - a_1[589].
\end{aligned}
\end{equation*}
This is the first of the three normal forms (the case $d=0$) in
Theorem~\ref{thm:listnormalforms}.  It describes the image of
$J = \Jac C$ in $\PP^8$ via $|3 \Theta|$.

In Section~\ref{sec:w_models} we show that every non-singular
trivector is $\Kbar$-equivalent to one in Weierstrass form. This
enables us, in Section~\ref{sec:invthy}, to set up the invariant
theory of trivectors. The natural scalings of the invariants are best
understood by first generalising Tate's formulaire from elliptic
curves to odd genus $2$ curves.  We do this in
Section~\ref{sec:weier}. In Sections~\ref{sec:weier},
\ref{sec:w_models} and~\ref{sec:invthy}, there are no restrictions on
the characteristic of our field $K$ except that, when we show that the
ring of invariants is a polynomial ring in $4$ variables, we assume
that $\Char K \not= 2,5$.

In Section~\ref{sec:cohom} we show that our normal forms realise the
connecting map for $3$-descent, and we give an interpretation of the
$3$-Selmer group in terms of trivectors. We also prove that the
invariants of a trivector give a formula for the associated odd
genus~$2$ curve.  This formula can be improved (in the sense of
removing powers of $2$ and $5$ from the discriminant) by modifying the
invariants.  We explain how to do this in
Section~\ref{sec:ainvariants}.  In Section~\ref{sec:eval} we give our
algorithms for evaluating the invariants, covariants and
contravariant. This extends and improves on work of Katanova \cite{Ka}
in the case of the invariants.  In Sections~\ref{sec:cohom}
and~\ref{sec:eval}, it is our running assumption that
$\Char K \not= 2,3,5$.

Our results on minimisation and local solubility are proved in
Section~\ref{sec:min_models}. For this we work over a local field $K$
with residue field $k$. In our main theorem (Theorem~\ref{thm:min}) we
assume $\Char k \not= 3$ (and hence $\Char K \not= 3$), but impose no
other restrictions on the characteristic of either field.

\section{Weierstrass equations for odd genus 2 curves}
\label{sec:weier}

The following formulae are the natural generalisation of Tate's
formulaire (see for example \cite[Chapter III]{Sil}) from elliptic
curves to genus 2 curves with a marked rational Weierstrass point. We
will use these formulae to fix our choice of generators for the ring
of invariants for trivectors.

We start with a Weierstrass equation
\begin{equation}
\label{Weqn}
 y^2 + (a_1 x^2 + a_3 x + a_5) y
 = x^5 + a_2 x^4 + a_4 x^3 + a_6 x^2 + a_8 x + a_{10}.
\end{equation}
Completing the square this becomes
\[ y^2 = 4 x^5 + b_2 x^4 + 2 b_4 x^3 + b_6 x^2 + 2 b_8 x + b_{10}, \]
where
\begin{equation} \label{def:b}
\begin{aligned}
  b_2 &= a_1^2 + 4 a_2, \\
  b_4 &= a_1 a_3 + 2 a_4, \\
  b_6 &= 2 a_1 a_5 + a_3^2 + 4 a_6, \\
  b_8 &= a_3 a_5 + 2 a_8, \\
  b_{10} &= a_5^2 + 4 a_{10}. 
\end{aligned}
\end{equation}
Making a shift in the $x$-coordinate gives the shorter Weierstrass
equation
\begin{equation}
\label{shorter-weqn}
 y^2 = x^5 - 250 c_4 x^3 + 2500 c_6 x^2 - 3125 c_8 x + 12500 c_{10}, 
\end{equation}
where
\begin{equation} \label{def:c}
\begin{aligned}
  c_4 &= b_2^2 - 20 b_4, \\
  c_6 &= b_2^3 - 30 b_2 b_4 + 100 b_6, \\
  c_8 &= 3 b_2^4 - 120 b_2^2 b_4 + 800 b_2 b_6 - 16000 b_8, \\
  c_{10} &= b_2^5 - 50 b_2^3 b_4 + 500 b_2^2 b_6 - 20000 b_2 b_8 + 200000 b_{10}. 
\end{aligned}
\end{equation}
The discriminant is
\begin{equation}
\label{def:Delta}
\Delta = \frac{1}{2^{24} \cdot 5^{15}}
\left| \begin{array}{cccc}  
  c_4 & 3 c_6 & c_8 & c_{10} \\
  3 c_6 & 6 c_4^2 + c_8 & 8 c_4 c_6 + c_{10} & c_4 c_8 \\
  c_8 & 8 c_4 c_6 + c_{10} & -5 c_4 c_8 + 24 c_6^2 & -6 c_4 c_{10} + 3 c_6 c_8 \\
  c_{10} & c_4 c_8 & -6 c_4 c_{10} + 3 c_6 c_8 & -8 c_6 c_{10} + c_8^2
       \end{array} \right|.
\end{equation}
The matrix here is taken from~\eqref{eqn:dot}.  A more complicated
variant of this matrix (differing by a few elementary row and column
operations, and curiously not symmetric) appears in
\cite[page~153]{Hunt96}, reproduced from \cite[page~339]{Maschke}.

The discriminant has the following properties.

\begin{lemma}
\label{prop-delta}
The discriminant $\Delta$ is an irreducible polynomial in
$\Z[a_1, \ldots, a_{10}]$. Over a field of arbitrary characteristic,
the curve defined by~\eqref{Weqn} is smooth if and only if
$\Delta \not= 0$.
\end{lemma}
\begin{proof} If we write~\eqref{Weqn} as $y^2 + h(x)y = f(x)$ then
  $\Delta = 2^{-8} {\rm disc} (h^2 + 4f)$. The result is then clear,
  except over fields of characteristic $2$, for which we refer to
  \cite[Theorem~1.7]{Lockhart1994}.
\end{proof}

If we change our Weierstrass equation by making a substitution
\begin{equation}
\label{change}
\begin{aligned}
    x &= u^2 x' + r, \\
    y &= u^5 y' + u^4 s_0 x'^2 + u^2 s_1 x' + s_2, 
\end{aligned}
\end{equation}  
then the coefficients $a_1,a_2,\ldots,a_{10}$ change as follows:
\begin{align*}
  u a'_1 &= a_1 + 2 s_0, \\
  u^2 a'_2 &= a_2 - s_0 a_1 + 5 r - s_0^2, \\
  u^3 a'_3 &= a_3 + 2 r a_1 + 2 s_1, \\
  u^4 a'_4 &= a_4 - s_0 a_3 + 4 r a_2
              - (2 r s_0 + s_1) a_1 + 10 r^2 - 2 s_0 s_1, \\
  u^5 a'_5 &= a_5 + r a_3 + r^2 a_1 + 2 s_2, \\
  u^6 a'_6 &= a_6 - s_0 a_5 + 3 r a_4 - (r s_0 + s_1) a_3 + 6 r^2 a_2
  - (r^2 s_0 + 2 r s_1 + s_2) a_1 \\ &\qquad + 10 r^3 - 2 s_0 s_2 - s_1^2, \\
  u^8 a'_8 &= a_8 + 2 r a_6 - s_1 a_5 + 3 r^2 a_4 - (r s_1 + s_2) a_3
  + 4 r^3 a_2 - (r^2 s_1 + 2 r s_2) a_1 \\ &\qquad + 5 r^4 - 2 s_1 s_2, \\
  u^{10} a'_{10} &= a_{10} + r a_8 + r^2 a_6 - s_2 a_5 + r^3 a_4 - r s_2 a_3
  + r^4 a_2 - r^2 s_2 a_1 + r^5 - s_2^2.
\end{align*}

The above constructions have the following easy consequence.

\begin{lemma}
\label{lem:Weqn-inv}
  Let $K$ be a field with ${\rm char} \, K \not= 2,5$.
  Then $K[c_4,c_6,c_8,c_{10}]$ is the subring of
  $K[a_1,a_2,a_3,a_4,a_5,a_6,a_8,a_{10}]$ invariant under all
  substitutions of the form~\eqref{change} with $u=1$.
\end{lemma}

\section{Weierstrass models}
\label{sec:w_models}

A trivector is a {\em Weierstrass model}, or is in {\em Weierstrass
  form}, if it is of the form $\phi = \pi(a_1, \ldots, a_{10})$ as
defined in the introduction to Part~\ref{part2}.  This is the first of
the three normal forms (the case $d=0$) in
Theorem~\ref{thm:listnormalforms}.  In this section we show that the
trivectors equivalent to a Weierstrass model are Zariski dense in
$\wedge^3 V$. We also describe how Weierstrass models transform when
we change our Weierstrass equation for the odd genus~$2$ curve.

The points considered in the next definition are the natural analogues
of the points of inflection on a smooth plane cubic.  Recall from
Theorem~\ref{thm:trivec_to_jac} that for each $P \in X$ we defined a
curve $C_P = \{ Q \in X | \phi(P,Q,-) = 0 \}$.

\begin{Definition}
\label{def:flex}
Let $\phi \in \wedge^3 V$ define a smooth surface $X \subset \PP^8$
with hyperplane section $H$.  We say that a point $P \in X$ is a {\em
  flex point} if $3. C_P \sim H$.
\end{Definition}

As illustrated by taking $P=(1:0: \ldots:0)$ in
Example~\ref{ex:same_surface}, the definition of a flex point depends
on the trivector $\phi$ and not just the surface $X$.

\begin{lemma}
  \label{lem:eqw}
  Every non-singular trivector is $\Kbar$-equivalent to a trivector in
  Weierstrass form.
\end{lemma}
\begin{proof}
  Let $\phi \in \wedge^3 V$ be a non-singular trivector. By definition
  this means that it defines a smooth surface $X \subset \PP^8$.
  Suppose we pick $P \in X$ and then run the algorithm in
  Theorem~\ref{thm:trivec_alg} to put $\phi$ in normal form. By
  Corollary~\ref{cor:trivecs}(iii) this gives a trivector in
  Weierstrass form if and only if $P$ is a flex point. The lemma is
  therefore equivalent to showing that the surface $X$ has at least
  one flex point (defined over $\Kbar$).

  We saw in Corollary~\ref{cor:get-tdcp} that $\phi$ defines a torsor
  divisor class pair $(X,[H])$, and hence, by the construction in
  Remark~\ref{tdcp=n-covering}, a $3$-covering $(X,\pi)$ of $\Pic^0 X$
  where $\pi : P \mapsto [3.C_P - H]$.  The flex points are the points
  in the fibre of $\pi$ above~$0$. Since $\pi$ is surjective on
  $\Kbar$-points this proves that flex points exist.

  An alternative proof that flex points exist is given in
  \cite[Section 6C]{RS}.
\end{proof}

\begin{corollary}
\label{cor:zdense}
The trivectors $\Kbar$-equivalent to a Weierstrass model are Zariski
dense in $\wedge^3 V$.
\end{corollary}
\begin{proof}
  Combine Theorem~\ref{thm:discr} and Lemma~\ref{lem:eqw}.
\end{proof}

Finally in this section, we record how a trivector in Weierstrass form
transforms when we change our equation for the odd genus 2 curve.

\begin{lemma}
  \label{lem:changecoords}
  Let $(C,\infty)$ be an odd genus $2$ curve defined by a Weierstrass
  equation~\eqref{Weqn}.  Let $\phi \in \wedge^3 V$ be the
  corresponding trivector in Weierstrass form. If we change our
  Weierstrass equation for $(C,\infty)$ via a
  substitution~\eqref{change} then $\phi$ transforms via some
  $(\la,T) \in {\mathbb G}_m \times \GL_9$ with
  $\la^3 \det T = u^{-1}$.
\end{lemma}

\begin{proof} 
  For a substitution of the form $x \leftarrow u^2 x$ and
  $y \leftarrow u^5 y$ we may take
 \begin{equation} 
 \label{rescale_by_u}
 (\la,T) = (u^{-15},{\Diag}( u^9, u^7, u^5, u^3, u^8, u^6, 1, u^2, u^4 )). 
 \end{equation}

For a substitution $x \leftarrow x + r$ we may take $\lambda = 1$ and
\[
T = \begin{pmatrix}
     1 & 3 r & 3 r^2 & r^3 & 0 & -a_1 r & T_{17} & T_{18} & -2 a_1 r^2 - a_3 r \\
     0 & 1 & 2 r & r^2 & 0 & 0 & 0 & 0 & 0 \\
     0 & 0 & 1 & r & 0 & 0 & 0 & 0 & 0 \\
     0 & 0 & 0 & 1 & 0 & 0 & 0 & 0 & 0 \\
     0 & 0 & 0 & 0 & 1 & -r & T_{57} & 2 r^3 + a_2 r^2 & -6 r^2 - 2 a_2 r \\
     0 & 0 & 0 & 0 & 0 & 1 & T_{67} & -r^2 & 2 r \\
     0 & 0 & 0 & 0 & 0 & 0 & 1 & 0 & 0 \\
     0 & 0 & 0 & 0 & 0 & 0 & -2 r & 1 & 0 \\
     0 & 0 & 0 & 0 & 0 & 0 & r^2 & -r & 1 
   \end{pmatrix}
 \]
where
\begin{align*}
  T_{17} &= -2 (a_1 r^4 + 2 a_3 r^3 + 3 a_5 r^2)
           + a_1 T_{57} - a_2 (a_3 r^2 + 2 a_5 r), \\
  T_{18} &= a_1 r^3 + a_3 r^2 + a_5 r, \\
  T_{57} &= -(6 r^4 + 4 a_2 r^3 + 2 a_4 r^2 + a_6 r), \\
  T_{67} &= 4 r^3 + 2 a_2 r^2 + a_4 r.
\end{align*}

For a substitution $y \leftarrow y + s_0 x^2 + s_1 x + s_2$ we may
take $\lambda = 1$ and
\[ T = \begin{pmatrix}
     1 & 0 & 0 & 0 & 0 & -s_1 & T_{17} & 0 & -s_2 \\
     0 & 1 & 0 & 0 & 0 & 0 & 0 & s_2 & -s_1 \\
     0 & 0 & 1 & 0 & 0 & 0 & -s_2 & 0 & s_0 \\
     0 & 0 & 0 & 1 & 0 & 0 & s_1 & -s_0 & 0 \\
     0 & s_0 & s_1 & s_2 & 1 & 0 & s_2 (s_1 + a_3) & -s_2 (s_0 + a_1) & s_1 (s_0 + a_1) \\
     0 & 0 & 0 & 0 & 0 & 1 & T_{67} & 0 & 0 \\
     0 & 0 & 0 & 0 & 0 & 0 & 1 & 0 & 0 \\
     0 & 0 & 0 & 0 & 0 & 0 & 0 & 1 & 0 \\
     0 & 0 & 0 & 0 & 0 & 0 & 0 & 0 & 1 
\end{pmatrix} \]
where
\begin{align*}
  T_{17} &= s_1 (2 s_0 + a_1)(2 s_2 + a_5) + s_0 s_2 a_3 - s_2 a_4 - s_0 a_8, \\
  T_{67} &= -s_2 a_1 - s_0 a_5 - 2 s_0 s_2. 
  \end{align*}
  The general case follows from these three special cases.
\end{proof}

\section{The invariants of a trivector}
\label{sec:invthy}

We consider the action of $\GL(V)$ on the space of trivectors
$\wedge^3 V$. Recalling the notation
$[ijk] = v_i \wedge v_j \wedge v_k$, elements of $\wedge^3 V$ may be
represented as
\[  a_{123} [123] + a_{124} [124] + \ldots + a_{789} [789], \]
 where there are 84 coefficients $a_{ijk}$ indexed by
 $1 \leqslant i < j < k \leqslant 9$.

\begin{Definition}
  An {\em invariant} $I$ of degree $d$ and weight $k$ is a homogeneous
  polynomial $I = I(a_{123},a_{124},\ldots,a_{789})$ of degree $d$
  such that $I \circ g = (\det g)^k I$ for all $g \in \GL(V)$.
\end{Definition}

Taking $g$ to be a scalar matrix we see that $d = 3k$.

Since $\SL(V)$ has dimension $80$ and $\wedge^3 V$ has dimension $84$
one might guess that there are $4$ invariants.  In fact the ring of
invariants is a polynomial ring in $4$-variables. In particular, there
are no relations.

We adapt the formalism of \cite[Section 4]{g1inv} to the current
situation.

\begin{Definition} \label{g2d1} A {\em genus $2$ model of degree $1$}
  is a Weierstrass equation of the form~\eqref{Weqn}.  We write
  $X_1 = {\mathbb A}^8$ for the space of all genus $2$ models of
  degree $1$, and, over any ring $R$, write
  $R[X_1] = R[a_1, \ldots, a_{10}]$ for its coordinate ring.

  Let ${\mathcal G}_1$ be the group of all
  transformations~\eqref{change}. We define $\det : \GG_1 \to \Gm$ via
  $(r,s_0,s_1,s_2,u) \mapsto u$ and let $G_1$ be the kernel.  We noted
  in Lemma~\ref{lem:Weqn-inv} that if $\Char K \not=2,5$ then
  $K[X_1]^{G_1} = K[c_4,c_6,c_8,c_{10}]$
\end{Definition}

\begin{Definition} \label{g2d3} A {\em genus $2$ model of degree $3$}
  is a trivector. We write $X_3 = \wedge^3 V$ for the 84-dimensional
  affine space of trivectors, and, over any ring $R$, write
  $R[X_3] = R[ a_{123},a_{124},\ldots,a_{789} ]$ for its coordinate
  ring.

  Let ${\mathcal G}_3 = \mathbb{G}_m \times \GL_9$. We define
  $\det : \GG_3 \to \Gm$ via $(\la,T) \mapsto \la^3 \det T$ and let
  $G_3$ be the kernel.  These groups act on $X_3 = \wedge^3 V$ in the
  natural way, where the first factor acts by scalar multiplication.
\end{Definition}

For $n=1,3$ the ring of invariants is
\[ K[X_n]^{G_n} = \{ F \in K[X_n] \, | \, F \circ g = F \text{ for all
  } g \in G_n(\Kbar)\}. \]
It is graded by weight, where the graded piece of weight $k$ is
\[ K[X_n]_k^{G_n} = \{ F \in K[X_n] \, | \, F \circ g 
= (\deg g)^k F \text{ for all } g \in \mathcal{G}_n(\Kbar)\}. \]

Let $\pi : X_1 \to X_3$ be the map defined in the introduction to
Part~\ref{part2} sending $(a_1, \ldots, a_{10})$ to the corresponding
trivector in Weierstrass form.  It induces by pull back a ring
homomorphism $\pi^*: K[X_3] \to K[X_1]$. By
Lemma~\ref{lem:changecoords}, this restricts to a homomorphism of
graded rings
\[ \pi^* : K[X_3]^{G_3} \to K[X_1]^{G_1} \]
where the grading is by weight. 

\begin{lemma}
\label{lem:levelredn}
The map $\pi^* : K[X_3]^{G_3} \to K[X_1]^{G_1}$ is an injective homomorphism of
graded rings.
\end{lemma}
\begin{proof} We must show that $\pi^*$ is injective. We are free to
  assume that $K$ is algebraically closed.  If $F \in K[X_3]^{G_3}$ is
  a homogeneous invariant vanishing on all trivectors in Weierstrass
  form, then it also vanishes on all trivectors equivalent to one in
  Weierstrass form. By Corollary~\ref{cor:zdense} these trivectors are
  Zariski sense in $X_3$. It follows that $F$ is identically zero, and
  hence $\pi^*$ is injective.
\end{proof}

The invariants $c_4$, $c_6$, $c_8$, $c_{10}$ and $\Delta$ in the
following theorem are polynomials of degrees $12$, $18$, $24$, $30$
and $120$ in $84$ variables. They are far too large for there to be
any hope of proving they exist simply by writing them down.

\begin{theorem}
\label{thm1}
There are invariants $c_4,c_6,c_8,c_{10},\Delta \in \Z[X_3]$ of
weights $4,6,8,10$ and $40$, related by~\eqref{def:Delta}, such that
\begin{enumerate}
\item If $K$ is a field with ${\rm char} \, K \not=2,5$ then
  $K[X_3]^{G_3} = K[c_4,c_6,c_8,c_{10}]$.
\item Over a field of arbitrary characteristic, the subscheme
  $X \subset \PP^8$ defined by $\phi \in \wedge^3V$ is a smooth
  surface if and only if $\Delta(\phi) \not= 0$.
\item When specialised to a trivector
  $\phi = \pi(a_1, \ldots, a_{10})$ in Weierstrass form, the
  invariants $c_4,c_6,c_8,c_{10}, \Delta$ are given by the formulae in
  Section~\ref{sec:weier}.
\item The polynomials $c_4,c_6,c_8,c_{10}, \Delta \in \Z[X_3]$ are
  primitive, i.e., each of these polynomials has integer coefficients
  with gcd equal to $1$.
\end{enumerate}
\end{theorem}

\begin{proof}
  We first claim that the map in Lemma~\ref{lem:levelredn} is
  surjective when $K= \Q$, in other words that
  $\Q[\wedge^3 V]^{\SL(V)}$ is generated in degrees $12$, $18$, $24$,
  $30$. In fact this has long been known: see entry 9 in~\cite[Table
  on page 492]{Vin}.  The surjectivity also follows from our
  evaluation algorithms in Section~\ref{sec:eval}.

  We now know that $c_4,c_6,c_8,c_{10},\Delta \in \Z[X_1]^{G_1}$
  extend to invariants in $\Q[X_3]^{G_3}$. By abuse of notation, these
  invariants are again denoted $c_4,c_6,c_8,c_{10},\Delta$.  Arguing
  exactly as in \cite[Lemma 4.15]{g1inv}, it follows from
  Lemma~\ref{lem:levelredn} with $K = {\mathbb F}_p$ (for $p$ running
  over all primes) that $c_4,c_6,c_8,c_{10},\Delta$ have integer
  coefficients.  Now (iii) holds by construction, and (iv) follows
  from the fact that the polynomials
  $c_4,c_6,c_8,c_{10},\Delta \in \Z[X_1] = \Z[a_1, \ldots, a_{10}]$ in
  Section~\ref{sec:weier} are primitive.  Since the image of an
  invariant in $\Z[X_3]$ in $K[X_3]$ is again an invariant, it follows
  that the map $\pi^*$ in Lemma~\ref{lem:levelredn} satisfies
  $K[c_4,c_6,c_8,c_{10}] \subset {\rm Im} (\pi^*) \subset
  K[X_1]^{G_1}$.  If $\Char K \not=2,5$ then by
  Lemma~\ref{lem:Weqn-inv} these inclusions are equalities.  This
  proves (i).

  It only remains to prove (ii). We do this by relating $\Delta$ to
  the invariant $\delta \in K[\wedge^3 V]$ in
  Theorem~\ref{thm:discr}. It is clear that $\delta$ is an invariant.
  Let $\phi = \pi(a_1, \ldots, a_{10})$. If $\Delta(\phi) \not= 0$
  then by Lemma~\ref{prop-delta} the $a_i$ define a smooth curve of
  genus $2$.  Theorem~\ref{thm:listnormalforms} tells us that $\phi$
  defines a smooth surface and so $\delta(\phi) \not= 0$. Therefore
  $\{ \pi^* \delta = 0\} \subset \{ \pi^* \Delta = 0 \}$. Since
  $\pi^* \Delta$ is irreducible (see Lemma~\ref{prop-delta}) it
  follows that $\pi^* \delta = c (\pi^* \Delta)^r$ for some
  $c \in K^\times$ and $r \geqslant 1$. Since $\pi^*$ is injective we
  have $\delta = c \Delta^r$, and since $\delta$ is irreducible we
  have $r=1$. Now (ii) follows from Theorem~\ref{thm:discr}.
\end{proof}

\section{Some Galois cohomology}
\label{sec:cohom}

In this section we first show that our normal forms give a formula for
the connecting map in Galois cohomology.  Next we prove that the
invariants of a trivector give a formula for the associated genus $2$
curve (as defined in Theorem~\ref{thm:get-C}).  We also explain how
the $3$-Selmer group of an odd genus $2$ Jacobian may be realised
explicitly in terms of trivectors.

Let $(C,\infty)$ be an odd genus $2$ curve and let $J = \Jac C$.  Let
$n \geqslant 2$ be an integer. We work over a perfect field $K$ of
characteristic not dividing $n$.

In Definition~\ref{two-defs} we defined the {\em level $n$ torsor
  divisor class pairs} $(X,[D])$ and the {\em $n$-coverings} $(X,\pi)$
of $J$. These are the twists of $(J,[n\Theta])$ and $(J,[n])$
respectively.  Since these base objects each have automorphism group
$J[n]$, both the torsor divisor class pairs and the $n$-coverings are
parametrised by $H^1(K,J[n])$.

Taking Galois cohomology of the short exact sequence
$0 \to J[n] \to J \stackrel{\times n}{\to} J \to 0$ gives the Kummer
exact sequence
  \[ 0 \to J(K)/nJ(K) \stackrel{\delta}{\to} H^1(K,J[n]) \to
    H^1(K,J)[n] \to 0. \]

\begin{lemma}
\label{lem:connecting}
The connecting map $\delta$ sends
$P \mapsto (J,[(n-1) \Theta + \Theta_{-P}])$.
\end{lemma}
\begin{proof}
  Let $Q \in J$ with $n Q = P$. Then
  $(n - 1) \Theta + \Theta_{-P} \sim n \Theta_{-Q} = \tau_Q^*(n
  \Theta)$ so that
  \[ \tau_Q : (J,[(n - 1) \Theta + \Theta_{-P}]) \to (J,[n \Theta]) \]
  is a $\Kbar$-isomorphism of torsor divisor class pairs.  The cocycle
  $\sigma \mapsto \sigma(\tau_Q) \tau_Q^{-1}$ then corresponds to
  $\sigma \mapsto \sigma Q - Q$, which is exactly the definition of
  $\delta(P)$.
\end{proof}

Taking $n = 3$ we immediately deduce the following theorem.  We note
that, by Corollary~\ref{cor:get-tdcp}, any non-singular trivector with
associated genus $2$ curve $C$ determines a level $3$ torsor divisor
class pair for $J = \Jac C$, and hence a class in $H^1(K,J[3])$.

\begin{theorem}
\label{thm:connecting-map}
Let $(C,\infty)$ be an odd genus $2$ curve and let $P \in J(K)$ where
$J = \Jac C$.  Let $\phi \in \wedge^3 V$ be the trivector in normal
form, representing $(J,[2 \Theta + \Theta_{-P}])$, as specified in
Theorem~\ref{thm:listnormalforms}.  Then the connecting map
$\delta : J(K)/3J(K) \to H^1(K,J[3])$ sends $P$ to the class of
$\phi$.
\end{theorem}

We assume for the rest of this section that
${\rm char} \, K \not=2,3,5$.  We say that a trivector is in {\em
  shorter Weierstrass form} if it is of the form
$\pi(a_1, \ldots, a_{10})$ with $a_1 = a_2 = a_3 = a_5 = 0$.

\begin{lemma}
\label{lem:tosw}
Every non-singular trivector $\phi \in \wedge^3 V$ is
$\SL(V)$-equivalent to the unique trivector in shorter Weierstrass
form with the same invariants.
\end{lemma}
\begin{proof}
  We know by Lemmas~\ref{lem:eqw} and~\ref{lem:changecoords} that
  $\phi$ is $\SL(V)$-equivalent to a trivector in shorter Weierstrass
  form, say with coefficients $a_4,a_6,a_8,a_{10}$.  This trivector is
  uniquely determined by its invariants
  \[(c_4,c_6,c_8,c_{10})=(-40 a_4,400 a_6,-32000 a_8, 800000
    a_{10}). \qedhere \]
\end{proof}

The following lemma is based in part on \cite[Proposition 4.5(c)]{RS}.
We recall (see Definition~\ref{def:flex}) that $P \in X$ is a flex
point if $3.C_P \sim H$. If $X$ is a torsor under an abelian surface
$J$, then the set of flex points is a torsor under $J[3]$.

\begin{lemma}
\label{lem:J3}
Let $\phi \in \wedge^3 V$ be a non-singular trivector defining
$X \subset \PP^8$, a torsor under an abelian surface $J$.  Let
$M \in {\rm Stab}_{\GL(V)} \phi$. Then
\begin{enumerate}
\item If $M$ acts on $X$ as translation by an element of $J[3]$ then
  $\det M = 1$ and $M^3 = I$.
\item If $M$ fixes a flex point $P \in X$ and $\det M = 1$ then $M$ is
  a scalar matrix.
\item If $\det M = 1$ then $M$ acts on $X$ as translation by an
  element of $J[3]$. In particular there is a short exact sequence
  \begin{equation}
    \label{heis3}
     0 \ra \mu_3 \ra {\rm Stab}_{\SL(V)} \phi 
     \stackrel{\eps}{\ra} J[3] \ra 0. 
  \end{equation}
\end{enumerate}
\end{lemma}

\begin{proof} 
  (i) We may work over an algebraically closed field and by
  Lemma~\ref{lem:eqw} suppose that $\phi$ defines
  $J = \Jac C \subset \PP^8$ embedded by $|3 \Theta|$. Let
  $\tau_T : J \to J$ be translation by $T \in J[3]$. Since
  $\tau_T^*(3 \Theta) \sim 3 \Theta$ and $[-1]^* \Theta = \Theta$, it
  follows by the uniqueness part of Theorem~\ref{thm:get_trivec} that
  there exist $M_T$ and $U$ in ${\rm Stab}_{\GL(V)} \phi$ that act on
  $J$ as $\tau_T$ and $[-1]$ respectively. We consider the commutator
  \[ M = M_T U M_T^{-1} U^{-1}. \] It acts on $J$ as translation by
  $2T$ and has $\det M = 1$.  Since the matrices $M_T$ and
  $U M_T^{-1} U^{-1}$ are scalar multiples, they clearly commute. So
  if $M_T^3 = \la I$ then
  \[ M^3 = M_T^3 (U M_T^{-1} U^{-1})^3 = (\la I)(\la^{-1} I) = I. \]
  Since the map $J[3] \to J[3]; T \mapsto 2T$ is surjective, and
  rescaling $M$ by a cube root of unity does not change the required
  conclusions, the result follows. \\
  (ii) By running the algorithm in Theorem~\ref{thm:trivec_alg} we may
  suppose that $\phi$ is in normal form and $P=(1:0: \ldots:0)$. Since
  $P$ is a flex point it follows, as in the proof of
  Lemma~\ref{lem:eqw}, that $\phi$ is in Weierstrass form. By
  Lemma~\ref{lem:changecoords} we may assume that $\phi$ is in shorter
  Weierstrass form, say with coefficients $a_4,a_6,a_8,a_{10}$.  Since
  $M$ fixes both $\phi$ and $P$, it defines an automorphism of the
  surface $X$ that restricts to an automorphism of the odd genus $2$
  curve $(C_P,P)$. By Lemma~\ref{lem:embC} the latter has Weierstrass
  equation $y^2 = x^5 + a_4 x^3 + a_6 x^2 + a_8 x + a_{10}$, and so
  (because of our assumption $\Char K \not= 2,5$) only has
  automorphisms of the form $(x,y) \mapsto (u^2x,u^5y)$ where
  $u \in K^\times$.
  
  By Lemma~\ref{lem:changecoords} (or more
  specifically~\eqref{rescale_by_u}) there exists
  $M_1 \in \Stab_{\GL(V)} \phi$ with $\det M_1 = u^{-1}$ that induces
  the same automorphism of $C_P$.  By the rigidity lemma, any
  non-trivial automorphism of $X$ has fixed locus a finite union of
  proper abelian subvarieties (i.e., points and genus $1$
  curves). Therefore any automorphism of $X$ is uniquely determined by
  its action on the genus 2 curve $C_P$.  It follows by
  Corollary~\ref{cor:spans} that $M_1 = \zeta M$ for some
  $\zeta \in K^\times$. Since $M,M_1 \in \Stab_{\GL(V)} \phi$ we have
  $\zeta^3 = 1$ and hence $u^{-1} = \det M_1 = \det M = 1$. Repeating
  the argument in this paragraph with $M_1 = I$ shows that $M$ is a
  scalar matrix. \\
  (iii) By composing with a translation map as in (i), we may suppose
  that $M$ fixes a flex point $P$.  Then by (ii) it must act trivially
  on $X$. However the only scalars that act trivially on $\phi$ are
  the cube roots of unity. The surjectivity of $\eps$ is proved using
  the uniqueness part of Theorem \ref{thm:get_trivec}, exactly as in
  the proof of (i).
\end{proof}

We prepare for the proof of Theorem~\ref{thm:invtog2} by proving the
following weaker version.
\begin{lemma}
\label{lem:same_genus2}
Let $\phi$ and $\phi'$ be non-singular trivectors defined over $K$,
with the same invariants $c_4,c_6,c_8,c_{10}$.  Then their associated
odd genus $2$ curves (as defined in Theorem~\ref{thm:get-C}) are
isomorphic over $K$.
\end{lemma}
\begin{proof}
  By Lemma~\ref{lem:tosw} we have $\phi' = M \phi$ for some
  $M \in \SL(V)$.
  
  Let $\phi$ define $X \subset \PP^8$, a torsor under $J$, and let
  $\phi'$ define $X' \subset \PP^8$, a torsor under $J'$. Let
  $\psi : X \to X'$ be the isomorphism of surfaces defined over
  $\Kbar$ induced by $M$.  By the rigidity lemma, it induces a
  well-defined isomorphism of abelian varieties
  \[ \Psi : J \to J'; \,\, Q - R \mapsto \psi(Q) - \psi(R). \]
  Lemma~\ref{lem:J3}(iii) shows that for each $\sigma \in \Gal(\Kbar/K)$
  the map $\sigma(\psi) \psi^{-1}$ is a translation map. It follows
  that $\sigma(\Psi) \Psi^{-1}$ is the identity map. Therefore $\Psi$ is 
  defined over $K$. It restricts to an isomorphism
  between
  \[ C = \{ Q - R \in J | Q,R \in X \text{ with } \phi(Q,R,-) = 0 \}, \]
  and
  \[ C' = \{ Q - R \in J' | Q,R \in X' \text{ with } \phi'(Q,R,-)
    = 0 \}.\] 
   According to Theorem~\ref{thm:get-C}, the associated odd
   genus $2$ curves are $(C,0)$ and $(C',0)$.
   Since $\Psi(0) = 0$ these are clearly isomorphic.
\end{proof}

We prove that the invariants of a trivector, as defined in
Theorem~\ref{thm1}, give a formula for the associated odd genus $2$
curve.

\begin{theorem}
\label{thm:invtog2}
Let $K$ be a field with ${\rm char} \, K \not=2,3,5$.  Let
$\phi \in \wedge^3 V$ be a trivector with coefficients in $K$,
defining a smooth surface $X \subset \PP^8$.  Then the associated odd
genus $2$ curve has Weierstrass equation
\[ y^2 = x^5 - 250 c_4(\phi) x^3 + 2500 c_6(\phi) x^2 
   - 3125 c_8(\phi) x + 12500 c_{10}(\phi). \]
\end{theorem}
\begin{proof}
  By Lemma~\ref{lem:tosw} we may write $\phi = M \phi_0$ where
  $M \in \SL(V)$ and $\phi_0$ is in shorter Weierstrass form.  Since
  $\phi$ and $\phi_0$ have the same invariants, we see by
  Lemma~\ref{lem:same_genus2} that it suffices to prove the case
  $\phi = \phi_0$. In this case the associated odd genus $2$ curve (as
  defined in Theorem~\ref{thm:get-C}) is $C_P$ for any $P \in X(K)$.
  We choose $P = (1:0: \ldots: 0)$. Lemma~\ref{lem:embC} then shows
  that $C_P$ is isomorphic to the original genus~$2$ curve in
  Theorem~\ref{thm:listnormalforms}. The proof is completed by
  Theorem~\ref{thm1}(iii) and~\eqref{shorter-weqn}.
\end{proof}

We have already seen how a trivector determines a torsor divisor class
pair (equivalently $3$-covering) and hence an element of
$H^1(K,J[3])$. The following remark gives a more direct way to compute
the Galois cohomology class from the trivector.

\begin{remark}
\label{rem:getcocycle}
Let $\phi$ be a non-singular trivector defined over $K$. By
Lemma~\ref{lem:tosw} we may write $\phi = M \phi_0$ where
$M \in \SL(V)$ and $\phi_0$ is in shorter Weierstrass form. Since
$\phi$ and $\phi_0$ have the same invariants, $\phi_0$ is defined over
$K$. By Lemma~\ref{lem:same_genus2} (or Theorem~\ref{thm:invtog2}) we
know that $\phi$ and $\phi_0$ have the same associated odd genus $2$
curve $(C,\infty)$.  Then $\phi$ defines $X \subset \PP^8$ (say, with
hyperplane section $H$) a torsor under $J = \Jac C$ and $\phi_0$
defines $J \subset \PP^8$ embedded by $|3 \Theta|$. The matrix $M$
induces an isomorphism of torsor divisor class pairs
$(X,[H]) \isom (J,[3 \Theta])$.  The class of $\phi$ in $H^1(K,J[3])$
is therefore represented by the cocycle
$\sigma \mapsto \eps(\sigma(M) M^{-1})$, where $\eps$ is the right
hand map in~\eqref{heis3}.
\end{remark}

Starting from the short exact sequence~\eqref{heis3}, with $\phi_0$ in
place of $\phi$, and taking the long exact sequence of non-abelian
Galois cohomology gives
\begin{equation}
\label{les}
K^\times/ (K^\times)^3 \ra H^1(K,\Stab_{\SL(V)}\phi_0) 
\stackrel{\eps_*}{\ra} H^1(K,J[3]) \stackrel{\Ob}{\ra} \Br(K)[3].
\end{equation}

We recall from Section~\ref{sec:invthy} that there is a natural action
of $\GG_3 = \Gm \times \GL(V)$ on $\wedge^3 V$ (where the first factor
acts by scalar multiplication), and that we defined a subgroup
$G_3 = \{ (\la,T) \in \GG_3 | \la^3 \det T = 1 \}$.  We say that
trivectors in the same $G_3(K)$-orbit are {\em properly}
$K$-equivalent.

The following two results
refine~\cite[Theorem 5.5 and Proposition 6.1]{RS}.
\begin{lemma}
\label{lem:kerob}
The pointed set $\Ker(\Ob)$ parametrises all trivectors
$\phi \in \wedge^3 V$, with the same invariants $c_4,c_6,c_8,c_{10}$
as $(C,\infty)$, up to proper $K$-equivalence.
\end{lemma}
\begin{proof}
  We extend the action of $G_3$ on $\wedge^3 V$ to an action on
  $\Gm \times \wedge^3 V$ via
  \[ (\la,T): (\alpha,\phi) \mapsto (\la \alpha, (\la,T)\phi). \] Then
  $\Stab_{G_3} (1,\phi_0) = \Stab_{\SL(V)} \phi_0$. Since
  $H^1(K,G_3) = 0$ it follows that the pointed set
  $H^1(K,\Stab_{\SL(V)} \phi_0)$ parametrises all pairs
  $(\alpha,\phi) \in K^\times \times \wedge^3 V$ such that $\phi$ has
  the same invariants as $\phi_0$, up to $G_3(K)$-equivalence.

  We interpret the map $\eps_*$ in~\eqref{les} as the forgetful map
  $(\alpha,\phi) \mapsto \phi$.  Then ${\rm Im}(\eps_*) = \Ker(\Ob)$
  has the stated interpretation.
\end{proof}

\begin{corollary}
  Let $K$ be a number field. Then the $3$-Selmer group $S^{(3)}(J/K)$
  parametrises all trivectors $\phi \in \wedge^3 V$ such that
\begin{enumerate}
\item $\phi$ has the same invariants $c_4,c_6,c_8,c_{10}$ as
  $(C,\infty)$, and
\item $X_\phi(K_v) \not= \emptyset$ for all places $v$ of $K$,
\end{enumerate}
up to proper $K$-equivalence.
\end{corollary}
\begin{proof}
  We know by Theorem~\ref{thm:connecting-map} and
  Remark~\ref{rem:getcocycle} that elements in the image of the
  connecting map $J(K)/3J(K) \to H^1(K,J[3])$ belong to
  ${\rm Im}(\eps_*) = \Ker(\Ob)$. In other words, they have trivial
  obstruction. It follows by the local global principle for the Brauer
  group $\Br(K)$ that elements of the Selmer group $S^{(3)}(J/K)$ have
  trivial obstruction. We are done by Lemma~\ref{lem:kerob}.
\end{proof}

\section{Modifying the invariants}
\label{sec:ainvariants}

Let $\phi \in \wedge^3 V$ be a trivector with coefficients in $\Z$,
and non-zero discriminant $\Delta(\phi)$.  Theorem~\ref{thm:invtog2}
gives an equation for the associated odd genus $2$ curve $(C,\infty)$.
However the equation given there has discriminant
$2^{40}5^{40} \Delta(\phi)$.  In this section we prove that there is
an equation for $(C,\infty)$, still with coefficients in $\Z$, that
has discriminant $\Delta(\phi)$.  The analogous result for plane
cubics was proved in \cite{ART}.  Since most of the formulae are too
large to write out explicitly, our approach is closer to that in
\cite{minred5}, which treated genus one curves of degree $5$.

The basic idea is that we ``work back'' through the formulae in
Section~\ref{sec:weier} from the $c$-invariants to the $a$-invariants.
We use these modified formulae in Section~\ref{sec:min_models} to show
that our minimisation results are ``best possible'' in residue
characteristics~$2$ and~$5$.  This section could be skipped on a first
reading.

\begin{theorem} 
\label{thm:arvt}
There exist $a_1,a_2,a_3,a_4,a_5,a_6,a_8,a_{10} \in \Z[ \wedge^3 V ]$
such that the invariants $c_4,c_6,c_8,c_{10}$ in Theorem~\ref{thm1}
are given by~\eqref{def:b} and~\eqref{def:c}.
\end{theorem}
\begin{proof}
  The starting point for the proof is that we already proved in
  Theorem~\ref{thm1} that the polynomials
  $c_4,c_6,c_8,c_{10} \in \Z[\wedge^3 V]$ have integer coefficients.
  When specialised to a Weierstrass model (the first of the three
  normal forms in Theorem~\ref{thm:listnormalforms}) these invariants
  are given by~\eqref{def:b} and~\eqref{def:c}.  By
  Corollary~\ref{cor:zdense} the trivectors equivalent to a
  Weierstrass model are Zariski dense in $\wedge^3 V$.

  The polynomials $a_1, \ldots, a_{10} \in \Z[\wedge^3 V]$ we
  construct are not invariants. We will however arrange that they are
  isobaric (i.e., invariant under all diagonal matrices of determinant
  $1$) and evaluate on a Weierstrass model to the coefficients of the
  same name.  We say that a polynomial in $\Z[\wedge^3 V]$ is an {\em
    invariant mod $N$} if its image in $R[\wedge^3 V]$ is
  $\SL_9(R)$-invariant for any $\Z/N\Z$-algebra $R$. In checking this
  condition it suffices to check invariance under the tautological
  matrix $g \in \SL_9(R)$ where $R = (\Z/ N\Z) [g_{ij}]/(\det g = 1)$.

  In characteristic $2$, there is an invariant of weight $1$ (so
  degree $3$) given by \[ \sum a_{123} a_{456} a_{789} \] where the
  sum is over all $9!/(3!)^4 = 280$ partitions of $\{1, \ldots, 9\}$
  into $3$ subsets of size $3$. We let $a_1$ be any lift of this
  polynomial to $\Z[ \wedge^3 V ]$ such that $a_{167} a_{234} a_{589}$
  has coefficient $1$.  This choice is made so that $a_1$ (the
  polynomial just defined) evaluates on a Weierstrass model to $a_1$
  (a coefficient of the Weierstrass model).  Since $a_1$ is an
  invariant mod $2$ it follows that $a_1^2$ is an invariant mod $4$.

  In characteristic $5$, we have $c_4^3 = c_6^2$ as follows
  from~\eqref{def:c} when we specialise to a Weierstrass model, and in
  general since the trivectors equivalent to a Weierstrass model are
  Zariski dense in $\wedge^3 V$. By unique factorisation in
  $\F_5[ \wedge^3 V ]$ we have $c_4 \equiv h^2 \pmod{5}$ and
  $c_6 \equiv h^3 \pmod{5}$ for some $h \in \F_5[ \wedge^3 V ]$.  Then
  $h$ is an invariant mod $5$, and it evaluates on a Weierstrass model
  (with coefficients $a_1, a_2, \ldots, a_{10}$) to
  $a_1^2 + 4 a_2 \pmod{5}$.

  By the Chinese remainder theorem we may pick
  $b_2 \in \Z[ \wedge^3 V ]$ with $b_2 \equiv a_1^2 \pmod{4}$ and
  $b_2 \equiv h \pmod{5}$.  Then $b_2$ is an invariant mod $20$, and
  evaluating it on a Weierstrass model (with coefficients
  $a_1, a_2, \ldots, a_{10}$) we have
  $b_2 \equiv a_1^2 + 4 a_2 \pmod{20}$.  We pick $b_2$ so that this
  congruence is an equality.  This is possible since each monomial
  appearing in $b_2 \pmod{20}$ must by weight considerations evaluate
  on a Weierstrass model to $0$, $\pm a_1^2$ or $\pm a_2$.

  We put $b_i = f_i(b_2)$ for $i=4,6,8,10$ where
  \begin{equation}
    \label{congr:b}
    \begin{aligned}
      f_4(x) &= (x^2 - c_4)/(2^2 \cdot 5), \\
      f_6(x) &= (x^3 - 3 c_4 x + 2 c_6)/(2^3 \cdot 5^2), \\
      f_8(x) &= (x^4 - 6 c_4 x^2 + 8 c_6 x - c_8)/(2^7 \cdot 5^3), \\
      f_{10}(x) &= (x^5 - 10 c_4 x^3 + 20 c_6 x^2 - 5 c_8 x + 4
      c_{10})/(2^8 \cdot 5^5).
    \end{aligned}
  \end{equation}
  The $b_i$ and $c_i$ are now related as in~\eqref{def:c}.  The $b_i$
  have the property that when specialised to a Weierstrass model (with
  coefficients $a_1, a_2, \ldots, a_{10}$), they are given
  by~\eqref{def:b}. Indeed we arranged that this is true for $b_2$,
  and for the remaining $b_i$ this follows from the corresponding
  property for the $c_i$.  We compute
  \begin{equation}
    \label{some-diffs}
    \begin{aligned}
      f_4(b_2 + 20 \la) - f_4(b_2) &= 2 b_2 \la + 20 \la^2, \\  
      f_6(b_2 + 20 \la) - f_6(b_2) &= 6 b_4 \la + 6 b_2 \la^2 + 40 \la^3, \\
      f_8(b_2 + 20 \la) - f_8(b_2) &= b_6 \la + 3 b_4 \la^2 + 2 b_2 \la^3 
          + 10 \la^4, \\
      f_{10}(b_2 + 20 \la) - f_{10}(b_2) &= 2 b_8 \la + b_6 \la^2
          + 2 b_4 \la^3 + b_2 \la^4 + 4 \la^5. \\
  \end{aligned}
\end{equation}

We show successively that $b_4,b_6,b_8,b_{10}$ have integer
coefficients.  So suppose we have shown that the $b_i$ have integer
coefficients for all $i < k$. We pick a positive integer $N$ so that
$N f_k(x)$ has coefficients in $\Z[c_4,c_6,c_8,c_{10}]$.  Since
$c_4,c_6,c_8,c_{10}$ are invariants we have
$N f_k(b_2) \circ g = N f_k(b_2 \circ g)$ for any $g \in \SL_9(R)$ and
any ring~$R$.  Since $b_2$ is an invariant mod 20 we have
$b_2 \circ g = b_2 + 20 \lambda$ for some $\lambda \in R[\wedge^3 V]$.
Since the $b_i$ for $i<k$ have integer coefficients it follows
by~\eqref{some-diffs} that $N b_k = N f_k(b_2)$ is an invariant
mod~$N$. Evaluated on a Weierstrass model (with coefficients
$a_1, \ldots, a_{10}$) we know that $b_k$ is given by~\eqref{def:b},
and so $N b_k$ vanishes mod $N$. Since the trivectors equivalent to a
Weierstrass model are Zariski dense in $\wedge^3 V$ it follows that
$N b_k$ vanishes mod $N$, i.e., $b_k$ has integer coefficients.

In the first two equations in~\eqref{some-diffs} all the coefficients
on the right hand side are even. Therefore not just $b_2$, but also
$b_4$ and $b_6$ are invariants mod $2$. It follows that
$b_2 b_6 - b_4^2 \equiv 0 \pmod{2}$ since by~\eqref{def:b} this is
true on all Weierstrass models.  We have already chosen
$a_1 \in \Z[\wedge^3 V]$ with $b_2 \equiv a_1^2 \pmod{2}$.  Therefore
$b_4 \equiv a_1 a_3 \pmod{2}$ and $b_6 \equiv a_3^2 \pmod{2}$ for some
$a_3 \in \F_2[\wedge^3 V]$.  We choose any lift of $a_3$ to
$\Z[\wedge^3 V]$ such that it evaluates on a Weierstrass model to the
coefficient of the same name.  Since $a_1$ and $b_4$ are invariants
mod $2$ it follows that $a_3$ is an invariant mod $2$.

We claim that
\begin{equation}
\label{morecongr}
\begin{aligned}
    b_6^2 + 4 b_4 b_8 + 4 b_2 b_{10} & \equiv a_3^4 \pmod{8}, \\
    b_2 b_6^2 - b_4^2 b_6 + 2 b_2 b_4 b_8 & \equiv 0 \pmod{4}, \\
    b_2 b_8^2 - b_4^2 b_{10} & \equiv 0 \pmod{4}.
\end{aligned}
\end{equation}
These congruences are satisfied when the $b_i$ are given
by~\eqref{def:b}, and so hold for any Weierstrass model.  To prove
that they hold in general it suffices to show that each side is an
invariant mod 8 or mod 4 as appropriate.  Since $a_3$ is an invariant
mod~$2$ it follows that $a_3^4$ is an invariant mod~$8$.  So we only
need to consider the left hand sides. We write each in the form
$f(b_2)$ where $f \in \Q[c_4,c_6,c_8,c_{10}][x]$. Then
$f(b_2 + 20 \lambda) - f(b_2) = f_1 \lambda + f_2 \lambda^2 + \ldots$
for some coefficients $f_1,f_2, \ldots$.  We checked by computer
algebra that in the first case the $f_i$ belong to
$8 \Z[b_2,b_4,b_6,b_8,b_{10}]$, in the second case they belong to
$4 \Z[b_2,b_4,b_6,b_8,b_{10},(b_2 b_6 - b_4^2)/2]$, and in the third
case they belong to
$4 \Z[b_2,b_4,b_6,b_8,b_{10},(b_2 b_6 - b_4^2)/2, (b_2 b_6^2 - b_4^2
b_6 + 2 b_2 b_4 b_8)/4]$.  This completes the proof
of~\eqref{morecongr}.

We already have $b_2 \equiv a_1^2 \pmod{2}$,
$b_4 \equiv a_1 a_3 \pmod{2}$ and $b_6 \equiv a_3^2 \pmod{2}$. From
the third congruence in~\eqref{morecongr} we get that
$b_8 \equiv a_3 a_5 \pmod{2}$ and $b_{10} \equiv a_5^2 \pmod{2}$ for
some $a_5 \in \F_2[\wedge^3 V]$.  We choose any lift of $a_5$ to
$\Z[\wedge^3 V]$ such that it evaluates on a Weierstrass model to the
coefficient of the same name.  (In fact, $a_5$, $b_8$ and $b_{10}$ are
{\em not} invariants mod~$2$.)

We use~\eqref{def:b} to solve for $a_2, a_4, a_6, a_8, a_{10}$. For
these to have integer coefficients we need that
$b_2 \equiv a_1^2 \pmod{4}$, $b_6 \equiv a_3^2 + 2 a_1 a_5 \pmod{4}$
and $b_{10} \equiv a_5^2 \pmod{4}$.  The first holds by our choice of
$b_2$.  Substituting $b_6 = a_3^2 + 2 \beta$ into the first congruence
in~\eqref{morecongr} gives
$(\beta - a_1 a_5)(\beta - a_1 a_5 - a_3^2) \equiv 0 \pmod{2}$.
Therefore $b_6 \equiv \pm a_3^2 + 2 a_1 a_5 \pmod{4}$. The second
congruence in~\eqref{morecongr} shows that the sign is $+$. The third
congruence shows that $b_{10} \equiv a_5^2 \pmod{4}$.
\end{proof}

\section{Covariants, contravariants and evaluation algorithms}
\label{sec:eval}

Alongside the invariants, we also consider the $\SL(V)$-equivariant
maps $\wedge^3 V \to \wedge^3 V$ and $\wedge^3 V \to \wedge^3 V^*$.
We write $\wedge^3 9$ as a shorthand for $\wedge^3 K^9$.

\begin{Definition}
 Let $F : \wedge^3 9  \to \wedge^3 9$ be a polynomial map
   given by an 84-tuple of homogeneous polynomials of degree
   $d$ in 84 variables. We say that
 \begin{enumerate}
 \item $F$ is a {\em covariant} of 
   degree $d$ and weight $k$ if $F \circ g = (\det g)^k g \circ F$
   for all $g \in \GL_9$, and 
 \item $F$ is a {\em contravariant} of 
   degree $d$ and weight $k$ if $F \circ g = (\det g)^k g^{-T} \circ F$
   for all $g \in \GL_9$.
  \end{enumerate}
\end{Definition}

Taking $g$ to be a scalar matrix we see that a covariant has degree
$d = 3k + 1$ and a contravariant has degree $d = 3k-1$.

\begin{theorem}
\label{thm:covar}
If ${\rm char}\, K \not=2,3,5$ then the covariants and covariants each
form a free module of rank $4$ over the ring of invariants. Moreover
\begin{enumerate}
\item The covariants are generated in degrees $1, 7, 13, 19$.
\item The contravariants are generated in degrees $11, 17, 23, 29$.
\end{enumerate}
\end{theorem}

In characteristic $0$, it is already known by Vinberg theory that
these modules are freely generated.  We do not know a reference giving
a full proof, but the first part of the argument is sketched by Popov
in the proof of \cite[Theorem~2]{Popov}.

In contrast, our proof is valid over any field of characteristic not
$2$, $3$ or $5$. It comes in two parts. The first part (in this
section) explicitly constructs covariants
$\Gamma_1, \Gamma_7, \Gamma_{13}, \Gamma_{19}$ and contravariants
$\Gamma^*_{11}, \Gamma^*_{17}, \Gamma^*_{23}, \Gamma^*_{29}$ of the
stated degrees.  The second part (in Section~\ref{sec:hesse}) shows
that these freely generate the modules of covariants and
contravariants.

The invariants, covariants and contravariants are too large to be
written down as explicit polynomials. Instead we give an algorithm for
evaluating them. See the accompanying Magma file \cite{electronic} for
details of how to implement this efficiently.  The basic idea is to
construct a series of intermediate covariants, where here we use the
term {\em covariant} in the generalised sense of any
$\SL(V)$-equivariant polynomial map $\wedge^3 V \to W$, where $W$ is a
representation of $\SL(V)$.

First we clarify some conventions and define some notation.  We view
the alternating powers $\wedge^k V$ and symmetric powers $S^k V$ as
quotients (not subspaces) of the tensor power $\otimes^k V$.  As usual
we fix a basis $v_1, \ldots, v_9$ for $V$. The images of
$v_{i_1} \otimes \ldots \otimes v_{i_k}$ in $\wedge^k V$ and $S^k V$
are denoted $v_{i_1} \wedge \ldots \wedge v_{i_k}$ and
$v_{i_1} \ldots v_{i_k}$ respectively. We write $v^{1}, \ldots, v^{9}$
for the dual basis for $V^*$. Let $\eps_{i_1, \ldots, i_9}$ be the
sign of the permutation $s \mapsto i_s$, if the indices are distinct,
and zero otherwise.

We write our trivector $\phi \in \wedge^3 V$ as
\[ \phi = \frac{1}{6} \sum a^{ijk} (v_i \wedge v_j \wedge v_k), \]
where $a^{ijk} = a^{jki} = -a^{jik}$, and the summation is from $1$ to
$9$ over all indices that appear twice (once as a subscript and once
as a superscript).  The denominator may of course be avoided by only
summing over $i < j < k$.

A calculation of highest weight vectors (carried out for example in
Magma) shows that (up to scalars) there is a unique degree 3 covariant
\[ D : \wedge^3 V \to \wedge^2 V^* \otimes S^2 V. \] It is given by
the following explicit formula \cite[Equation (10)]{Ka}, where
following the notation there, the triple $i_1 i_2 i_3$ is denoted by
$\{i\}$ and the pair $j_1j_2$ by $(j)$:
\[ D(\phi) = \frac{1}{96} \sum \eps_{(i)(j)(k)\{l\}} a^{r(i)} a^{s(j)}
  a^{\{l\}}(v^{k_1} \wedge v^{k_2} \otimes v_r v_s). \] Notice that
each index appears once as a subscript and once as a superscript. It
follows, by a standard tensor algebra argument, that this expression
defines a covariant. This is because when we make a change of
coordinates, say by $g \in \GL(V)$, the appropriate factors of $g$ and
its inverse transpose cancel.  Checking a single numerical example
confirms that we have not written down the zero map. The denominator may be
avoided by only summing over $i_1 < i_2$, $j_1 < j_2$, $k_1 < k_2$,
$l_1 < l_2 < l_3$ and $(i) < (j)$ (say with respect to lexicographic
order).

We define two new covariants $\Omega$ and $\Xi$ of degrees $6$ and
$9$. If we write
\[ D(\phi) = \frac{1}{4} \sum d^{rs}_{ij} (v^i \wedge v^j \otimes v_r
  v_s), \] where $d^{rs}_{ij} = d^{sr}_{ij} = -d^{rs}_{ji}$, then
these are given by
\begin{align*}
  \Omega & : \wedge^3 V \to \wedge^2 V^* \otimes \wedge^2 V; &
  \phi & \mapsto \frac{1}{4}  \sum d^{kr}_{is} d^{ls}_{jr} 
  ( v^i \wedge v^j \otimes v_k \wedge v_l), \\
  \Xi &: \wedge^3 V \to S^2 V^* \otimes \wedge^2 V; &
  \phi & \mapsto \frac{1}{24} \sum d_{qr}^{kp} d_{is}^{lq} d_{jp}^{rs}
  ( v^i v^j \otimes v_k \wedge v_l).
\end{align*}

Recall that our aim is to compute the invariants
$c_4, c_6, c_8, c_{10}$ (indexed by their weights -- the degree is 3
times the weight), and the covariants and contravariants
$\Gamma_1, \Gamma_7, \Gamma_{13}, \Gamma_{19}$ and
$\Gamma^*_{11}, \Gamma^*_{17}, \Gamma^*_{23}, \Gamma^*_{29}$ (indexed
by their degrees).

The first three invariants $c_4, c_6, c_8$ may be computed from the
traces of the powers of $\Omega = \Omega(\phi) \in \End(\wedge^2 V)$:
\begin{equation}
\label{traces}
\begin{aligned}
{\rm Trace}(\Omega^2) &= 2^2 \cdot 3^3 \cdot c_4, \\
{\rm Trace}(\Omega^3) &= 2^3 \cdot 3^3 \cdot c_6, \\
{\rm Trace}(\Omega^4) &= 2^2 \cdot 3^2 \cdot (2 \cdot 3^2 \cdot c_4^2 + c_8).
\end{aligned}
\end{equation}

Let $\Gamma : \wedge^3 V \to \wedge^3 V$ be a covariant. By viewing
$\Gamma(\phi)$ as an element of $V \otimes \wedge^2 V$ and letting
$\Omega(\phi) \in \End(\wedge^2 V)$ act on the second factor, we get a
new covariant, which we denote $\Omega \boldsymbol{\cdot} \Gamma$. (We are
fortunate that the new covariant takes values in the image of the map
$\wedge^3 V \to V \otimes \wedge^2 V$.  The reasons for this good
fortune are explained in Remark~\ref{good-fortune}.)  Let
$\Gamma_1 : \wedge^3 V \to \wedge^3 V$ be the identity map.  Then the
other covariants may be computed from
\begin{equation}
\label{omega-cov}
  \begin{pmatrix} 
\Omega \boldsymbol{\cdot} \Gamma_1  \\ 
\Omega \boldsymbol{\cdot} \Gamma_7 \\
\Omega \boldsymbol{\cdot} \Gamma_{13} \\
\Omega \boldsymbol{\cdot} \Gamma_{19} 
\end{pmatrix} = \begin{pmatrix}
0 & 1 & 0 & 0 \\
6 c_4 & 0 & 1 & 0 \\
8 c_6 & 0 & 0 & 1 \\
c_8 & 0 & 0 & 0 \end{pmatrix}
\begin{pmatrix} \Gamma_1 \\ \Gamma_7 \\ \Gamma_{13} \\ \Gamma_{19}
\end{pmatrix}.
\end{equation}

There is a degree $2$ covariant
$P : \wedge^3 V \to S^2 V \otimes \wedge^4 V$ which is given by
computing the $4 \times 4$ Pfaffians of the alternating matrix of
linear forms in Definition~\ref{def:Xphi}.  (In fact this is a useful
intermediate step in computing $D$.)  By contracting $S^2 V$ and
$S^2 V^*$, and making use of the natural map
$\wedge^4 V \times \wedge^2 V \to \wedge^6 V \isom \wedge^3 V^*$, we
may combine $P$ and $\Xi$ to give a contravariant
$\Gamma_{11} : \wedge^3 V \to \wedge^3 V^*$ of degree $11$.  Now
viewing $\Omega(\phi)$ as an element of $\End(\wedge^2 V^*)$, the
other contravariants may be computed from
\begin{equation}  
\label{omega-contra}
\begin{pmatrix} 
\Omega \boldsymbol{\cdot} \Gamma^*_{11} \\ 
\Omega \boldsymbol{\cdot} \Gamma^*_{17} \\
\Omega \boldsymbol{\cdot} \Gamma^*_{23} \\
\Omega \boldsymbol{\cdot} \Gamma^*_{29} 
\end{pmatrix} = \begin{pmatrix}
0 & 1 & 0 & 0 \\
6 c_4 & 0 & 1 & 0 \\
8 c_6 & 0 & 0 & 1 \\
c_8 & 0 & 0 & 0 \end{pmatrix}
\begin{pmatrix} \Gamma^*_{11} \\ \Gamma^*_{17} \\ \Gamma^*_{23} \\ \Gamma^*_{29}
\end{pmatrix}.
\end{equation}

Finally, contracting the covariants $\Gamma_1$, $\Gamma_7$,
$\Gamma_{13}$, $\Gamma_{19}$ with the contravariants $\Gamma^*_{11}$,
$\Gamma^*_{17}$, $\Gamma^*_{23}$, $\Gamma^*_{29}$ gives a $4 \times 4$
matrix of invariants. This is $3$ times the matrix displayed in
\eqref{def:Delta}.  In particular we may compute the final invariant
as
\[ c_{10} = \frac{1}{3} \langle \Gamma_{19}, \Gamma_{11}^* \rangle. \]
The discriminant $\Delta$ may be computed from $c_4,c_6,c_8,c_{10}$
using~\eqref{def:Delta}.

\begin{remark}
\label{rem:mychoices}
There is some choice in picking generators for the ring of invariants,
and for the modules of covariants and contravariants. We chose the
invariants so that Theorem~\ref{thm1}(iii) is true (which happily also
makes Theorem~\ref{thm1}(iv) true). The most reliable way to specify
the exact choices we made of generators for the modules of covariants
and contravariants, is to say that $\Gamma_1, \ldots, \Gamma_{19}$ and
$\Gamma_{11}^*, \ldots, \Gamma_{29}^*$ specialise on a Hesse model as
described in Section~\ref{sec:hesse}. This saves us having to pin down
all signs and factors of $2$ or $3$ in the text above.

Our choices were made so that the matrix~\eqref{def:Delta} (giving the
dot products of the covariants with the contravariants) is symmetric,
and that the matrices in~\eqref{omega-cov} and~\eqref{omega-contra}
are the same.  By the classical evectant construction, if we view an
invariant of degree $d$ as a polynomial in 84 variables, then its
vector of partial derivatives defines a contravariant of degree
$d-1$. We have arranged that, up to scalar multiples,
$\Gamma^*_{11}, \Gamma^*_{17}, \Gamma^*_{23}, \Gamma^*_{29}$ are the
evectants of $c_4,c_6,c_8, c_{10}$.
\end{remark}

\begin{remark}
  It is not possible to compute $c_{10}$ by extending~\eqref{traces}
  to higher powers of $\Omega$. This is because $\Omega$ satisfies
\begin{equation}
\label{min_poly_omega}
\Omega^4 - 6 c_4 \Omega^2 - 8 c_6 \Omega - c_8 {\rm id} = 0. 
\end{equation}
If $f(x)$ is the right hand side of~\eqref{shorter-weqn} then the
polynomial here is $f'(-5x)/5^5$.  It is also the characteristic
polynomial of the $4 \times 4$ matrices in~\eqref{omega-cov}
and~\eqref{omega-contra}.
\end{remark}

\begin{remark}
\label{rem:K}
Katanova~\cite{Ka} gave a different method for computing the
invariants, using the degree $3$ covariant
\begin{align*}
 C : \wedge^3 V &\to \wedge^3 V^* \otimes \wedge^3 V = \End(\wedge^3 V) \\
 \phi & \mapsto \frac{1}{144} \sum \eps_{r(j)\{k\}\{l\}} a^{r(i)} a^{s(j)} a^{\{k\}}
(v^{l_1} \wedge v^{l_2} \wedge v^{l_3} \otimes v_s \wedge v_{i_1} \wedge v_{i_2}).
\end{align*}
The invariants may be computed from the traces of powers of $C$:
\begin{align*}
{\rm Trace}(C^4) &= 2^3 \cdot 3^3 \cdot 7 \cdot c_4, \\
{\rm Trace}(C^6) &= -2^4 \cdot 3^3 \cdot 7 \cdot 13 \cdot c_6, \\
{\rm Trace}(C^8) &= 3^2 \cdot 7 \cdot 19 \cdot
         (3^4 \cdot 193 \cdot c_4^2 + 11 \cdot 199 \cdot c_8)/5^2, \\
{\rm Trace}(C^{10}) &= -3^3 \cdot 7 \cdot 13 \cdot
         (3^2 \cdot 2521 \cdot c_4c_6 + 11 \cdot 61 \cdot c_{10})/2.
\end{align*}
The advantages of our method are that (i) it also computes the
covariants and contravariants, (ii) the intermediate steps involve
representations of smaller dimension (which makes the evaluation
algorithm faster), and (iii) it works better in small characteristics.
\end{remark}
            
\section{Minimal models and local solubility} \label{sec:min_models}

In this section we work over a local field. We prove the results on
minimisation of trivectors, as promised in the introduction and in the
introduction to Part~\ref{part2}.  We also discuss the problem of
checking whether the surface defined by a trivector is locally
soluble.

Let $C$ be a smooth curve of genus $2$ with equation
\begin{equation}
\label{weqn-in-sec-min}
y^2 + h(x)y = f(x),
\end{equation} where
$h(x) = a_1 x^2 + a_3 x + a_5$ and 
$f(x) = x^5 + a_2 x^4 + a_4 x^3 + a_6 x^2 + a_8 x + a_{10}$.
This is an odd genus $2$ curve, with a marked Weierstrass point at
infinity, which we denote $\infty$.  

\begin{lemma}
\label{prop:checkinvs}
Let $C$ be an odd genus $2$ curve defined by a Weierstrass
equation~\eqref{weqn-in-sec-min}. Let $c_4,c_6,c_8,c_{10}$ be the
associated quantities defined by~\eqref{def:b} and~\eqref{def:c}.
Then the trivectors in Theorem~\ref{thm:listnormalforms} have
invariants $c_4,c_6,c_8,c_{10}$.
\end{lemma}
\begin{proof}
  For the first of the three normal forms this is true by definition,
  as specified in Theorem~\ref{thm1}(iii).  For the other two normal
  forms we checked this claim using the evaluation algorithms in
  Section~\ref{sec:eval}.
\end{proof} 

The following lemma holds over an arbitrary field $K$.  We recall from
the introduction that trivectors are $K$-equivalent if they are in the
same orbit for the natural action of $K^\times \times \GL_9(K)$.

\begin{lemma}
\label{lem:getequiv}
Let $(C,\infty)$ be an odd genus $2$ curve and let $J = \Jac C$. Let
$\phi_1, \phi_2 \in \wedge^3 V$ be the trivectors in normal form
corresponding to $P_1,P_2 \in J(K)$. If $P_1 - P_2 \in 3 J(K)$ then
$\phi_1$ and $\phi_2$ are $K$-equivalent.
\end{lemma}
\begin{proof}
  Theorem~\ref{thm:listnormalforms} tells us that $\phi_1$ and
  $\phi_2$ define surfaces that are the images of $J \to \PP^8$ via
  $|2\Theta + \Theta_{-P_1}|$ and $|2\Theta + \Theta_{-P_2}|$. We are
  given that $P_1 = P_2 + 3 S$ for some $S \in J(K)$. It follows that
  $2\Theta + \Theta_{-P_1} \sim \tau_S^*(2\Theta + \Theta_{-P_2})$
  where $\tau_S : J \to J$ is translation by $S$.  This means that,
  after changing one of our trivectors by a $K$-equivalence, the two
  embeddings $J \to \PP^8$ differ only by precomposing with
  $\tau_S$. Since $\tau_S(P) - \tau_S(Q) = P - Q$ it follows by
  uniqueness in Theorem~\ref{thm:get_trivec} that $\phi_1$ is a scalar
  multiple of $\phi_2$.  The original trivectors are therefore
  $K$-equivalent.
\end{proof}

Let $C$ be an odd genus $2$ curve defined by a Weierstrass
equation~\eqref{weqn-in-sec-min}.  We represent points on $\Jac C$
using Mumford coordinates, that is, as pairs of polynomials
$(U(x),V(x))$ where $d = \deg U = 0,1$ or $2$, $\deg V < \deg U$ and
$U$ is a monic polynomial dividing $f - h V - V^2$.  The point on
$\Jac C$ represented by $(U,V)$ is the class of the degree $0$ divisor
$\{U=0,y=V\} - d.\infty$ on $C$.

Let $\OO$ be a discrete valuation ring with field of fractions $K$,
normalised discrete valuation $v : K^\times \to \Z$, uniformiser
$\pi$, and residue field $k = \OO/\pi \OO$.

\begin{lemma}
\label{lem:intpts}
Let $C$ be an odd genus $2$ curve defined by a Weierstrass
equation~\eqref{weqn-in-sec-min} with coefficients
$a_1, \ldots, a_{10} \in \OO$. Let $J = \Jac C$ and
\[ J_1(K) = \{ P \in J(K) \, | \, P \equiv 0 \!\! \pmod{\pi} \}. \]
\begin{enumerate}
\item If $\Char k \, \ndv \, n$ then $J_1(K) \subset n J(K)$.
\item Every element in $J(K)/J_1(K)$ may be represented by an {\em
    integral point}, by which we mean, a point $P = (U,V)$ where
  $U,V \in \OO[x]$.
\end{enumerate}
\end{lemma}
\begin{proof}
  (i) There is a formal group $\mathcal F$ defined over $\OO$ such
  that $\mathcal F(\pi \OO) = J_1(K)$. If $\Char k \, \ndv \, n$ then
  $n \in \OO^\times$ and so, by \cite[Lemma C.2.3]{HS}, the
  multiplication-by-$n$ morphism $[n] : \mathcal F \to \mathcal F$ is
  an isomorphism. It follows that multiplication-by-$n$ on $J_1(K)$ is
  also an isomorphism. \\
  (ii) The proof is based on that of~\cite[Proposition 19]{BG}.  Let
  $P \in J(K)$. We split into the cases $P = 0$, $[P_1 - \infty]$,
  $[P_1 + P_2 - 2\infty]$. 
  In the first case we take $(U,V) = (1,0)$.
  In the second case we have $P = [P_1 - \infty]$ for some
  $P_1 \in C(K)$. If $P_1$ reduces to $\infty$ then $P \in J_1(K)$ and
  we are done by the first case.  Otherwise $P_1 = (\xi, \eta)$ for
  some $\xi,\eta \in \OO$ and we take $(U,V) = (x - \xi,\eta)$.

  In the third case we have $P = [P_1 + P_2 - 2\infty]$ where
  $P_1, P_2 \in C$ are either both defined over $K$, or are Galois
  conjugate points
  defined over a quadratic extension of $K$.  If both
  points reduce to $\infty$ then $P \in J_1(K)$ and we are done by the
  first case. If $P_1$ reduces to $\infty$ and $P_2$ does not, then
  $P \equiv [P_2 - \infty] \mod J_1(K)$ and we are done by the second
  case.  It remains to consider the case where $P_i = (\xi_i,\eta_i)$
  for $i=1,2$ and $\xi_1, \xi_2, \eta_1, \eta_2$ are integral over
  $\OO$.  Then
  \[ (U,V) = ( (x - \xi_1)(x - \xi_2), \la (x - \xi_1) + \eta_1 ) \]
  where $\la$ is the slope of the chord or tangent through $P_1$ and
  $P_2$. If $\la \in \OO$ then $P$ is integral. So it only remains to
  show that if $\la \not\in \OO$ then $P \in J_1(K)$.

  We write our equation for $C$ as $y^2 + h(x)y = f(x)$ and consider
  the polynomial $F(x) = f(x) - h(x) V(x) - V(x)^2$.  By construction
  $\xi_1, \xi_2$ are roots of $F$. We write $\xi_3, \xi_4, \xi_5$ for
  the remaining roots (in some splitting field). If
  $\lambda \not\in \OO$ then the coefficient of $x^2$ in $F(x)$ has
  negative valuation.  A consideration of the Newton polygon shows
  that $\xi_3, \xi_4, \xi_5$ have negative valuation. Let
  $P_i = (\xi_i,V(\xi_i))$ for $i=1, \ldots, 5$. Then
  ${\rm{div}}(y - V(x)) = P_1 + \ldots + P_5 - 5\infty$ and
  \[P = [P_1 + P_2 - 2 \infty] = -[P_3 + P_4 + P_5 - 3 \infty]
    \in J_1(K). \qedhere \]
\end{proof}

In the following theorem we require that the characteristic of the
residue field $k$ is not $3$ (and hence the characteristic of the
local field $K$ is not $3$). We impose no other restrictions on the
characteristics of $K$ or $k$.

\begin{theorem}
\label{thm:min}
Assume $\Char k \not= 3$.  Let $(C,\infty)$ be an odd genus $2$ curve
defined by a Weierstrass equation~\eqref{weqn-in-sec-min} with
coefficients $a_1, \ldots, a_{10} \in \OO$. Let $c_4,c_6,c_8,c_{10}$
be the associated quantities defined by~\eqref{def:b}
and~\eqref{def:c}. Let $\phi$ be a non-singular trivector with
coefficients in $K$, defining a surface $X \subset \PP^8$, and with
associated odd genus $2$ curve (as defined in Theorem~\ref{thm:get-C})
isomorphic to $(C,\infty)$. If $X(K) \not= \emptyset$ then $\phi$ is
$K$-equivalent to a trivector with coefficients in $\OO$ and
invariants $c_4,c_6,c_8,c_{10}$.
\end{theorem}
\begin{proof}
  Since $X(K) \not= \emptyset$ we may assume by
  Theorem~\ref{thm:trivec_alg} that our trivector is in one of the
  three normal forms.  Then Theorem~\ref{thm:listnormalforms} shows
  that $X$ is the image of $J \to \PP^8$ via $|2\Theta + \Theta_{-P}|$
  for some $P \in J(K)$.  By Lemma~\ref{lem:intpts} we may change our
  representative for $P$ in $J(K)/3 J(K)$ so that it is integral, say
  $P = (U,V)$ where $U,V \in \OO[x]$.  We substitute
  $y \leftarrow y + V(x)$ in our Weierstrass equation for $C$, so that
  it takes the form $y^2 + h(x) y = f_1(x)f_2(x)$, where
  $f_1,f_2,h \in \OO[x]$ and $f_1 = U$.  The corresponding trivector
  in normal form (as specified in Theorem~\ref{thm:listnormalforms})
  has coefficients in $\OO$, and by Lemma~\ref{prop:checkinvs} it has
  the desired invariants.  By Lemma~\ref{lem:getequiv} this trivector
  is $K$-equivalent to the one with which we started.
\end{proof}

We explain how Theorem~\ref{thm:min} is in a certain sense ``best
possible''. First we need some definitions.

\begin{Definition}
  (i) Let $(C,\infty)$ be an odd genus 2 curve defined over $K$.  The
  minimal discriminant $\Delta_{C,\infty}$ is the discriminant of a
  Weierstrass equation for $(C, \infty)$ of the
  form~\eqref{weqn-in-sec-min} with coefficients
  $a_1, \ldots, a_{10} \in \OO$ and valuation of the
  discriminant as small as possible. \\
  (ii) Let $\phi$ be a non-singular trivector defined over $K$.
  Assume $\Char K \not= 2,3,5$ so that Theorem~\ref{thm:invtog2} gives
  a formula for the associated odd genus $2$ curve $(C,\infty)$.  Then
  $v(\Delta(\phi)) = v(\Delta_{C,\infty}) + 40 \ell (\phi)$, where
  $\Delta_{C,\infty}$ is the minimal discriminant of $(C,\infty)$, and
  $\ell(\phi)$ is an integer we call the level.  The level is an
  integer, since a transformation of the form~\eqref{change} scales
  the discriminant by $u^{40}$.
\end{Definition}

\begin{remark}
\label{rem:level}
(i) If we apply a transformation
$(\lambda,T) \in K^\times \times \GL_9(K)$ to $\phi$ then its level
increases by $v(\lambda^3 \det T)$. \\
(ii) If $\phi$ is integral (i.e., it has coefficients in $\OO$) then
there is an integral Weierstrass equation for $(C,\infty)$ with the
same discriminant as $\phi$, and hence $\ell(\phi) \geqslant 0$.  This
follows from Theorem~\ref{thm:invtog2}
for $\Char k \not= 2,5$ and from Theorem~\ref{thm:arvt} in general. \\
(iii) The minimal discriminant of $(C,\infty)$ need not be the same as
the minimal discriminant of $C$.  Indeed if $K = \Q_p$ with
$p \geqslant 7$ and $C:y^2 = x^5 + p^4$ then the former has valuation
$16$ and the latter has valuation $6$.
\end{remark}

Theorem~\ref{thm:min} has the following alternative formulation, where
the {\em minimal level} of $\phi$ means the least level of an integral
trivector $K$-equivalent to $\phi$.
\begin{theorem} 
\label{thm:min-v2}
Assume $\Char K \not=2,3,5$ and $\Char k \not= 3$.  Let
$\phi \in \wedge^3 V$ be a non-singular trivector defined over $K$,
defining a surface $X \subset \PP^8$.  If $X(K) \not= \emptyset$ then
$\phi$ has minimal level~$0$.
\end{theorem}

Taking $K$ a local field, we are interested in algorithms for
minimising. Such an algorithm should take as input a trivector defined
over $K$, defining a smooth surface $X \subset \PP^8$ with
$X(K) \not= \emptyset$, and return a transformation in
$K^\times \times \GL_9(K)$ that takes the trivector to an integral
trivector of level $0$.

At least theoretically, such an algorithm could use general methods
(see e.g. \cite{Bruin-locsol}) to find a local point, and then follow
the proof of Theorem~\ref{thm:min}. However this is not very
practical, since it would involve repeatedly dividing into as many
cases as there are $k$-points on the reduction. As in the case of
plane cubics (see \cite{CFS}), it would be better to find a
minimisation algorithm that does not depend on prior knowledge of a
local point. Such an algorithm could then be used as a first step
towards testing local solubility.

For the present, we have implemented some ad hoc methods for
minimising that are not guaranteed to work in all cases, but were
sufficient to process the examples in Section~\ref{sec:vis} (and many
other similar examples).  After minimising, we were then able to
verify local solubility by exhibiting a smooth $k$-point on the
reduction and invoking Hensel's lemma to lift this to a $K$-point.
This is not guaranteed to work in general, since even for an integral
trivector of level $0$ defining a locally soluble surface, it can
happen that the reduction has no smooth $k$-points.

We leave the problems of finding efficient algorithms for minimising
(analogous to \cite[Section 4]{CFS}) and for testing local solubility
(analogous to \cite[Section 2]{FisherSills}) to future work.
  
For global applications it is important that we only need to test
local solubility at finitely many primes. Since we proved
Theorem~\ref{thm1}(ii) in all characteristics, we obtain the following
result, showing that we only need to test local solubility at the
primes dividing the discriminant.

\begin{theorem}
\label{thm:just_disc}
Suppose that $K$ is $v$-adically complete and has finite residue 
field. Let $\phi$ be a trivector with coefficients in $\OO$ and with
discriminant $\Delta$. Let $X \subset \PP^8$ be the surface defined 
by~$\phi$. If $v(\Delta) = 0$ then $X(K) \not= \emptyset$.
\end{theorem}
\begin{proof}
  Since $v(\Delta) = 0$ it follows by Theorem~\ref{thm1}(ii) that the
  reduction of $\phi$ mod~$\pi$ defines a smooth surface over the residue
  field $k$. By
  Theorem~\ref{thm:trivec_to_jac} this surface is a torsor under an
  abelian surface.  By Lang's theorem \cite[Theorem~2]{Lang} it has a
  $k$-point.  This lifts by Hensel's lemma to a $K$-point on~$X$.
\end{proof}

We give an example to show that the hypothesis $X(K) \not= \emptyset$
in Theorem~\ref{thm:min-v2} cannot be removed.  Our example uses
$3 \times 3 \times 3$ cubes in
$\Z_p^3 \otimes \Z_p^3 \otimes \Z_p^3 $. Such a cube may be
represented by a triple $M_1,M_2,M_3$ of $3 \times 3$ matrices, with
associated ternary cubic $\det(M_1 x + M_2 y + M_3 z)$. Slicing the
cube in three different ways gives three different ternary cubics. As
noted for example in \cite[Section 3]{BH}, these three ternary cubics
all have the same invariants.

\begin{example}   
  We take $K = \Q_p$ and consider a trivector
  \begin{equation}
  \label{eqn:phi_from_cube}
    \phi = \la_1[123] + \la_2[456] + \la_3[789] + \sum_{i,j,k=1}^3
    M_{ijk} [i,j+3,k+6], 
  \end{equation}  
  where $\la_1, \la_2, \la_3 \in \Z_p$ and $M = (M_{ijk}) $ is 
  a $3 \times 3 \times 3$ cube with coefficients in $\Z_p$.  
  We suppose (by for example choosing $M$ as in Remark~\ref{rem:pick-cube}
  below) that 
\begin{enumerate}
\item The ternary cubics associated to $M$ are non-singular mod $p$.
\item The trivector $\phi$ is non-singular mod $p$,
  i.e. $v_p(\Delta(\phi)) = 0$.
\end{enumerate}
We consider the new trivector
\[ \psi = \la_1[123] + p \la_2 [456] + p^2 \la_3 [789] + p
  \sum_{i,j,k=1}^3 M_{ijk} [i,j+3,k+6], \] that is obtained from
$\phi$ by applying the transformation
\[ (\la,T) = (1,{\rm Diag}( I_3, p^{1/3} I_3 , p^{2/3} I_3)).\] Since
$c_k(\psi)=p^{3k}c_k(\phi)$ for $k=4,6,8,10$, the odd genus $2$ curves
(computed using Theorem~\ref{thm:invtog2}) associated to $\phi$ and
$\psi$ are isomorphic over $K$.  By (ii) this curve has good
reduction.  So if $\psi$ had minimal level $0$ then by
Theorem~\ref{thm:just_disc} it would define a surface $X$ with
$X(\Q_p) \not=\emptyset$.  We show that this is not the case.

We suppose for a contradiction that $(v_1: \dots : v_9) \in X(\Q_p)$
with $v_1, \ldots, v_9 \in \Z_p$, not all in $p\Z_p$. Let $F$ be the
Coble cubic associated to $\psi$. A calculation shows that $F$ is
divisible by $p^3$, and the reduction of $(1/p^3)F$ mod $p$ is the
reduction mod~$p$ of the ternary cubic in $v_1,v_2,v_3$ associated to
$M$.  By (i) this is non-singular. Since the partial derivatives of
$F$ vanish on $X$, we have
$v_1 \equiv v_2 \equiv v_3 \equiv 0 \pmod{p}$. We apply the
transformation $(\lambda,T) = (1/p,{\rm Diag}(pI_3,I_3,I_3))$ to
$\psi$ and repeat the argument to show that
$v_4 \equiv v_5 \equiv v_6 \equiv 0 \pmod{p}$ and then
$v_7 \equiv v_8 \equiv v_9 \equiv 0 \pmod{p}$. This is the required
contradiction.  The same argument shows that $X$ has no points defined
over any unramified extension of $\Q_p$.

Applying the transformation
$(\lambda,T) = (1/p, {\rm Diag}(p,1, \ldots, 1))$ to $\psi$ reduces
the level by $2$. So the above argument in fact shows that $\psi$ has
minimal level $1$.
\end{example}

\begin{remark}
\label{rem:pick-cube}
Let $\phi$ be given by~\eqref{eqn:phi_from_cube} with
$\la_1 = \la_2 = \la_3 = 1$ and
\[ M = \left( \begin{array}{ccc|ccc|ccc}
      0 & 0 & 1 & 0 & 0 & 0 & -1 & 0 & 0 \\
   -a_3 & 0 & 0 & -1 & 0 & 0 & 0 & -1 & 0 \\
   -a_4 & 0 & -a_2 & 0 & -1 & 0 & 0 & 0 & -1
\end{array} \right). \]
If we take $(a_2,a_3,a_4)=(0,1,0)$ then $\Delta(\phi) = 3^{18}$ and
conditions (i) and (ii) above are satisfied for all primes
$p \not =3$.  If we take $(a_2,a_3,a_4)=(1,1,1)$ then
$\Delta(\phi) = 19^7$ and conditions (i) and (ii) above are satisfied
for all primes $p \not =19$.

In fact it may be shown that (ii) implies (i), but since we only need
this for these numerical examples we omit the proof.
\end{remark}


\part{Congruences and Visibility}
\label{part3}

In Section~\ref{sec:eval} we gave algorithms for computing the
covariants and contravariants of trivector. In this part we explain
the arithmetic applications of these algorithms, first to computing
$3$-congruences between odd genus $2$ Jacobians, and then to computing
explicit visible $3$-torsion in the Tate-Shafarevich group of an odd
genus $2$ Jacobian. The elements of the Tate-Shafarevich group we
construct are explicit in the sense that we give equations for the
corresponding torsors. We work over a field $K$ with
$\Char K \not = 2,3,5$, except that in Section~\ref{sec:thetagps} we
instead assume that the characteristic does not divide $n$.

Let $\phi \in \wedge^3 V$ be a non-singular trivector defining a
$3$-covering $X$ of a genus~$2$ Jacobian $J$.  The subgroup of
$\SL(V)$ fixing $\phi$ is called the {\em Heisenberg group}. We saw in
Section~\ref{sec:cohom} that this describes the action of $J[3]$ on
$X$. In Section~\ref{sec:hesse} we show that we may change coordinates
(over $\Kbar$) so that these matrices take a particularly simple form.
The trivector $\phi$ then also takes a simple form.  The resulting
family of trivectors generalises (from genus $1$ to genus $2$) the
classical Hesse family of plane cubics:
\[ \{ a(x^3 + y^3 + z^3) + b x y z = 0 \} \subset \PP^2. \]
We therefore call these trivectors {\em Hesse models} or
trivectors in {\em Hesse form}.

Many proofs in the invariant theory of trivectors are reduced to a
tractable calculation by restricting to either the Weierstrass family
(introduced at the start of Part~\ref{part2}) or the Hesse family
(introduced here).  The latter is better suited to studying the
covariants and contravariants. In particular, a calculation with Hesse
models enables us to complete the proof of Theorem~\ref{thm:covar}
(classifying the covariants and contravariants) in a simple and
elegant way.

We already gave two geometric interpretations of the Galois cohomology
group $H^1(K,J[3])$ at the start of Section~\ref{sec:cohom}.  These
were in terms of torsor divisor class pairs and $3$-coverings. In
Section~\ref{sec:thetagps} we give a third interpretation: in terms of
theta groups. This generalises the corresponding construction for
elliptic curves, as given in \cite{CFOSS}. Since the extra generality
costs us nothing, we develop the theory for $n$-coverings of the
Jacobian of an odd hyperelliptic curve of genus $g$, rather than just
for the case $(g,n)=(2,3)$ we actually need.

In Sections~\ref{sec:3congr} we give the application to computing
$3$-congruences of odd genus~$2$ Jacobians, and explain how our work
relates to that of Calegari, Chidabaram and Roberts \cite{CCR}.  In
Section~\ref{sec:vis} we give the application to computing visible
$3$-torsion in the Tate-Shafarevich group. We illustrate our methods
in Sections~\ref{sec:3congr} and~\ref{sec:vis} with detailed worked
examples.

\section{The Heisenberg group and Hesse models}
\label{sec:hesse}

In this section we define the Heisenberg group of a non-singular
trivector, and explain how we may change coordinates so that it acts
via its standard representation (also called the Schr\"odinger
representation). We then explain how the covariants and contravariants
may be used to compute the Heisenberg-invariant subspace associated to
any non-singular trivector. (In the Vinberg approach using Lie
algebras this space may be described as a centraliser.)  We also
compute the invariants, covariants and contravariants of a trivector
in Hesse form, and relate these to formulae already appearing in the
literature.  We work throughout over a field $K$ with
$\Char K \not=2,3,5$, and write $\Kbar$ for its algebraic closure.

Let $\phi \in \wedge^3 V$ define a smooth surface $X$, which is a
torsor under $J = \Jac C$.  The action of $J[3]$ on $X$ is described
by a subgroup of $\PGL(V)$. We lift this to a subgroup of $\GL(V)$ by
defining the Heisenberg group $H_3$ to be the stabiliser of $\phi$ for
the action of $\SL(V)$ on $\wedge^3 V$.  By Lemma~\ref{lem:J3} this
group is the middle term in a short exact sequence
\[ 0 \to \mu_3 \to H_3 \to J[3] \to 0. \] The group $H_3$ is
non-abelian, with commutator pairing lifting the Weil pairing on
$J[3]$. Since this pairing is non-degenerate, $H_3$ has centre
$\mu_3$.

Over $\C$ we may change coordinates (see \cite[Example 6.7.4]{BL} with
$d_1=d_2=3$) so that the Heisenberg group acts on the coordinates
\begin{equation}
\label{pattern}
\begin{pmatrix} v_1 & v_2 & v_3 \\ v_4 & v_5 & v_6 \\
    v_7 & v_8 & v_9 
\end{pmatrix} 
\end{equation}
by multiplication on the left and on the right by the matrices
\[ \begin{pmatrix} 1 &  &  \\  & \zeta_3 &  \\
    &  & \zeta_3^2 \end{pmatrix} \quad \text{ and } \quad 
\begin{pmatrix}  & 1 &  \\  &  & 1 \\
    1 &  & \end{pmatrix}.
\]
We show that this is also true working over $\Kbar$ (instead of $\C$).
The proof uses the following lemma about a finite group and its
representations.

\begin{lemma}
\label{lem:H}
(a) Let $H$ be a central extension
$0 \to \mu_3 \to H \to (\Z/3\Z)^4 \to 0$ such that
\begin{enumerate}
\item The commutator pairing $(\Z/3\Z)^4 \times (\Z/3\Z)^4 \to \mu_3$
  is non-degenerate.
\item Every non-identity element of $H$ has order $3$.
\end{enumerate}
Then the group $H$ is uniquely determined up to isomorphism. \\
(b) The irreducible representations of $H$ are
\begin{itemize}
\item $81$ $1$-dimensional representations with trivial central
  character,
\item $1$ $9$-dimensional representation with central character
  $\zeta \mapsto \zeta$.
\item $1$ $9$-dimensional representation with central character
  $\zeta \mapsto \zeta^2$.
\end{itemize}
\end{lemma}
\begin{proof}
  (a) The pairing in (i) is alternating. We pick a symplectic basis
  for $(\Z/3\Z)^4$ and lift to $h_1,h_2,h_3,h_4 \in H$.  Then
  $H = \{\zeta_3^r h_1^{s_1} \ldots h_4^{s_4} : r,s_1, \ldots s_4
  \in\{ 0,1,2 \}\}$ and the group table is
  uniquely determined. \\
  (b) The $1$-dimensional representations are those of $(\Z/3\Z)^4$.
  The standard representation (defined just before the statement of
  the lemma) and its dual are irreducible representations of dimension
  $9$.  Since the sum of the squares of the dimensions of the
  irreducible representations equals the order of the group, our list
  of irreducible representations is complete.
\end{proof}

To apply the lemma, we note that the stabiliser in $\SL(V)$ of any
non-singular $\phi \in \wedge^3 V$ satisfies (i) by properties of the
Weil pairing and (ii) by Lemma~\ref{lem:J3}(i).  Since there is only
one $9$-dimensional representation with central character
$\zeta \mapsto \zeta$, we may change coordinates (over $\Kbar$) so
that the Heisenberg group is in the standard form described above.

The following lemmas will help us complete the proof of
Theorem~\ref{thm:covar}.

\begin{lemma}
\label{lem:dim4}
Let $\phi \in \wedge^3 V$ be non-singular and
$H = {\operatorname{Stab}}_{\SL(V)} \phi$.  Then
\[ \dim (\wedge^3 V)^H = \dim(\wedge^3 V^*)^{H}= 4. \]
\end{lemma}
\begin{proof}
  The character of $\wedge^3 V$ takes values $84$ and $3$ on central
  and non-central elements of $H$. It therefore decomposes as the sum
  of every $1$-dimensional representation, together with $3$ further
  copies of the trivial representation. The $H$-invariant subspace
  therefore has dimension $4$. As $\wedge^3 V^*$ has the same
  character as $\wedge^3 V$, the same argument shows that
  $\dim(\wedge^3 V^*)^{H}= 4.$
\end{proof}

\begin{remark}
\label{good-fortune}
By Lemma~\ref{lem:H} we have $\wedge^2 V \isom (V^*)^{\oplus 4}$ as
$H$-modules, and hence $\dim (V \otimes \wedge^2 V)^H = 4$.  The
natural inclusion $\wedge^3 V \to V \otimes \wedge^2 V$ therefore
becomes an isomorphism when we restrict to Heisenberg invariant
subspaces.  This fact explains the ``good fortune'' in
Section~\ref{sec:eval} in the paragraph before~\eqref{omega-cov}.
\end{remark}

The covariants $\Gamma_1,\Gamma_7,\Gamma_{13},\Gamma_{19}$ and
contravariants
$\Gamma_{11}^*, \Gamma_{17}^*, \Gamma_{23}^*, \Gamma_{29}^*$ were
introduced in Section~\ref{sec:eval}.  As noted there, we may ``dot''
a covariant and contravariant together using the natural pairing
$\langle-,-\rangle: \wedge^3 V \times \wedge^3 V^* \to K$ to give an
invariant. Running our evaluation algorithms on the Weierstrass models
we find that $\frac{1}{3}\langle -,- \rangle$ is given by
\begin{equation}
\label{eqn:dot}
\begin{array}{c|cccc}  \frac{1}{3}\langle -,- \rangle
& \Gamma^*_{11} & \Gamma^*_{17} & \Gamma^*_{23} & \Gamma^*_{29} \\
\hline 
\Gamma_1 & c_4 & 3 c_6 & c_8 & c_{10} \\
\Gamma_7 & 3 c_6 & 6 c_4^2 + c_8 & 8 c_4 c_6 + c_{10} & c_4 c_8 \\
\Gamma_{13} & c_8 & 8 c_4 c_6 + c_{10} & -5 c_4 c_8 + 24 c_6^2 & -6 c_4 c_{10} + 3 c_6 c_8 \\
\Gamma_{19} & c_{10} & c_4 c_8 & -6 c_4 c_{10} + 3 c_6 c_8 & -8 c_6 c_{10} + c_8^2
\end{array}
\end{equation}
As noted in~\eqref{def:Delta}, the determinant of this matrix is
$2^{24} 5^{15} \Delta$.

\begin{lemma}
\label{lem:getbasis}
Let $\phi \in \wedge^3 V$ be non-singular and
$H = {\operatorname{Stab}}_{\SL(V)} \phi$.  Then
\begin{enumerate}
\item
  $\Gamma_1(\phi), \Gamma_7(\phi), \Gamma_{13}(\phi),
  \Gamma_{19}(\phi)$ are a basis for $(\wedge^3 V)^H$.
\item
  $\Gamma^*_{11}(\phi), \Gamma^*_{17}(\phi), \Gamma^*_{23}(\phi),
  \Gamma^*_{29}(\phi)$ are a basis for $(\wedge^3 V^*)^H$.
\end{enumerate}
\end{lemma}
\begin{proof}
  By the definition of a covariant (or contravariant) these trivectors
  are $H$-invariant. They are linearly independent since the
  matrix~\eqref{eqn:dot} is non-singular. They form a basis for
  $(\wedge^3 V)^H$ or $(\wedge^3 V^*)^H$ since we showed in
  Lemma~\ref{lem:dim4} that these $H$-invariant subspaces are
  $4$-dimensional.
\end{proof}

\begin{remark}
  Let $\phi$ and $H$ be as in Lemma~\ref{lem:getbasis}.  The Vinberg
  approach to the invariant theory of trivectors (see \cite{EV}) gives
  that
  \[ (\wedge^3 V)^H = \{ \psi \in \wedge^3 V | \phi \wedge \psi =0 \in
    \wedge^6 V \}. \] This may be proved by checking it for $\phi$ a
  Hesse model (defined below). Although this gives an easy way to
  compute the Heisenberg invariant subspace, we find that
  Lemma~\ref{lem:getbasis} is more useful, since it gives a preferred
  choice of basis.
\end{remark}

\begin{lemma}
\label{lem:dotzero}
If $\Gamma$ is a covariant with $\Gamma \cdot \Gamma_{d}^* = 0$ for
$d= 11,17,23,29$ then $\Gamma = 0$.  If $\Gamma^*$ is a contravariant
with $\Gamma_{d} \cdot \Gamma^* = 0$ for $d=1,7,13,19$ then
$\Gamma^* = 0$.
\end{lemma}
\begin{proof}
  Let $\phi \in \wedge^3 V$ be non-singular.  By
  Lemma~\ref{lem:getbasis} we have
  \[ \Gamma(\phi) = s \Gamma_1(\phi) + t \Gamma_7(\phi) + u
    \Gamma_{13}(\phi) + v \Gamma_{19} (\phi),\] for some
  $s,t,u,v \in K$. We now dot with the contravariants
  $\Gamma^*_{11}, \Gamma^*_{17}, \Gamma^*_{23}, \Gamma^*_{29}$. By the
  hypothesis of the lemma, and non-singularity of the matrix
  in~\eqref{eqn:dot}, it follows that $s=t=u=v=0$, and so
  $\Gamma(\phi) = 0$.  Since the non-singular trivectors are Zariski
  dense in $\wedge^3 V$ (see Theorem~\ref{thm:discr}), it follows that
  $\Gamma = 0$.

  The same argument works for the contravariants.
\end{proof}

As a special case of Lemma~\ref{lem:dim4}, the trivectors invariant
under the standard action of the Heisenberg group form a
$4$-dimensional vector space. The generic member of this space is
given by the {\em Hesse model}:
\begin{align*}
\phi(a,b,c,d) = 
a & (v_{1} \wedge v_{2} \wedge v_{3}) + a (v_{4} \wedge v_{5} \wedge v_{6}) + a
(v_{7} \wedge v_{8} \wedge v_{9}) \\ & + b (v_{1} \wedge v_{4} \wedge v_{7}) + b 
(v_{2} \wedge v_{5} \wedge v_{8}) + b (v_{3} \wedge v_{6} \wedge v_{9})\\ & - c 
(v_{1} \wedge v_{5} \wedge v_{9}) - c (v_{2} \wedge v_{6} \wedge v_{7}) - c 
(v_{3} \wedge v_{4} \wedge v_{8}) \\ & - d (v_{1} \wedge v_{6} \wedge v_{8}) - d 
(v_{2} \wedge v_{4} \wedge v_{9}) - d (v_{3} \wedge v_{5} \wedge v_{7}).
\end{align*}
As noted in \cite[Section 2B]{RS} and \cite[Section 3.1]{GS},
the pattern of subscripts is best understood by arranging the
coordinates as shown in~\eqref{pattern}.

We use our evaluation algorithms in Section~\ref{sec:eval} to compute
the invariants, covariants and contravariants of a Hesse model
$\phi(a,b,c,d)$.  Our sign choices in the definition of a Hesse model
are made so that these formulae match\footnote{Up to setting
  $(a,b,c,d) = (z_1,z_2,z_3,z)$ and making different choices of
  generators for the ring of invariants, and modules of covariants and
  contravariants.} those given by Calegari, Chidabaram and Roberts
\cite[Sections 3.3 and 3.4]{CCR}, using a completely different method.
In fact their treatment is based on the description by
Hunt~\cite[Section 4.3.1]{Hunt96} of work of Maschke~\cite{Maschke}.
The invariants are
  \begin{align*}
  c_4 &= p^2 - 20 \sigma - 220 q d^3 + 22 p d^6 + d^{12}, \\
  c_6 &= p^3 - 30 p \sigma + 100 q^2 + 170 p q d^3 -17 (p^2 + 90 \sigma) d^6
    + 1870 q d^9 - 17 p d^{12} + d^{18}, \\
  c_8 &= 3 p^4 - 120 p^2 \sigma + 800 p q^2 + 40 (67 p^2 - 1800 \sigma) q d^3
    - 4 (67 p^3 - 5940 p \sigma + 43800 q^2) d^6 \\ & \quad - 33040 p q d^9
    - 2 (1271 p^2 - 41940 \sigma) d^{12} - 15720 q d^{15} - 268 p d^{18} + 3 d^{24}, \\
    c_{10} &= p^5 - 50 p^3 \sigma + 500 p^2 q^2
    + 50 (39 p^3 - 1800 p \sigma + 16000 q^2) q d^3
    \\ & \quad - 15 (13 p^4 - 2490 p^2 \sigma - 25400 p q^2 + 90000 \sigma^2) d^6
    + 50 (1987 p^2 - 37800 \sigma) q d^9 \\
    & \quad+ 10 (941 p^3 - 30015 p \sigma - 1950 q^2) d^{12}
    + 17850 p q d^{15} + 10 (941 p^2 - 28755 \sigma) d^{18}
    \\ & \quad - 29550 q d^{21} - 195 p d^{24} + d^{30},
  \end{align*}
  where
  \begin{align*}
  p &= a^6 + b^6 + c^6 - 10 (a^3 b^3 + b^3 c^3 + c^3 a^3), \\
  q &= (a^3 - b^3) (b^3 - c^3) (c^3 - a^3), \\
  r &= (a^3 + b^3 + c^3) ((a^3 + b^3 + c^3)^3 + 216 a^3 b^3 c^3), \\ 
  \sigma &= (p^2 - r)/24.  
  \end{align*}
  Note that $\sigma \in \Z[a,b,c]$. The discriminant specialises to
  $\Delta = D^3$ where
\begin{equation} 
\label{delta:hesse}
D = a b c d  \prod_{\zeta,\zeta' \in \mu_3} 
    (a + \zeta  b +  \zeta'  c)  (a -  \zeta  b -  \zeta'  d)
    (a -  \zeta  c +  \zeta'  d)  (b -  \zeta  c -  \zeta'  d). 
\end{equation}

Since the covariants and contravariants act on the Hesse family, we
have
\[ \Gamma_i(\phi(a,b,c,d)) = \phi(\gamma_i(a,b,c,d)) \quad \text{ and
  } \quad \Gamma^*_i(\phi(a,b,c,d)) = \phi(\gamma^*_i(a,b,c,d)),\] for
some $\gamma_i, \gamma_i^* \in K[a,b,c,d]^4$.  For $h \in K[a,b,c,d]$
we put
\[  \widehat{h} = (h(-b,c,d,a),h(c,-d,-a,b),h(d,-a,b,c),h(a,b,c,d)). \]
Then $\gamma_i = \widehat{\alpha}_i$ where 
\begin{align*}
  \alpha_1 &= d, \\
  \alpha_7 &= -7 p d + 3 d^7, \\
  \alpha_{13} &= (8 p^2 - 25 r) d - 1200 q d^4 - 114 p d^7 + 3 d^{13}, \\
  \alpha_{19} &= (16 p^3 - 25 p r - 8000 q^2) d + 800 p q d^4 - (92 p^2 - 975 r) d^7 \\ & \qquad \qquad -  9200 q d^{10} - 107 p d^{13} + d^{19},
\end{align*}
and $\gamma_i^* = \widehat{\beta}_i$ where
\[ \beta_{11} = \frac{1}{12} \partial_d c_4, \quad 
  \beta_{17} = \frac{1}{6} \partial_d c_6, \quad 
  \beta_{23} = \frac{1}{24} \partial_d c_8, \quad 
  \beta_{29} = \frac{1}{30} \partial_d c_{10}.
\]
Here, we are viewing $c_4, c_6, c_8, c_{10}$ as the polynomials in
$a,b,c,d$ defined in this section, and $\partial_d$ denotes the
partial derivative with respect to $d$.

\begin{remark} 
\label{rem:cov-dets}
The $4 \times 4$ matrices formed from
$\gamma_1,\gamma_7, \gamma_{13},\gamma_{19}$ and
$\gamma^*_{11},\gamma^*_{17}, \gamma^*_{23},\gamma^*_{29}$ have
determinants $2^{11} 5^{6} D$ and $2^{13} 5^{9} D^2$ respectively.
(The latter is essentially the second displayed equation on 
page 153 of \cite{Hunt96}.)
\end{remark}

\begin{ProofOf}{Theorem~\ref{thm:covar}}
  The covariants $\Gamma_1$, $\Gamma_7$, $\Gamma_{13}$, $\Gamma_{19}$
  and contravariants $\Gamma^*_{11}$, $\Gamma^*_{17}$,
  $\Gamma^*_{13}$, $\Gamma^*_{19}$ were already shown to exist by our
  evaluation algorithms.

  We would like to show that any covariant $\Gamma$ may be written as
  a linear combination of
  $\Gamma_1, \Gamma_7, \Gamma_{13}, \Gamma_{19}$.  The coefficients
  should be invariants. We can try solving for these by doting with
  the contravariants. Since the matrix~\eqref{eqn:dot} has entries
  which are invariants, and determinant $2^{24} 5^{15} \Delta$, it
  follows by Lemma~\ref{lem:dotzero} that we can find invariants
  $s,t,u,v$ such that
  \begin{equation}
    \label{nearlyfree}
    \Delta \Gamma = s \Gamma_1 
    + t \Gamma_7 + u \Gamma_{13} + v \Gamma_{19}.
  \end{equation}
  It remains to show that $s,t,u,v$ are all divisible by $\Delta$.

  On restricting to the Hesse family, we have $\Delta = D^3$.  By
  Remark~\ref{rem:cov-dets} and~\eqref{nearlyfree}, the restrictions
  of $s,t,u,v$ to the Hesse family are each divisible by
  $D$. Therefore $\Delta$ divides $s^3$ in $K[a,b,c,d]$, and hence
  also in $K[\wedge^3 V]$, since the orbits of the Hesse models are
  Zariski dense. Since $\Delta$ is irreducible in $K[\wedge^3 V]$ it
  follows that $\Delta$ divides $s$.  Likewise $\Delta$ divides each
  of $s,t,u,v$, as was to be shown.

  The same argument works for the contravariants, since the
  determinant in Remark~\ref{rem:cov-dets} is divisible by a smaller
  power of $D$ than $\Delta = D^3$.
\end{ProofOf}

\section{Theta groups} 
\label{sec:thetagps}

In this section we review some material from \cite{CFOSS}, which we
generalise from elliptic curves to Jacobians of odd hyperelliptic
curves. See also \cite{Clark} or \cite{Laga} for some related
constructions.  In this section we work over a perfect field $K$ whose
characteristic does not divide $n$.

Let $J$ be the Jacobian of an odd hyperelliptic curve $C$ of genus
$g$.  Then $C$ has equation $y^2 = f(x)$ where $f$ has degree $2g + 1$
(with suitable modifications if ${\rm char} \, K = 2$).  We write
$\infty$ for the unique point at infinity, and $\Theta$ for the image
of $C \to J$ via $P \mapsto [P - \infty]$.  We will use that
$[-1]^* (n.\Theta) = n.\Theta$ and
$\tau_P^* (n.\Theta) \sim n.\Theta$, where $\tau_P : J \to J$ is
translation by $P \in J[n]$.

We note that $J$ is principally polarised, and write
$e_n : J[n] \times J[n] \to \mu_n$ for the Weil pairing.  The
following definitions can also be made for any symplectic Galois
module, with underlying group $(\Z/n\Z)^{2g}$, in place of $J[n]$.

\begin{Definition}
\label{def:theta}
(i) A {\em theta group} (for $J[n]$) is a central extension of $J[n]$
by ${\mathbb{G}}_m$
\[ 0 \ra {\mathbb G}_m \stackrel{\alpha}{\ra} \GG
  \stackrel{\beta}{\ra} J[n] \ra 0, \] with commutator given by the
Weil pairing, i.e.,
\[ xyx^{-1}y^{-1} = \alpha (e_n (\beta(x),\beta(y))) \]
for all $x,y \in \GG$. \\
(ii) An {\em isomorphism} of theta groups $\iota : \GG_1 \to \GG_2$ is
an isomorphism of group varieties making the diagram
\[ \xymatrix{ 0 \ar[r] & {\mathbb G}_m \ar[r]^{\alpha_1} \ar@{=}[d] &
    \GG_1 \ar[r]^{\beta_1} \ar[d]^\iota & J[n] \ar[r] \ar@{=}[d] & 0
    \\ 0 \ar[r] & {\mathbb G}_m \ar[r]^{\alpha_2} & \GG_2
    \ar[r]^{\beta_2} & J[n] \ar[r] & 0} \]
commute. \\
(iii) A {\em representation} of a theta group $\GG$ is a commutative
diagram
\[ \xymatrix{ 0 \ar[r] & {\mathbb G}_m \ar[r]^{\alpha} \ar@{=}[d] &
    \GG \ar[r]^{\beta} \ar[d] & J[n] \ar[r] \ar[d] & 0 \\ 0 \ar[r] &
    {\mathbb G}_m \ar[r] & \GL_N \ar[r] & \PGL_N \ar[r] & 0} \] where
$N = n^g$.
\end{Definition}

We now suppose that $n \geqslant 3$ and put $N = n^g$.  We embed
$J \subset \PP^{N-1}$ via $|n \Theta|$. The action of $J[n]$ on $J$ is
described by a subgroup of $\PGL_N$. We write $\GG_J$ for its full
inverse image in $\GL_N$. As was observed by Mumford \cite{Mu2},
standard facts about the Weil pairing show that $\GG_J$ is a theta
group for $J[n]$. We call $\GG_J$ the {\em base theta group}.  By
construction it comes with a representation.  As we note in
Lemma~\ref{lem:h1same} below, essentially the same construction of
theta groups works in greater generality.

\begin{lemma}
\label{lem:paramtheta}
The theta groups for $J[n]$ are the twists of $\GG_J$, and as such are
parametrised up to isomorphism by $H^1(K,J[n])$.
\end{lemma}
\begin{proof}
  This generalises \cite[Proposition 1.31]{CFOSS}.  Let $\GG$ be a
  theta group for $J[n]$, and pick a basis for $J[n]$.  Since
  $\Kbar^\times$ is a divisible group, we may lift each element in the
  basis to an element of $\GG$ of order $n$. Since the commutators
  were specified in the definition of a theta group, it follows that
  any two theta groups for $J[n]$ are isomorphic over~$\Kbar$.
 
  The automorphisms of $\GG$ take the form
  $x \mapsto \alpha(\pi(\beta(x))) x$ where $\pi:J[n] \to \Gm$ is a
  homomorphism. Therefore
  $\mathrm{Aut}(\GG) \isom \Hom(J[n],\Gm) \isom J[n]$, the latter by
  the Weil pairing. Taking $\GG = \GG_J$ and applying the twisting
  principle gives the result.
\end{proof}

Our next lemma generalises \cite[Lemma 3.11]{CFOSS}. It shows that if
$J$ and $J'$ are $n$-congruent (via a congruence that respects the
Weil pairing, which we then view as an identification) and $n$ is odd
then the base theta groups $\GG_J$ and $\GG_{J'}$ are isomorphic, in
the sense of Definition~\ref{def:theta}(ii).

\begin{lemma}
\label{lem:n_odd}
If $n$ is odd then $\GG_J$ depends only on $J[n]$ (regarded as a
Galois module equipped with the Weil pairing) and not on $J$.
\end{lemma}
\begin{proof}
  Let $U \in \GL_{N}$ be a matrix describing the $[-1]$-map on $J$.
  For each $T \in J[n]$ there is a matrix $M_T \in \GL_N$ describing
  translation by $T$. We claim that there is a unique way of scaling
  $M_T$ so that $U M_T U^{-1} = M_T^{-1}$ and $M_T^n = I$. Indeed the
  first condition determines the scaling of $M_T$ up to sign, and
  forces that $M_T^n = \pm I$. Then, since $n$ is odd, the second
  condition determines a unique choice of sign.

  The uniqueness statement tells us that the map $T \mapsto M_T$ is
  Galois equivariant. Let $S,T \in J[n]$. Then
  $M_S M_T = \lambda M_{S+T}$ for some scalar $\lambda$. It remains to
  show that $\lambda$ depends only on $S$ and $T$.  Conjugating by $U$
  gives $M_S^{-1} M_T^{-1} = \lambda M_{S+T}^{-1}$ and hence
  $\lambda^2 = M_S M_T M_S^{-1} M_T^{-1} = e_n(S,T)$.  Raising to the
  power $n$ gives
  $\lambda^n = (M_S M_T)^n = e_n(S,T)^{\binom{n}{2}} = 1$.  Therefore
  $\lambda = e_n(S,T)^{(n+1)/2}$.
\end{proof}

Lemmas~\ref{lem:n_odd} and~\ref{lem:noetherskolem} together show that
if $J$ and $J'$ are $n$-congruent (via a congruence that respects the
Weil pairing) then their base theta groups differ only by a change of
coordinates on $\PP^{N-1}$ defined over $K$.

\begin{lemma}
  \label{lem:noetherskolem}
  Let $\GG$ be a theta group for $J[n]$. Then any two representations
  of $\GG$ are equivalent, i.e., are equal up to conjugation by an
  element of $\GL_N(K)$.
\end{lemma}
\begin{proof}
  (Based on~\cite[page 147]{CFOSS}.)  Let $T \mapsto x_T$ be a Galois
  equivariant section for the map $\GG \to J[n]$. Let $M_T$ and $M'_T$
  be the images of $x_T$ under the two representations. It follows
  from the non-degeneracy of the Weil pairing that the matrices $M_T$
  for $T \in J[n]$ are linearly independent. Since there are
  $n^{2g} = N^2$ such matrices, they form a basis for $\Mat_N(\Kbar)$.
  Sending $M_T \mapsto M'_T$, and extending linearly, gives an
  isomorphism of $\Kbar$-algebras $\Mat_N(\Kbar) \to
  \Mat_N(\Kbar)$. Since this map is Galois equivariant, it restricts
  to an isomorphism of $K$-algebras $\Mat_N(K) \to \Mat_N(K)$. By the
  Noether-Skolem theorem this automorphism is conjugation by an
  element of $\GL_N(K)$.
\end{proof}

Let $\GG$ be a theta group for $J[n]$. The dual theta group $\GG^\vee$
is given by the same underlying group, but with the map
$\alpha : \Gm \to \GG$ in Definition~\ref{def:theta}(i) replaced by
$\lambda \mapsto \alpha(\lambda)^{-1}$. This is a theta group for
$J[n]$ with its Weil pairing reversed.  A representation of $\GG$
determines a representation of $\GG^\vee$ by replacing each matrix
with its inverse transpose.  Lemma~\ref{lem:n_odd} has the following
analogue.

\begin{lemma}
\label{lem:n_odd_dual}
If $n$ is odd and $J$ and $J'$ are reverse $n$-congruent then
$\GG_J \isom \GG_{J'}^\vee$.
\end{lemma}
\begin{proof}
  Let $\iota : J[n] \to J'[n]$ be an isomorphism of Galois modules
  that reverses the Weil pairing. Let $T \mapsto M_T$ and
  $T \mapsto M'_T$ be Galois equivariant sections for $\GG_J \to J[n]$
  and $\GG_{J'} \to J'[n]$ as chosen in the proof of
  Lemma~\ref{lem:n_odd}. There is then a commutative diagram
  \[ \xymatrix{ 0 \ar[r] & {\mathbb G}_m \ar[r] \ar[d]_{(x \mapsto
        x^{-1})} & \GG_J \ar[r] \ar[d] & J[n] \ar[r] \ar[d]^\iota & 0
      \\ 0 \ar[r] & {\mathbb G}_m \ar[r] & \GG_{J'} \ar[r] & J'[n]
      \ar[r] & 0} \] where the middle vertical map sends
  $M_T \mapsto M'_{\iota(T)}$.  We regard the isomorphism
  $\iota : J[n] \to J'[n]$ as an identification.  According to
  Definition~\ref{def:theta}(ii), the diagram still does not define an
  isomorphism of theta groups $\GG_J \isom \GG_{J'}$. This is because
  the left hand vertical map is not the identity map.  Instead the
  diagram defines an isomorphism $\GG_J \isom \GG_{J'}^\vee$.
\end{proof}

The following lemma, which we need for our work on visibility, checks
that our interpretations of $H^1(K,J[n])$ in terms of torsor divisor
class pairs, and in terms of theta groups, are compatible.  To save
the need for extra notation, and so that we can make use of
Definition~\ref{two-defs}, we now restrict to the case $g=2$.

\begin{lemma}
\label{lem:h1same}  
Let $(X,[D])$ be the twist of $(J,[n \Theta])$ by
$\xi \in H^1(K,J[n])$.  Let $N = n^2$. Suppose that the divisor $D$ is
$K$-rational.  If we embed $X \subset \PP^{N-1}$ via $|D|$ then the
action of $J[n]$ on $X$ is described by a subgroup of $\PGL_N$.  Let
$\GG$ be its full inverse image of this subgroup in $\GL_N$. Then
$\GG$ is a theta group for $J[n]$, and $\GG$ is the twist of $\GG_J$
by $\xi$.
\end{lemma}
\begin{proof}
  (Based on \cite[page 132]{CFOSS}.) By assumption there is a
  $\Kbar$-isomorphism of torsors $\psi : X \to J$, such that
  $\psi^*(n \Theta) \sim D$ and $\sigma(\psi) \psi^{-1}$ is
  translation by $\xi_\sigma$, for some cocycle
  $\sigma \mapsto \xi_\sigma$ representing $\xi$. There is then a
  commutative diagram
  \[ \xymatrix{ X \ar[r]^-{|D|} \ar[d]_\psi & \PP^{N-1} \ar[d]^B \\
      J \ar[r]^-{|n \Theta|} & \PP^{N-1} } \] where the right hand
  vertical map is a change of coordinates, say specified by
  $B \in \GL_N(\Kbar)$. Then $y_\sigma = \sigma(B) B^{-1} \in \GG_J$
  is a lift of $\xi_\sigma \in J[n]$.  Conjugation by $B$ defines an
  isomorphism $\Psi:\GG \to \GG_J$.  For $\sigma \in \Gal(\Kbar/K)$ we
  have
  \[ \sigma(\Psi)\Psi^{-1} : \GG_J \to \GG_J; \,\, x \mapsto
    y_{\sigma}xy_{\sigma}^{-1}=e_n(\xi_{\sigma},x)x. \] Comparing to
  the proof of Lemma~\ref{lem:paramtheta} shows that $\GG$ is the
  twist of $\GG_J$ by $\xi$.
\end{proof}

\section{Explicit $3$-congruences of genus $2$ Jacobians}
\label{sec:3congr}

Let $C$ be an odd genus $2$ curve. In this section we explain a
practical method for finding odd genus $2$ curves $C'$ such that
$J = \Jac C$ and $J' = \Jac C'$ are $3$-congruent, i.e., $J[3]$ and
$J'[3]$ are isomorphic as Galois modules.  We distinguish the cases
where this isomorphism does or does not respect the Weil
pairing. These are called the {\em direct} and {\em reverse} cases.
In Theorem~\ref{thm:universal_weq} we give equations for the
appropriate moduli spaces and the curves they parametrise.  Our method
uses the covariants in the direct case, and the contravariants in the
reverse case.

An alternative proof of Theorem~\ref{thm:universal_weq} (up to small
changes in notation) was previously obtained by Calegari, Chidabaram
and Roberts \cite[Theorem~2]{CCR}.  However, our approach using the
invariant theory of trivectors (which is the analogue for genus $2$
Jacobians of the approach in \cite{g1hess} for elliptic curves) is
much more general. In the terminology of Mazur \cite{MazurCubics} we
are able to compute both first and second twists. The former, which
are the subject of this section, enable us to compute
$3$-congruences. The latter, which are the subject of
Section~\ref{sec:vis}, enable us to compute visible elements of the
Tate-Shafarevich group.

We work over a field $K$ with $\Char K \not= 2,3,5$.  Let
$\phi \in \wedge^3 9$ be a trivector with non-zero discriminant. Then
$\phi$ defines a smooth surface $X_{\phi} \subset \PP^8$ that is a
torsor under a genus $2$ Jacobian $J$.  The action of $J[3]$ on
$X_{\phi}$ is described by a subgroup of $\PGL_9$.  The theta group
$\GG_\phi$ is the full inverse image of this subgroup in $\GL_9$.  The
Heisenberg group $H_\phi$ is the stabiliser of $\phi$ for the action
of $\SL_9$ on $\wedge^3 9$. By Lemma~\ref{lem:J3} we have
$\GG_{\phi}=H_{\phi} \Gm$ and
$H_\phi = \{ M \in \GG_\phi : M^3 = I \}$.  The covariants
$\Gamma_1, \Gamma_7, \Gamma_{13}, \Gamma_{19}$ and contravariants
$\Gamma^*_{11}, \Gamma^*_{17}, \Gamma^*_{23}, \Gamma^*_{29}$ were
defined in Section~\ref{sec:eval}.

\begin{lemma}
\label{lem:sametheta}
Let $\phi,\psi \in \wedge^3 9$ have non-zero discriminant.  Let
$\GG_\phi$ and $\GG_\psi$ be the corresponding theta groups and let
$\GG_{\psi}^\vee = \{ M^{-T} : M \in \GG_\psi \}$.
\begin{enumerate}
\item We have $\GG_{\phi} = \GG_{\psi}$ if and only if
  $\psi \in \langle
  \Gamma_1(\phi),\Gamma_7(\phi),\Gamma_{13}(\phi),\Gamma_{19}(\phi)
  \rangle$.
\item We have $\GG_{\phi} = \GG_{\psi}^\vee$ if and only if
  $\psi \in \langle
  \Gamma^*_{11}(\phi),\Gamma^*_{17}(\phi),\Gamma^*_{23}(\phi),\Gamma^*_{29}(\phi)
  \rangle$.
\end{enumerate}
\end{lemma}

\begin{proof}
  (i) By Lemma~\ref{lem:getbasis}(i) we have
  \[ \psi \in \langle
    \Gamma_1(\phi),\Gamma_7(\phi),\Gamma_{13}(\phi),\Gamma_{19}(\phi)
    \rangle \iff \psi \in (\wedge^3 9)^{H_\phi} \iff H_\phi \subset
    H_\psi. \] Since $|H_\phi| = |H_\psi| = 3^5$, this last condition
  is equivalent to $H_\phi = H_\psi$ and hence, by the comments in the
  paragraph before the lemma,
  to $\GG_\phi = \GG_\psi$. \\
  (ii) The argument is the same, using Lemma~\ref{lem:getbasis}(ii).
\end{proof}

Let $C$ be the odd genus $2$ curve
\begin{equation}
\label{shorter:C}
 y^2 = x^5 + a x^3 + b x^2 + c x + d, 
\end{equation} 
and let $J=\Jac C$. We write $M^{\pm}_{a,b,c,d}$ for the moduli space
of all pairs $(C',\iota)$ where $C'$ is an odd genus $2$ curve and
$\iota : J[3] \cong J'[3]$ is an isomorphism of Galois modules, where
$J' = \Jac C'$ and $e_{J',3}(\iota(P),\iota(Q))=e_{J,3}(P,Q)^{\pm 1}$
for all $P,Q \in J[3]$.

The covariants and contravariants may be used to construct new
invariants from old. Specifically, if we write
$R = K[\wedge^3 V]^{\SL(V)}$ for the ring of invariants, then for each
$I \in R$ there are polynomials $I^{\pm} \in R[s,t,u,v]$ such that
\[I^{+}(s,t,u,v)= I(s \Gamma_1 + t \Gamma_7 + u \Gamma_{13} + v
  \Gamma_{19})\] and
\[I^{-}(s,t,u,v) =I(s \Gamma^*_{11} + t \Gamma^*_{17} + u
  \Gamma^*_{23} + v \Gamma^*_{29}).\] Since the coefficients of
$I^{\pm}$ are invariants, they are uniquely determined by their
specialisations at $\phi = \pi(0,0,0,a,0,b,c,d)$, this being the
trivector in shorter Weierstrass form corresponding
to~\eqref{shorter:C}.  In the statement of the following theorem, we
make this specialisation.  Then $I^\pm$ is a polynomial in $s,t,u,v$
with coefficients in $K[a,b,c,d]$.

\begin{theorem}
\label{thm:universal_weq}
The moduli space $M^{\pm}_{a,b,c,d}$ is isomorphic to
$\PP^3 \setminus \{\Delta^{\pm}=0\}$, and the universal odd genus $2$
curve $\mathcal{C^{\pm}}$ over $M^{\pm}_{a,b,c,d}$ is defined by the
Weierstrass equation
\begin{equation*} 
\begin{aligned}  \mathcal{C}^{\pm}: y^2 = x^5 - 250 c^{\pm}_4(&s,t,u,v) x^3
  + 2500 c^{\pm}_6(s,t,u,v) x^2 \\ & - 3125 c^{\pm}_8(s,t,u,v) x
  + 12500 c^{\pm}_{10}(s,t,u,v). 
\end{aligned}
\end{equation*}
\end{theorem}
\begin{proof}
  We treat the $+$ case. Let $\phi = \pi(0,0,0,a,0,b,c,d)$ as above.
  Given any point $(s:t:u:v) \in \PP^3 \setminus \{ \Delta^+ = 0 \}$
  we put
  $\psi = s \Gamma_1(\phi) + t \Gamma_7(\phi) + u \Gamma_{13}(\phi) +
  v \Gamma_{19}(\phi)$.
    
  Then $X_\phi$ and $X_\psi$ are torsors under $J = \Jac C$ and
  $J' = \Jac C'$, where $C$ and $C'$ are the associated odd genus~$2$
  curves.  By Lemma \ref{lem:sametheta} the trivectors $\phi$ and
  $\psi$ have the same theta group.  It follows, by definition of a
  theta group, that $J$ and $J'$ are directly $3$-congruent.
  Theorem~\ref{thm:invtog2} then gives the required Weierstrass
  equation for $C'$.
    
  Conversely, let $C'$ be an odd genus 2 curve such that $J = \Jac C$
  and $J' = \Jac C'$ are directly $3$-congruent, say via an
  isomorphism $\iota : J[3] \cong J'[3]$. Let $\phi'$ be the trivector
  in Weierstrass form corresponding to $C'$.  Since $\phi$ and $\phi'$
  are in Weierstrass form, their theta groups $\GG_\phi$ and
  $\GG_{\phi'}$ are the base theta groups $\GG_{J}$ and
  $\GG_{J'}$. Lemma~\ref{lem:n_odd} shows that $\GG_{J}$ and
  $\GG_{J'}$ are isomorphic in the sense of
  Definition~\ref{def:theta}, provided that we regard the isomorphism
  $\iota : J[3] \cong J'[3]$ as an identification. Then
  Lemma~\ref{lem:noetherskolem} shows that we may replace $\phi'$ by a
  $K$-equivalent trivector $\psi$ such that $\GG_\phi = \GG_\psi$ as
  subgroups of $\GL_9$.  By Lemma~\ref{lem:sametheta} we have
  $\psi = s \Gamma_1(\phi) + t \Gamma_7(\phi) + u \Gamma_{13}(\phi) +
  v \Gamma_{19}(\phi)$ for some $s,t,u,v \in K$. Since the only choice
  in the above construction was the scaling of $\psi$, and $\psi$ is
  non-singular, this gives a point
  $(s:t:u:v) \in \PP^3 \setminus \{ \Delta^+ = 0 \}$.

  The $-$ case is proved in exactly the same way using
  Lemma~\ref{lem:n_odd_dual} instead of Lemma~\ref{lem:n_odd}.
\end{proof}

\begin{remark}
  In the discussion before Theorem~\ref{thm:universal_weq} we
  suggested computing the $c_k^{\pm}(s,t,u,v)$ by specialising at a
  trivector in Weierstrass form.  If we instead specialised at a
  trivector in Hesse form (see Section~\ref{sec:hesse}) then we would
  recover the method in \cite{CCR}. The full equations in
  Theorem~\ref{thm:universal_weq} are worked out in \cite{CCR}, and
  already for the $+$ case they take over 140MB to store on a
  computer. One advantage of our approach is that, if we only want the
  $c_k^{\pm}(s,t,u,v)$ for specific $a,b,c,d \in \Q$, then our
  evaluation algorithms in Section~\ref{sec:eval} can be used to
  compute these without having to first compute or store the formulae
  for general $a,b,c,d$.
\end{remark}

\begin{remark}
\label{rem:reverse-1}
Let $C$ and $C'$ be genus $2$ curves given by shorter Weierstrass
equations~\eqref{shorter:C}, say with coefficients $a,b,c,d$ and
$a',b',c',d'$.  Let $\phi$ be a trivector with the same invariants as
$C$, and suppose that
\begin{equation}
\label{phi_to_psi}
\psi = s \Gamma_1(\phi) + t \Gamma_7(\phi) + u \Gamma_{13}(\phi) 
       + v \Gamma_{19}(\phi)
\end{equation} 
is a trivector with the same invariants as $C'$. Then $(s:t:u:v)$ is
the moduli point on $M^+_{a,b,c,d}$ corresponding to $C'$.  However,
since the definition of a $3$-congruence is symmetric, there is also a
moduli point on $M^+_{a',b',c',d'}$ corresponding to $C$.  We can
solve for this by reversing the roles of $\phi$ and $\psi$
in~\eqref{phi_to_psi}, that is, by writing $\phi$ as a linear
combination of the covariants of $\psi$.
\end{remark}

\begin{remark}
\label{why-shorter}
Although for the statement and proof of Theorem~\ref{thm:universal_weq} we
first put our Weierstrass equation for $C$ in the shorter
form~\eqref{shorter:C}, this is not essential to the method. We only
did this to enable comparison to \cite{CCR}.
\end{remark}

\begin{example}
\label{ex:same_surface_revisited}
In Example~\ref{ex:same_surface} we exhibited trivectors $\phi$ and
$\psi$ that define the same surface. They had the same associated
genus $2$ curve, but with a different marked Weierstrass point. In
fact we computed $\psi$ from $\phi$ as
\[ \psi = \frac{ b_2^3 \Gamma_1(\phi) - b_2^2 \Gamma_7(\phi) + b_2
    \Gamma_{13}(\phi) - \Gamma_{19}(\phi)}{8000}, \] where
$b_2 = a_1^2 + 4 a_2$.  This illustrates how the covariants can be
used to find pairs of $3$-congruent genus $2$ Jacobians.  However, the
$3$-congruence here is a trivial one, since the genus $2$ curves, and
hence their Jacobians, are isomorphic.
\end{example}

We now give a non-trivial example, that will be continued in
Section~\ref{sec:vis}.

\begin{example}
\label{ex:congr:cov}
We start with the genus $2$ curve
\begin{equation}
\label{eqnC1a}
  C:  y^2 + (x^2 + x + 1) y = x^5 + 12 x^4 - 4 x^3 + 3 x^2 - x, \\
\end{equation}
with discriminant $\Delta(C) = 2^2 \cdot 69031$
and LMFDB label {\tt 276124.a.276124.1}.

The trivector in Weierstrass form corresponding to $C$ is 
\begin{align*}
 \phi  & = - [167] + [189] + [234] - [257] - [268] + 4[279] + 12[289] 
\\ & \qquad - [358] - [369] - [378] - 3[379] - [459] - [578] + [579] - [589]. 
\end{align*}
We compute the covariants
$\Gamma_1(\phi), \Gamma_7(\phi), \Gamma_{13}(\phi), \Gamma_{19}(\phi)$
and write their coefficients in a $4 \times 84$ matrix. Let
$W \subset \Q^{84}$ be the $\Q$-vector space spanned by the rows this
matrix. We compute an LLL-reduced basis for $W \cap \Z^{84}$, and then
look for linear combinations (with small integer coefficients) such
that the corresponding trivector has small discriminant.  Trying
coefficients with absolute value at most~$2$ was already sufficient to
find the trivector
\begin{equation} 
\label{getpsi}
\psi = \frac{  261709 \Gamma_1(\phi) - 4361 \Gamma_7(\phi)
        + 69 \Gamma_{13}(\phi) - \Gamma_{19}(\phi)}{8000},
\end{equation}
whose invariants correspond to the genus $2$ curve
\begin{equation}  
\label{eqnC2a}
 C':  y^2 + (x^2 + x + 1) y = x^5 + 9 x^4 + 5 x^3 - 66 x^2 + 104 x - 55.
\end{equation}
It follows that the Jacobians of $C$ and $C'$ are directly
$3$-congruent.  The second curve $C'$ has discriminant
$\Delta(C') = 2^2 \cdot 101^3 \cdot 69031$, and is beyond the current
range of the LMFDB.  As suggested by Remark~\ref{rem:reverse-1}, we
work out the analogue of~\eqref{getpsi} with the roles of $\phi$ and
$\psi$ reversed.  We find that
\begin{equation}
\label{eqn-rev-coeffs}
 101 \phi = \frac{ 710239 \Gamma_1(\psi) - 21067 \Gamma_7(\psi) +
    151 \Gamma_{13}(\psi) - 3 \Gamma_{19}(\psi)}{8000}. \end{equation} The
coefficients on the right hand side
will be used in Example~\ref{ex:vis:cov} below.
\end{example}

\begin{remark}
  \label{sanity}
  Since the trivector $\phi$ is in Weierstrass form, it represents the
  identity element in the $3$-Selmer group. Lemma~\ref{lem:n_odd}
  shows that $\psi$ also represents the identity element in the
  $3$-Selmer group, and so may be put in Weierstrass form.  As a
  sanity check, we do this explicitly by running the algorithm in
  Theorem~\ref{thm:trivec_alg} with input the flex point (see
  Definition~\ref{def:flex})
  \[ P = (0 : 0 : -1 : -1 : 1 : 0 : 0 : 0 : 0 ). \] This flex point
  was computed as follows. Since $\phi$ and $\psi$ have the same theta
  group, they also have the same $[-1]$-map. We use
  Lemma~\ref{lem:changecoords} (with~\eqref{change} the hyperelliptic
  involution) to compute the $[-1]$-map on $X_\phi$.  Intersecting one
  of the eigenspaces (a copy of $\PP^3$) with $X_\psi$ gives the point
  $P$.
\end{remark}

The following example is similar to the previous one, except that we
use the contravariants instead of the covariants.  This means that we
find a $3$-congruence that reverses the Weil pairing. Again the
example will be continued in Section~\ref{sec:vis}.

\begin{example}
\label{ex:congr:contra}
We start with the genus $2$ curve
\begin{equation}
\label{ex2:eqnC1a}
C: y^2 + (x^2 + x) y = x^5 - 4 x^4 - 9 x^3 - 3 x^2 + x, \\ 
\end{equation}
with discriminant $\Delta(C) = 23 \cdot 31 \cdot 449$ and LMFDB label
{\tt 320137.a.320137.1}.  The trivector in Weierstrass form
corresponding to $C$ is
\begin{align*}
 \phi &= 
 - [167] + [189] + [234] - [257] - [268] + 9[279] - 4[289] 
 \\ & \qquad - [358] - [369] + [378] + 3[379] - [459] + [579] - [589].
\end{align*}
We compute the contravariants
$\Gamma^*_{11}(\phi),\Gamma^*_{17}(\phi),\Gamma^*_{23}(\phi),\Gamma^*_{29}(\phi)$.
We saturate and compute an LLL-reduced basis as before. The first
basis vector corresponds to
\begin{equation}
\label{use_contras}
\psi = \frac{1975 \Gamma^*_{11}(\phi) +  50 \Gamma^*_{17}(\phi) + \Gamma^*_{23}(\phi)}{4000}, 
\end{equation}
whose invariants correspond to the genus $2$ curve
\begin{equation*}  
C': y^2 + (x^2 + x + 1) y = x^5 - 4 x^4 - 17 x^3 + 22 x^2 + 11 x + 132.
\end{equation*}
It follows that the Jacobians of $C$ and $C'$ are reverse $3$-congruent. 
The second curve $C'$ has discriminant
$\Delta(C') = -2^6 \cdot 7^3 \cdot 23^2 \cdot 31^2 \cdot 449^2$, and
is beyond the current range of the LMFDB.  The analogue
of~\eqref{use_contras} with the roles of $\phi$ and $\psi$ reversed is
\begin{equation}
\label{eqn-coeffs-rev}
 \lambda \phi = \frac{ 
1769900775 \Gamma^*_{11}(\psi) + 27360275 \Gamma^*_{17}(\psi) 
- 353637 \Gamma^*_{23}(\psi) + 335 \Gamma^*_{29}(\psi)}{1000}
\end{equation}
where $\lambda = 2^5 \cdot 7^2 \cdot 23 \cdot 31 \cdot 449$.
The coefficients on the right hand side will be used 
in Example~\ref{ex:vis:contra} below.
\end{example}

\section{Visibility of Tate-Shafarevich groups}
\label{sec:vis}

In this section we explain our method for computing visible elements
of order~$3$ in the Tate-Shafarevich group of a genus $2$ Jacobian.
This builds on the review of visibility we gave at the end of the
introduction.  We illustrate our method by continuing the examples
from Section~\ref{sec:3congr}.

Let $C$ be an odd genus $2$ curve defined over a number field $K$, and
let $J = \Jac C$ be its Jacobian. Our aim is to compute some
trivectors representing non-trivial elements of order $3$ in the
Tate-Shafarevich group $\Sha(J/K)$.  We begin by choosing a second odd
genus $2$ curve $C'$ defined over $K$, with Jacobian $J'$, such that
$J$ and $J'$ are $3$-congruent.  As we saw in
Section~\ref{sec:3congr}, such choices are parametrised by the
$K$-points of a pair of moduli spaces, each of which is a Zariski open
subset of $\PP^3$. It is therefore easy to make such choices.
However, for the later steps to be feasible and of interest, we should
choose $C'$ with not too large discriminant, and with $J'(K)/3 J'(K)$
non-trivial.

We consider the following commutative diagram whose rows are the
Kummer exact sequences for $3$-descent.
\begin{equation}
\label{vis-diag}
\begin{aligned}
  \xymatrix{ 0 \ar[r] & \displaystyle\frac{J(K)}{3 J(K)} \ar[r] &
    H^1(K,J[3]) \ar[d]_(0.35){\cong} \ar[r] & H^1(K,J) [3] \ar[r] & 0
    \\ 0 \ar[r] & \displaystyle\frac{J'(K)}{3 J'(K)}\ar[r]
    \ar[urr]_(0.6){\delta}|!{[r];[ur]}\hole & H^1(K,J'[3]) \ar[r] &
    H^1(K,J')[3] \ar[r] & 0 }
\end{aligned}
\end{equation}
The vertical isomorphism is the map on first cohomology groups induced
by the $3$-congruence $J[3] \isom J'[3]$. The diagonal map $\delta$
was defined in~\eqref{define-delta}. The diagram commutes by the
commutativity of the right hand square in~\eqref{redefine-delta}.

Starting with $P \in J'(K)$ we aim to compute
$\delta(P) \in H^1(K,J)$.

Let $C'$ have Weierstrass equation
\begin{equation}
\label{shorter:CC}
 y^2 = x^5 + a x^3 + b x^2 + c x + d. 
\end{equation} 
and let $M^{\pm}_{a,b,c,d} = \PP^3 \setminus \{ \Delta^{\pm} = 0 \}$
be as in Theorem~\ref{thm:universal_weq} (noting that we have swapped
the roles of $C$ and $C'$).  Given a point $P \in J'(K)$ we write it
in Mumford coordinates (as defined before
Lemma~\ref{lem:intpts}) as $P = (U,V)$.  We then substitute
$y \leftarrow y + V(x)$ in~\eqref{shorter:CC} to obtain an equation
for $C'$ of the form $y^2 + h(x)y = f_1(x) f_2(x)$, where $f_1 =
U$. Let $\phi_P$ be the corresponding trivector in normal form, as
specified in Theorem~\ref{thm:listnormalforms}.

\begin{theorem}
  Let $J = \Jac C, J' = \Jac C'$ and $\phi_P$ be as above.
\begin{enumerate}
\item If the $3$-congruence $J[3] \cong J'[3]$ is direct 
  and is represented by the point $(s:t:u:v) \in M^{+}_{a,b,c,d}$ then 
  the trivector \begin{equation}
  \label{def:psip} \psi_P = s\Gamma_1(\phi_P)+t\Gamma_{7}(\phi_P)+u\Gamma_{13}(\phi_P)+v\Gamma_{19}(\phi_P) \end{equation} represents the 
  class $\delta(P) \in H^1(K,J)$. 
\item If the $3$-congruence $J[3] \cong J'[3]$ is reverse and is
  represented by the point $(s:t:u:v) \in M^{-}_{a,b,c,d}$ then the
  trivector
  \[ \psi_P =
    s\Gamma^*_{11}(\phi_P)+t\Gamma^*_{17}(\phi_P)+u\Gamma^*_{23}(\phi_P)+v\Gamma^*_{29}(\phi_P)\]
  represents the class $\delta(P) \in H^1(K,J)$.
    \end{enumerate}
\end{theorem}

\begin{proof}
  The commutativity of the diagram~\eqref{vis-diag} tells us that
  $\delta$ is the composite of three maps:
\begin{equation}
\label{eq:composite}
\frac{J'(K)}{3 J'(K)} \ra H^1(K,J'[3]) \isom H^1(K,J[3]) \ra H^1(K,J)[3]. 
\end{equation}
By Theorem~\ref{thm:connecting-map} the first map is realised by
sending $P \in J'(K)$ to $\phi_P$. We claim that the second map sends
$\phi_P$ to $\psi_P$. Granted this claim, the trivector $\psi_P$
represents a $3$-covering of $J$. As noted in
Remark~\ref{tdcp=n-covering}, such a surface is also a torsor under
$J$. The third map sends $\psi_P$ to the class of this torsor, i.e. it
forgets the structure of $3$-covering.  So to prove the theorem it
only remains to prove our claim about the second map.

Taking $P = 0$ in the definition of $\phi_P$ gives the trivector
$\phi_0$ in Weierstrass form corresponding to~\eqref{shorter:CC}.  It
defines the image of $J' \subset \PP^8$ embedded by $|3 \Theta|$, with
base theta group $\GG_{J'}$. Let $\psi_0$ be the trivector in
Weierstrass form corresponding to some choice of Weierstrass equation
for $C$.  It defines the image of $J \subset \PP^8$ embedded by
$|3 \Theta|$, with base theta group $\GG_{J}$.

Now suppose that the $3$-congruence is direct. By
Lemmas~\ref{lem:n_odd} and~\ref{lem:noetherskolem} we may change
coordinates on the ambient space for $J$ (and replace $\psi_0$ by a
$K$-equivalent trivector) so that $\GG_J = \GG_{J'}$ as subgroups of
$\GL_9$.  By Lemma~\ref{lem:sametheta} we have
\begin{equation} \label{eq0} \psi_0 = s \Gamma_1(\phi_0) + t
  \Gamma_7(\phi_0) + u \Gamma_{13}(\phi_0) + v
  \Gamma_{19}(\phi_0) \end{equation} for some $s,t,u,v \in K$.  By the
proof of Theorem~\ref{thm:universal_weq}, the point
$(s:t:u:v) \in M^{+}_{a,b,c,d}$ represents the pair $(C,\iota)$ where
$\iota : J[3] \isom J'[3]$ is the $3$-congruence.

Let $\psi_P$ be defined by~\eqref{def:psip}, this being compatible
with our existing notation~\eqref{eq0} when $P=0$.  As noted in
Section~\ref{sec:3congr} (when defining $I^{\pm}$) the invariants of
$\psi_P$ depend only on the coefficients $s,t,u,v$ and the invariants
of $\phi_P$. We know by Lemma~\ref{prop:checkinvs} that $\phi_0$ and
$\phi_P$ have the same invariants. Since we reuse the same
coefficients $s,t,u,v$, it follows that $\psi_0$ and $\psi_P$ have the
same invariants. Theorem~\ref{thm:invtog2} shows that these trivectors
have the same associated odd genus $2$ curve.  In particular $\psi_P$
defines a $3$-covering of $J$.

Let us now identify $J[3] = J'[3]$ via the $3$-congruence.  By
Lemma~\ref{lem:h1same} the classes of $\phi_P$ and $\psi_P$ in
$H^1(K,J'[3])$ and $H^1(K,J[3])$ also describe the theta groups for
these trivectors as twists of $\GG_J = \GG_{J'}$. However by
Lemma~\ref{lem:sametheta} the theta groups for $\phi_P$ and $\psi_P$
are the same. Therefore the middle isomorphism in~\eqref{eq:composite}
sends $\phi_P$ to $\psi_P$. This completes the proof in the direct
case.

In the reverse case we use Lemma~\ref{lem:n_odd_dual} in place of
Lemma~\ref{lem:n_odd}, and use the contravariants in place of the
covariants. All other details go through as before.
\end{proof}

\begin{remark}
  As in Remark~\ref{why-shorter}, the same method works starting with
  any Weierstrass equation for the odd genus $2$ curve $C'$. There was
  no need to put it in the shorter form~\eqref{shorter:CC}. The only
  reason we did so, was so that we could use the notation
  $M_{a,b,c,d}^\pm$ from Section~\ref{sec:3congr}.
\end{remark}

We have now explained how to turn elements of the Mordell-Weil group
$J'(K)$ into elements of the Weil-Ch\^atelet group $H^1(K,J)$.  We would
more specifically like to construct torsors that are everywhere
locally soluble, and so represent elements of $\Sha(J/K)$. This seems
to be possible remarkably often.  See \cite{CremonaMazur,AS1,AS2} for
both experimental and theoretical evidence in support of this belief.

In practice we take $K = \Q$.  We employ the methods of minimisation
and reduction (discussed in Section~\ref{sec:min_models} and the
introduction) to make a change of coordinates to simplify the
trivector $\psi$. After minimising, we also use the methods described
in Section~\ref{sec:min_models} to check local solubility.  By
Theorem~\ref{thm:just_disc} it is only necessary to check this at
primes dividing the discriminant. Since $3$ is odd, there is nothing
to check at the infinite places.  In our examples $J(\Q)/3J(\Q) =
0$. It follows that the map $\delta$ in~\eqref{vis-diag} is
injective. This makes it easy to check that the elements of
$\Sha(J/\Q)$ we have constructed are non-trivial.

We continue Example~\ref{ex:congr:cov}. This is an example where the
$3$-congruence respects the Weil pairing. We use the covariants to
compute visible elements of the Tate-Shafarevich group.

\begin{example}
\label{ex:vis:cov}
We consider the genus $2$ curves
\begin{equation}
\label{eqnC1}
  C:  y^2 + (x^2 + x + 1) y = x^5 + 12 x^4 - 4 x^3 + 3 x^2 - x, \\
\end{equation}
and 
\begin{equation}  
\label{eqnC2}
 C':  y^2 + (x^2 + x + 1) y = x^5 + 9 x^4 + 5 x^3 - 66 x^2 + 104 x - 55,
\end{equation}
with discriminants $\Delta(C) = 2^2 \cdot 69031$ and
$\Delta(C') = 2^2 \cdot 101^3 \cdot 69031$. The first of these has
LMFDB label {\tt 276124.a.276124.1}. The second is beyond the current
range of the LMFDB. Let $J = \Jac C$ and $J' = \Jac C'$. We have
$J(\Q) \isom \Z/5\Z$ and $J'(\Q) \isom \Z^2$. In fact $J'(\Q)$ is
generated by $P_1 = [(1,-1) - \infty]$ and $P_2 = [(3,22) -
\infty]$. Let $P_3 = P_1+P_2$ and $P_4 = P_1 - P_2$. In Mumford
coordinates we have
\begin{align*}
  P_1 & = (x - 1, -1), \\
  P_2 & = (x - 3, 22), \\
  P_3 & = (x^2 - 4 x + 3, (23 x - 25)/2), \\
  P_4 & = (x^2 - 4 x + 3, -17 x + 16).
\end{align*}
Given $P = (U,V) \in J'(\Q)$ we substitute $y \leftarrow y + V(x)$
in \eqref{eqnC2} to obtain an equation for $C'$ of the form
$y^2 + h(x) y = f_1(x)f_2(x)$, where $f_1 = U$. For example, if
$P = P_1$ we get
\[ y^2 + (x^2 + x - 1)y = (x - 1)(x^4 + 10 x^3 + 15 x^2 - 50 x +
  55). \] Now Theorem~\ref{thm:listnormalforms} gives us the trivector
\begin{align*}
  \phi_1 &= - [167] + [189] + [234] - [257] + [278] + [279] - [289] - [358] + 55[379] \\
  &   - [459] - [468] - 15[478] - 50[479] - [569] - 10[578] + [589].
\end{align*}
Starting with $P = P_2, P_3, P_4$, we likewise obtain trivectors
$\phi_2, \phi_3, \phi_4$.

Let $\Gamma_1, \Gamma_7, \Gamma_{13}, \Gamma_{19}$ be the covariants
as defined in Section~\ref{sec:eval}. Reusing the coefficients on the
right hand side of~\eqref{eqn-rev-coeffs}, we put
\[ \psi_i = \frac{  710239 \Gamma_1(\phi_i) - 21067 \Gamma_7(\phi_i)
        + 151 \Gamma_{13}(\phi_i) - 3 \Gamma_{19}(\phi_i)}{8000}
\]
for $i=1,2,3,4$. For example,
\begin{align*}
\psi_1 &= 17[127] + [128] - 33[129] - 35[134] + 2[135] + 35[136] - 65[137] - 15[138] \\ & + 
2[139] - 3[145] - 2[146] - 380[147] - 3[148] - 20[149] - 35[157] + 145[167] \\ & + 
35[178] + 35[179] - 180[189] - 145[234] - 35[235] - 35[236] + 137[237] \\ & - 35[238]
- 35[239] + 2[245] - 31[246] - 182[247] + 19[248] + 2[249] - [256] \\ & - 132[257] + 
17[259] - 378[267] - 50[269] - 93[278] + 727[279] - 233[289] \\ & + 2[346] + 945[347]
- 590[348] - 1640[349] - 20[356] + 120[357] - 205[358] \\ & - 65[359] - 220[367] + 
48[368] - 172[369] - 5587[378] + 18780[379] - 220[389] \\ & + 5[456] + 145[457] + 
55[458] - 235[459] - 440[467] - 432[468] + 605[469] \\ & + 3591[478] - 18008[479] - 
475[489] - 2[567] - 66[568] + 180[569] + 153[578] \\ & - 3417[579] - 112[589] - 
664[678] - 3457[679] - 33[689] + 2175[789].
\end{align*}
If the equation~\eqref{eqnC1} for $C$ has
invariants $c_4,c_6,c_8,c_{10}$ then each $\psi_i$ has invariants
$\lambda^4 c_4, \lambda^6 c_6,\lambda^8 c_8,\lambda^{10} c_{10}$
where $\lambda = 101^3$. We simplify $\psi_1$ by making
the change of coordinates given by 
\[ \begin{pmatrix}
    101 & -41 & 99 & -97 & -164 & 44 & -15 & 89 & -65 \\
    0 & 201 & 117 & 218 & 168 & -266 & 73 & -18 & 10 \\
    0 & -22 & 26 & -21 & -18 & 5 & -13 & -7 & -10 \\
    0 & 6 & 42 & -27 & -25 & -42 & -10 & 29 & -30 \\
    0 & -16 & -170 & 164 & 199 & 190 & 88 & -149 & 171 \\
    0 & -53 & 48 & -53 & -53 & 5 & -23 & 0 & -43 \\
    0 & -4 & 5 & -4 & -4 & -1 & -3 & 0 & -2 \\
    0 & -29 & -17 & -29 & -29 & 46 & -13 & 0 & 1 \\
    0 & -6 & -1 & -6 & -6 & 7 & -5 & 0 & -1
\end{pmatrix} \]
and dividing through by $101^3$. The matrix here has determinant $101^6$. Therefore, the new trivector
\begin{align*}
  \psi'_1 & = 
 - [128] + [135] + [137] - [146] - [239] + [247] - [249] + [356] \\ & \qquad  + [357] - [457]
- [468] - [469] - [579] - [589] + [678] + [689].
\end{align*}
has invariants exactly the same as those of~\eqref{eqnC1}.
Similar calculations (see \cite{electronic} for full details) 
simplify $\psi_2, \psi_3, \psi_4$ to
\begin{align*}
  \psi'_2 &= [125] - [129] - [135] - [148] + [159] + [247] - [257] - [269] \\
  & \quad - [346] - [368] + [379] + [468] + [478] + [568] - [589] + [678], \\
\psi'_3 &= 
  [123] - [139] + [156] + [179] - [234] - [235] + [247] - [269] \\
  & \quad + [278] + [348] - [357] - [358] - [457] + [489] + [678] + [689], \\
\psi'_4 &=
  [129] + [136] - [145] + [237] + [238] + [247] - [289] - [358] \\
  & \quad + [457] + [459] + [468] - [568] - [579] + [679] + [689] - [789].
\end{align*}
The reader will notice that these trivectors are strikingly
simple. Indeed, all the coefficients are in $\{0,\pm 1 \}$, and most
of the $84$ coefficients are $0$. We found the required changes of
coordinates by a combination of minimisation and reduction (as
discussed in the introduction and Section~\ref{sec:min_models}).  In
each case, we had to minimise at $p = 101$, and in the case of
$\psi_3$ also at $p = 2$, since the Mumford coordinates of $P_3$ do
not have integer coefficients.

Since $P_1$ and $P_2$ are independent in $J'(\Q)/3J'(\Q)$, we know
that $\psi'_1, \ldots, \psi'_4$ represent the inverse pairs of non-zero
elements of a subgroup $(\Z/3\Z)^2 \subset H^1(\Q,J[3])$.  To show
that we have a subgroup of $S^{(3)}(J/\Q)$ we must check that the
surfaces defined by the $\psi'_i$ are everywhere locally soluble.
Since these trivectors have integer coefficients, and the same
invariants as the equation~\eqref{eqnC1} for $C$,
Theorem~\ref{thm:just_disc} shows that we only need to check local
solubility at $p=2$ and $p=69031$. In each case the reduction of our
trivector mod $p$ still defines a surface, and it is easy to find a
smooth $\F_p$-point on this surface. For example, in the case of
$\psi'_1$ we have the points
\begin{align*}
p &= 2: && ( 1 : 0 : 1 : 0 : 1 : 1 : 1 : 1 : 0 ), \\
p &= 69031: &&  ( 66738 : 14483 : 14502 : 7957 : 28235 : 68874 : 13586 : 20215 : 1 ).
\end{align*}
We then obtain a $\Q_p$-point by Hensel's lemma. Solubility (of
3-coverings) over the reals is automatic since 3 is odd.

Since $J(\Q)/3J(\Q) = 0$, it follows that $\psi'_1, \ldots, \psi'_4$
represent the inverse pairs of non-zero elements of a subgroup
$(\Z/3\Z)^2 \subset \Sha(J/\Q)$.  According to the LMFDB, the analytic
order of $\Sha(J/\Q)$ is $9$. So, conditional on the Birch
Swinnerton-Dyer conjecture, we have explicitly computed all elements
of $\Sha(J/\Q)$.
\end{example}

We continue Example~\ref{ex:congr:contra}. This is an example where
the $3$-congruence reverses the Weil pairing. We use the
contravariants to compute visible elements of the Tate-Shafarevich
group.

\begin{example}
\label{ex:vis:contra}
We consider the genus $2$ curves
\begin{equation}
\label{ex2:eqnC1}
C: y^2 + (x^2 + x) y = x^5 - 4 x^4 - 9 x^3 - 3 x^2 + x, \\ 
\end{equation}
and
\begin{equation}  
\label{ex2:eqnC2}
C': y^2 + (x^2 + x + 1) y = x^5 - 4 x^4 - 17 x^3 + 22 x^2 + 11 x + 132,
\end{equation}
with discriminants $\Delta(C) = 23 \cdot 31 \cdot 449$ and
$\Delta(C') = -2^6 \cdot 7^3 \cdot 23^2 \cdot 31^2 \cdot 449^2$. The
first of these has LMFDB label {\tt 320137.a.320137.1}. The
second is beyond the current range of the LMFDB. Let $J = \Jac C$ and
$J' = \Jac C'$. We have $J(\Q) \isom (\Z/2\Z)^2$ and
$J'(\Q) \isom \Z/2\Z \times \Z^2$.  In fact $J'(\Q)/({\rm torsion})$ is
generated by $P_1 = [(0,11) - \infty]$ and
$P_2 = [(-2,-17) - \infty]$. Let $P_3 = P_1+P_2$ and
$P_4 = P_1 - P_2$. In Mumford coordinates we have
\begin{align*}
  P_1 & = (x, 11), \\
  P_2 & = (x + 2, -17), \\
  P_3 & = (x^2 + 2 x, 14 x + 11), \\
  P_4 & = (x^2 + 2 x, -(3x - 22)/2).
\end{align*}
Given $P = (U,V) \in J'(\Q)$ we substitute $y \leftarrow y + V(x)$ in
\eqref{ex2:eqnC2} to obtain an equation for $C'$ of the form
$y^2 + h(x) y = f_1(x)f_2(x)$, where $f_1 = U$. For example, if
$P = P_1$ we get
\[ y^2 + (x^2 + x + 23)y = x(x^4 - 4 x^3 - 17 x^2 + 11 x). \] Now
Theorem~\ref{thm:listnormalforms} gives us the trivector
\begin{align*}
  \phi_1 &= -[167] + [189] + [234] - [257] + [278] - 23[279] - [358] \\
  & \qquad - [459] - [468] + 17[478] + 11[479] - [569] + 4[578] + [589].
\end{align*}
Starting with $P = P_2, P_3, P_4$, we likewise obtain trivectors
$\phi_2, \phi_3, \phi_4$.

Let $\Gamma^*_{11}, \Gamma^*_{17}, \Gamma^*_{23}, \Gamma^*_{29}$ be
the contravariants as defined in Section~\ref{sec:eval}. Reusing the
coefficients on the right hand side of~\eqref{eqn-coeffs-rev}, we put
\[ \psi_i = \frac{ 1769900775 \Gamma^*_{11}(\phi_i) + 27360275
    \Gamma^*_{17}(\phi_i) - 353637 \Gamma^*_{23}(\phi_i) + 335
    \Gamma^*_{29}(\phi_i) }{1000}
\]
for $i=1,2,3,4$. The $\psi_i$ are again quite messy to write out.
However, by making suitable changes of coordinates (as specified
in \cite{electronic}), they simplify to
\begin{align*}
  \psi'_1 &= [135] - [146] + [157] - [189] + [236] - [249] - [256] - [258] \\
          & \quad - [348] + [349]  - [367] + [379] - [457] - [678], \\
  \psi'_2 &= [124] - [136] - [137] - [156] + [158] + [248] - [257] + [289] \\
          & \quad + [348] - [359] + [469] - [678] - [679], \\
  \psi'_3 &=  [134] - [139] - [159] + [168] + [236] + [245] - [278] - [289] \\
          & \quad - [346] + [357] + [478] + [567] + [679], \\
  \psi'_4 &=  [128] - [136] - [137] + [138] + [145] + [239] - [248] + [256] \\
          & \quad + [268] - [269] - [357] - [479] - [569] + [678].
\end{align*}
These trivectors have integer coefficients, and the same invariants as
the equation~\eqref{ex2:eqnC1} for $C$.  In particular they have
discriminant $23 \cdot 31 \cdot 449$.  For $p \in \{ 23,31,449 \}$ the
reductions of the $\psi'_i$ mod $p$ still define a surface, and it is
easy to find a smooth $\F_p$-point on each of these surfaces. By
Theorem~\ref{thm:just_disc} the local conditions are therefore
satisfied.  Since $J(\Q)/3 J(\Q) = 0$, it follows that
$\psi'_1, \ldots, \psi'_4$ represent the inverse pairs of non-zero
elements of a subgroup $(\Z/3\Z)^2 \subset \Sha(J/\Q)$.  According to
the LMFDB, the analytic order of $\Sha(J/\Q)$ is $9$. So, conditional
on the Birch Swinnerton-Dyer conjecture, we have explicitly computed
all elements of $\Sha(J/\Q)$.
\end{example}

\end{document}